\documentclass[11pt,a4paper,twoside]{article}
\usepackage[T1]{fontenc}
\usepackage{lmodern,microtype}
\usepackage{amsmath,amssymb,amsthm,mathtools,geometry,fancyhdr,needspace,booktabs,titlesec}
\usepackage[unicode,hidelinks,bookmarksnumbered=true,linktoc=all]{hyperref}
\hypersetup{
 pdftitle={Shape oscillations and fixed-profile decompositions for the three-dimensional focusing energy-critical nonlinear Schrödinger equation},
 pdfauthor={Pang-hung Chung and Dan Han},
 pdfsubject={Version 2},
 pdfkeywords={energy-critical nonlinear Schrödinger equation, soliton resolution, stationary solutions, modulation theory}
}
\titleformat{\section}[block]{\centering\large\bfseries}{\thesection.}{.6em}{}
\titleformat{\subsection}[block]{\normalsize\bfseries}{\thesubsection.}{.5em}{}
\titleformat{\subsubsection}[runin]{\normalsize\itshape}{}{0pt}{}[.]
\titlespacing{\section}{0pt}{17pt plus 3pt minus 2pt}{9pt}
\titlespacing{\subsection}{0pt}{11pt plus 2pt minus 2pt}{5pt}
\titlespacing{\subsubsection}{0pt}{8pt plus 1pt minus 1pt}{.6em}
\makeatletter
\renewcommand*\l@section[2]{%
  \addvspace{5pt}%
  \begingroup
  \bfseries
  \def\@dotsep{1000}%
  \@dottedtocline{1}{0em}{1.8em}{#1}{\bfseries #2}%
  \endgroup}
\renewcommand*\l@subsection{\@dottedtocline{2}{1.8em}{2.4em}}
\makeatother
\numberwithin{equation}{section}
\newtheorem{theorem}{Theorem}[section]
\newtheorem{lemma}[theorem]{Lemma}
\newtheorem{proposition}[theorem]{Proposition}
\newtheorem{corollary}[theorem]{Corollary}
\newtheorem*{theorem*}{Theorem}
\newtheorem*{lemma*}{Lemma}
\newtheorem*{proposition*}{Proposition}
\newtheorem*{corollary*}{Corollary}
\theoremstyle{definition}
\newtheorem{definition}[theorem]{Definition}

\newtheorem*{definition*}{Definition}
\newtheorem*{remark*}{Remark}
\allowdisplaybreaks[2]
\newcommand{\hd}{\dot H^1}
\newcommand{\dnorm}{\dot H^{-1}}
\newcommand{\RR}{\mathbb R}

\newcommand{\N}{\mathcal N}
\newcommand{\pair}[2]{\langle #1,#2\rangle_{\hd}}

\newcommand{\mi}{\operatorname{Im}}
\newcommand{\re}{\operatorname{Re}}

\newcommand{\diag}{\operatorname{diag}}
\newcommand{\spn}{\operatorname{span}}

\newcommand{\Qq}{\mathfrak q}
\newcommand{\BB}{\mathcal B}

\newcommand{\orb}{\mathcal O}
\newcommand{\grp}{\mathcal G}
\newcommand{\sphere}{\mathbb S^3}
\title{Shape oscillations and fixed-profile decompositions\\
for the three-dimensional focusing energy-critical\\
nonlinear Schr\"odinger equation}
\author{Pang-hung Chung\footnotemark[1]\enspace and\enspace Dan Han\footnotemark[2]}
\date{Version~2}
\makeatletter
\renewcommand{\maketitle}{%
  \thispagestyle{plain}
  \begin{center}
    {\fontsize{17}{21}\selectfont\bfseries \@title\par}
    \vspace{10pt}
    {\large \@author\par}
    \vspace{4pt}
    {\small\itshape \@date\par}
  \end{center}
  \footnotetext[1]{Department of Mathematics, Guangdong University of Education,
  Guangzhou 510640, People's Republic of China.
  Email \href{mailto:penghongzhong@yahoo.com}{\nolinkurl{penghongzhong@yahoo.com}}.}
  \footnotetext[2]{Corresponding author. Department of Mathematics, University of Louisville,
  Louisville, Kentucky 40292, USA.
  Email \href{mailto:dan.han@louisville.edu}{\nolinkurl{dan.han@louisville.edu}}.}
  \setcounter{footnote}{2}
}
\makeatother
\begin{document}
\setlength{\abovedisplayskip}{6pt plus 2pt minus 2pt}
\setlength{\belowdisplayskip}{6pt plus 2pt minus 2pt}
\setlength{\abovedisplayshortskip}{2pt}
\setlength{\belowdisplayshortskip}{4pt}
\maketitle
\vspace{5pt}
\begin{list}{}{\leftmargin=1.5em\rightmargin=1.5em\topsep=0pt}
\item[]\small
\textbf{Abstract.}\quad
The three-dimensional focusing energy-critical nonlinear Schr\"odinger equation admits a global forward solution that stays bounded in the energy space yet changes shape indefinitely. After subtraction of a single free wave, the remainder has two distinct strong limits in $\hd$ along two sequences of times tending to infinity. Both limits are sign-changing stationary states. No combination of translations, rescalings, rotations, reflections and phase shifts takes one to the other. Consequently, no decomposition into a free wave and finitely many fixed, mutually separating profiles is valid for all sufficiently large times. The main theorem has been formally verified in Lean~4.
\end{list}

\begingroup
\small
\pdfbookmark[1]{Contents}{contents}
\tableofcontents
\endgroup
\clearpage

\section{Introduction}
Which parts of a nonlinear wave can remain localized for arbitrarily long times? Dispersion spreads a wave out, while a focusing nonlinearity can hold part of it together. The \emph{soliton resolution conjecture} predicts that, for a broad class of dispersive equations, a typical global solution eventually separates into finitely many solitary waves and radiation governed by the linear equation, up to an error that tends to zero in a suitable norm.

Soliton resolution is a central problem in nonlinear scattering theory~\cite{Chatterjee}. A solution scatters if it approaches a free wave. When scattering fails, the conjecture would identify what can persist besides the radiation. In equations for which solitary waves arise from an elliptic problem, this would link two different classifications. The elliptic problem would determine the possible shapes left by a nonlinear interaction. The evolution would select which of them survive and how their parameters vary in time.

At the 2006 International Congress of Mathematicians, Soffer~\cite[p.~460]{Soffer} formulated a broad version of this principle as the \emph{Grand Conjecture} of asymptotic completeness. His formulation allows general coherent structures. For nonlinear Schr\"odinger equations, Tao~\cite[pp.~5--6]{Tao} discusses resolution into separating solitons and free radiation for generic global solutions. In both formulations the restriction to generic data leaves room for exceptional solutions.

For the three-dimensional focusing energy-critical nonlinear Schr\"odinger equation, we ask a stronger question. Does \emph{every} forward global solution bounded in the energy space admit a finite list of fixed shapes that describes its localized part at all sufficiently large times? The answer is negative. In the example constructed here, the distance from the localized part to the set of stationary states tends to zero, yet the shape continues to change. This leaves open the question for generic initial data.

\needspace{5\baselineskip}
\phantomsection
\addcontentsline{toc}{subsection}{The equation and the main result}
\subsection*{The equation and the main result}
Let $I\subset\RR$ be a time interval and write $x=(x_1,x_2,x_3)\in\RR^3$. For $z\in\mathbb C$ set $\N(z)=|z|^4z$. We study complex-valued solutions $u$ of the focusing nonlinear Schr\"odinger equation (NLS)
\begin{equation}\label{eq:nls}
 i\partial_t u+\Delta u+\N(u)=0,\qquad
 (t,x)\in I\times\RR^3 .
\end{equation}
Write $\|\cdot\|_p$ for the spatial $L^p$ norm. The energy space $\hd=\hd(\RR^3;\mathbb C)$ consists of $L^6$ functions whose distributional gradient belongs to $L^2$. Its norm and real inner product are
\[
 \|v\|_{\hd}=\|\nabla v\|_2,\qquad
 \pair{v}{w}=\re\int_{\RR^3}\nabla v\cdot\nabla\bar w\,dx .
\]
For $\lambda>0$, the scaling $u(t,x)\mapsto\lambda^{-1/2}u(t/\lambda^2,x/\lambda)$ takes solutions of \eqref{eq:nls} to solutions. It preserves both the $\hd$ norm and the energy
\[
 E(u)=\frac12\int_{\RR^3}|\nabla u|^2\,dx
       -\frac16\int_{\RR^3}|u|^6\,dx .
\]
We write $A\lesssim B$ if $A\le CB$ for a constant independent of the time interval and its right endpoint, and $A\sim B$ if $A\lesssim B$ and $B\lesssim A$. For a normed space $X$, the notation $O_X(\alpha)$ denotes a term whose norm in $X$ is $O(\alpha)$.

Let $S(t)=e^{it\Delta}$ be the free Schr\"odinger group. By a strong solution on $I$ we mean a function $u\in C(I;\hd)$ with
$\nabla u\in L_{\rm loc}^{10}(I;L^{30/13})$ satisfying, for all $t,t_0\in I$,
\[
 u(t)=S(t-t_0)u(t_0)+i\int_{t_0}^t S(t-\sigma)\N(u(\sigma))\,d\sigma .
\]
Equivalently, one may test this identity against all complex Schwartz functions in space, including when either time is an endpoint of $I$. Indeed, Sobolev embedding gives $u\in L^{10}_{\rm loc}(I;L^{10})$, so $\nabla\N(u)\in L^2_{\rm loc}(I;L^{6/5})$ by H\"older's inequality. The inhomogeneous Strichartz estimate then gives the integral in $\hd$.

For the critical local theory we refer to Cazenave and Weissler~\cite{CW}. The spacetime estimates we use are due to Strichartz~\cite{Strichartz} and Keel and Tao~\cite{KT}.

A stationary state is a function $Q\in\hd$ satisfying
\begin{equation}\label{eq:ell}
 -\Delta Q=|Q|^4Q .
\end{equation}
Thus $u(t,x)=Q(x)$ solves \eqref{eq:nls}. To decide whether two such states represent the same shape, we allow changes of position, scale, orientation and phase. The same convention will apply to arbitrary profiles in the energy space.

Let $O(3)$ denote the orthogonal group of $\RR^3$. For $F\in\hd$, a scale $\lambda>0$, a translation $b\in\RR^3$, an orthogonal map $O\in O(3)$ and a phase $\vartheta\in\RR$, define
\begin{equation}\label{eq:group}
 (\grp_{\lambda,b,O,\vartheta} F)(x)
 =e^{i\vartheta}\lambda^{-1/2}
 F\!\left(\frac{O^{-1}(x-b)}{\lambda}\right).
\end{equation}
We write $G$ for a transformation of the form \eqref{eq:group}. The set $\orb(F)=\{GF\}$ of all such images is the similarity orbit of $F$. In the following definition the parameters may vary with time, but the list of orbits must be fixed.

\needspace{4\baselineskip}
\begin{definition}\label{def:fixed}
We say that $u$ admits a \emph{fixed-profile decomposition} forward in time if there exist $T>0$, a nonnegative integer $J$, a function $g_+\in\hd$, nonzero time-independent functions $F_1,\ldots,F_J\in\hd$ and transformations $G_j(t)=\grp_{\lambda_j(t),b_j(t),O_j(t),\vartheta_j(t)}$ defined for $t\in[T,\infty)$ such that, as $t\to+\infty$,
\begin{equation}\label{eq:decomp}
 \left\|u(t)-S(t)g_+-\sum_{j=1}^{J}G_j(t)F_j\right\|_{\hd}\longrightarrow0
\end{equation}
and, for every pair $j\ne k$,
\begin{equation}\label{eq:sep}
 \frac{\lambda_j(t)}{\lambda_k(t)}+\frac{\lambda_k(t)}{\lambda_j(t)}
 +\frac{|b_j(t)-b_k(t)|^2}{\lambda_j(t)\lambda_k(t)}\longrightarrow\infty .
\end{equation}

\end{definition}

For $J=0$, \eqref{eq:decomp} is precisely the scattering condition. For $J\ge2$, condition \eqref{eq:sep} allows profiles to separate either in scale or in space. We impose no continuity on the parameters and do not require the profiles to solve \eqref{eq:ell}. Even with this freedom, two different limiting shapes of a single solution can preclude any fixed choice of profiles.

\needspace{4\baselineskip}
\begin{theorem}\label{thm:main}
Equation \eqref{eq:nls} has a global forward strong solution $u$, even in $x_1$ and $x_2$ separately, such that
$\sup_{t\ge0}\|u(t)\|_{\hd}<\infty$ and $u$ admits no fixed-profile decomposition.
More precisely, there exist a datum $g$ in the inhomogeneous Sobolev space $H^1(\RR^3)$, two real-valued sign-changing stationary states $Q^{(1)},Q^{(2)}$ and two sequences of times
$t_n^{(k)}\to+\infty$ $(k=1,2)$ such that $Q^{(2)}\notin\orb(Q^{(1)})$ and
\begin{equation}\label{eq:two}
 u(t_n^{(k)})-S(t_n^{(k)})g\longrightarrow Q^{(k)}
 \quad\text{strongly in }\hd,\qquad k=1,2 .
\end{equation}
\end{theorem}

Each sequence in \eqref{eq:two}, taken separately, exhibits the simplest possible form of resolution beyond scattering. There is just one stationary state in addition to the free wave, and the free wave is the same for both sequences. The obstruction appears when the two sequences are compared. Even allowing additional profiles or a different choice of radiation cannot reconcile their limits.

This distinction between a sequence of times and all large times also explains the relation to concentration compactness. Translations and dilations account for the loss of compactness in the critical Sobolev embedding~\cite{Gerard,Lions}. The profile decompositions of Bahouri and Gérard for the wave equation~\cite{BG} and of Keraani for the Schr\"odinger equation~\cite{Keraani} start with a bounded sequence of data and pass to a subsequence. The profiles can depend on that choice. In \eqref{eq:decomp}, a single list must work along every sequence of times tending to infinity.

For the focusing energy-critical wave equation, Duyckaerts, Jia, Kenig and Merle~\cite{DJKM} obtained a decomposition along a sequence of times in dimensions three through five. In the radial setting one has resolution along the full time evolution, by Duyckaerts, Kenig and Merle~\cite{DKM} in dimension three and by Jendrej and Lawrie~\cite{JL} in higher dimensions. This raises the question of what can prevent the passage from a sequence to all times in the Schr\"odinger problem.

For the three-dimensional defocusing energy-critical Schr\"odinger equation, Colliander, Keel, Staffilani, Takaoka and Tao~\cite{CKSTT} proved scattering for all finite-energy data. In the focusing case, the ground state gives a threshold. For radial data, Kenig and Merle~\cite{KM} studied scattering and blow-up below that threshold, Duyckaerts and Merle~\cite{DM} analyzed solutions at the threshold, and Nakanishi and Roy~\cite{NR} described the dynamics at energies slightly above it. In dimensions five and higher, Killip and Vi\c{s}an~\cite{KV} proved scattering without radial symmetry when both the energy and the initial gradient norm lie below the corresponding ground state values.

The ground state alone cannot produce the two shapes in \eqref{eq:two}. All positive solutions of \eqref{eq:ell} agree up to translation and dilation~\cite{CGS}. Ding~\cite{Ding} established the existence of infinitely many sign-changing solutions. The challenge is to find two inequivalent states that a \emph{single} solution can approach repeatedly after the same free wave has been removed.

\needspace{5\baselineskip}
\phantomsection
\addcontentsline{toc}{subsection}{Why two limits suffice}
\subsection*{Why two limits suffice}

To see why extra profiles cannot help, suppose that \eqref{eq:decomp} holds. Applying $S(-t)$ and taking weak limits identifies the radiation datum with the function $g$ in \eqref{eq:two}. Since both limits are nonzero, $J\ge1$. Fix $k\in\{1,2\}$, write $t_n=t_n^{(k)}$ and put $p_{jn}=G_j(t_n)F_j$. Strong convergence and asymptotic orthogonality give
\[
 \sum_jp_{jn}\to Q^{(k)}
 \quad\Longrightarrow\quad
 \langle Q^{(k)},p_{jn}\rangle_{\hd}\to\|F_j\|_{\hd}^2>0 .
\]
Each scale and translation must therefore remain in a compact subset of the parameter space, since otherwise a subsequence of the corresponding term would converge weakly to zero. The separation condition \eqref{eq:sep} now forces $J=1$. Compactness of the remaining parameters along subsequences puts both limits in $\orb(F_1)$, contrary to the choice of the two states.

It therefore suffices to produce the two limits. The elliptic equation \eqref{eq:ell} has conformal symmetries beyond the similarities in \eqref{eq:group}. We use these additional symmetries to construct a family of real stationary states $Q_s$, parametrized by $s$ near zero, with distinct shapes but the same leading term at infinity. Fix a small $\epsilon>0$ and set $s(t)=\epsilon\sin(\log t)$ for $t>0$. For some $g\in H^1$ we seek a solution satisfying, at large times,
\begin{equation}\label{eq:trackintro}
 u(t)=S(t)g+Q_{s(t)}+O_{\hd}(\epsilon t^{-11/12}).
\end{equation}
The choices $t=e^{2\pi n}$ and $t=e^{2\pi n+\pi/2}$ then give the limits $Q_0$ and $Q_\epsilon$, respectively, before the final shift of the time origin. This reduces the problem to finding such a family and constructing a solution that follows the prescribed motion.

\needspace{5\baselineskip}
\phantomsection
\addcontentsline{toc}{subsection}{The stationary family}
\subsection*{The stationary family}
The conformal freedom is easiest to see on the sphere. Write $r=|x|$ and fix $a_0>0$. Let $q$ be a real sign-changing solution on the unit sphere $\sphere$ of
$(-\Delta_{\sphere}+3/4)q=q^5$. Stereographic projection from a pole $p\in\sphere$ gives a stationary state with leading term $\sqrt{2}\,q(p)/r$ at infinity. Moving the pole in the region where $q(p)>0$ and applying a suitable dilation and translation, we obtain
\[
 Q_s(x)=a_0/r+O(r^{-3}),\qquad
 T_s:=\partial_sQ_s=O(r^{-3}) .
\]
If two such states are similar, comparison of the coefficients of $r^{-1}$ gives $e^{i\vartheta}\sqrt\lambda=1$. It therefore suffices to distinguish the states up to rigid motions. Set $U_s=\int_{\RR^3}Q_sT_s\,dx$. Although $Q_s\notin L^2$, the truncated mass has a finite part. Its definition and derivative are
\begin{equation}\label{eq:umot}
 \mathfrak m(Q_s)=\lim_{B\to\infty}
 \left(\int_{|x|<B} Q_s^2\,dx-4\pi a_0^2 B\right),\qquad
 \frac12\frac{d}{ds}\mathfrak m(Q_s)=U_s .
\end{equation}
The finite part $\mathfrak m$ is invariant under rigid motions. As the pole approaches the nodal set of the chosen solution on the sphere, the finite part of the mass after normalization tends to infinity. Analyticity then gives a point with $U_s\ne0$ on every open subarc of the curve of poles.

The finite part of the mass distinguishes the shapes, but the evolution also imposes a spectral restriction on the pole. The real and imaginary parts of the linearization involve the operators $L_+=-\Delta-5Q_s^4$ and $L_-=-\Delta-Q_s^4$, respectively. We must rule out eigenvectors of nonpositive energy at nonzero purely imaginary eigenvalues of the linearized flow. The number of test functions in our criterion is the negative index of $L_-$, that is, the largest dimension of a subspace on which its quadratic form is negative definite. We show that this index is three on the subspace of functions even in each of $x_1$ and $x_2$.

To compute the index we approximate the solution on the sphere by an odd polynomial in one variable. Bounds on the potential give both the spectral gap needed to construct the exact stationary state and a bound on the number of negative directions. The same polynomial approximation allows us to test the spectral condition at every frequency. We choose three approximate eigenfunctions of the operator on the sphere corresponding to $L_+L_-$. The resulting matrix inequality reduces to two estimates for quadratic forms in three variables. A sum of squares and rational quadrature give strict bounds. By continuity, we can then choose a nearby pole with $U_s\ne0$ as the origin of the parameter. On a sufficiently small interval, \eqref{eq:umot} shows that distinct parameters give nonsimilar stationary states.

\needspace{5\baselineskip}
\phantomsection
\addcontentsline{toc}{subsection}{The choice of radiation}
\subsection*{The choice of radiation}
The condition $U_s\ne0$ that distinguishes the shapes also obstructs motion between them. A dot denotes differentiation in time. Substitution of $Q_{s(t)}$ into \eqref{eq:nls} leaves the error $i\dot s T_s$, with $\dot s=\epsilon t^{-1}\cos(\log t)$ not absolutely integrable at infinity. To cancel this error by a correction of the form $i\dot s h_s$, we would have to solve
\[
 L_-h_s=T_s .
\]
Since $L_-Q_s=0$, solvability in $\hd$ requires $\int Q_sT_s=0$. This conflicts precisely with the condition $U_s\ne0$ used to distinguish the shapes.

We overcome this obstruction by allowing the first-order correction to have a nonzero constant term at spatial infinity. By the flux identity $\int Q_s^5=4\pi a_0$, we may take
\[
 C_s=-\frac{U_s}{4\pi a_0},\qquad
 \int Q_s(T_s+C_s Q_s^4)=0 .
\]
We can now find $h_s\in\hd$ with $L_-h_s=T_s+C_sQ_s^4$, so that $L_-(h_s+C_s)=T_s$. The constant $C_s$ cannot be added directly to a decaying profile. Instead we choose the low frequencies of a free solution so that its value at the origin is $i\dot s C_s$ up to an error decaying faster than any power of time. The solvability conditions at the next order determine a phase correction and the linear term of the free solution at the origin. After correcting the cutoff error at $r\sim\sqrt t$, we obtain an approximate solution $u_{\rm a}$ satisfying
\begin{equation}\label{eq:introerror}
 \begin{aligned}
 \|i\partial_tu_{\rm a}+\Delta u_{\rm a}+\N(u_{\rm a})\|_{\hd}
   &\lesssim\epsilon\log(2t)t^{-11/4},\\
 \|u_{\rm a}-Q_{s(t)}-S(t)g\|_{\hd}&\lesssim\epsilon t^{-1}.
 \end{aligned}
\end{equation}

\needspace{5\baselineskip}
\phantomsection
\addcontentsline{toc}{subsection}{Passage to an exact solution}
\subsection*{Passage to an exact solution}
To pass from the approximation in \eqref{eq:introerror} to an exact solution satisfying \eqref{eq:trackintro}, we prescribe data at a finite time $T_f$, solve backwards and let $T_f\to\infty$. Martel and Merle~\cite{MM} used a final-time construction for multi-solitons. Côte, Martel and Merle~\cite{CMM} dealt with unstable modes in the mass-supercritical case, and Jendrej~\cite{Jendrej} constructed two-bubble solutions for the energy-critical Schr\"odinger equation in dimensions at least seven. We separate the stable and unstable components of the linearized flow. On the remaining subspace the energy form is coercive modulo four zero modes corresponding to shape, translation, scaling and phase.

Both the scaling and phase modes have tails of order $r^{-1}$, so the usual $L^2$ orthogonality conditions on the whole space cannot be used directly to determine the parameters. Let $A_0$ be the generator of the flow linearized at $Q_{s(t)}$. For each sufficiently large radius $b$ we construct linear functionals $\ell_b$ which extract the zero-mode coefficients. For perturbations $v$ in the domain of $A_0$ they satisfy
\[
 |\ell_b v|\lesssim b^{3/2}\|v\|_{\hd},\qquad
 |\ell_b A_0v|\lesssim b^{-1/2}\|v\|_{\hd}.
\]
At $b=\sqrt t$ the second bound gains the factor $b^{-2}=t^{-1}$ needed for integration in time. Square-summability estimates over the scales and one further correction then give the modulation estimates.

We bound the transverse error by $Y(t)=\epsilon t^{-5/3}$. The choice of radius and \eqref{eq:introerror} give, respectively,
\[
 (\sqrt t)^{3/2}Y(t)=\epsilon t^{-11/12},\qquad
 \frac{\epsilon\log(2t)t^{-11/4}}{Y(t)/t}
       =t^{-1/12}\log(2t)\longrightarrow0 .
\]
Thus the error of the approximate solution is smaller than the order allowed by the transverse energy estimate. We control the variation of the transverse energy and choose the terminal values in the stable directions, which may grow under backward evolution, to obtain bounds independent of $T_f$. A compactness argument gives \eqref{eq:trackintro} and hence both strong limits for a single solution.

The paper is organized as follows. Section~\ref{sec:stationary} constructs the stationary family and establishes the spectral estimates. In Section~\ref{rad:sec} we choose the radiation and construct the approximate solution. Section~\ref{sec:dynamics} produces an exact solution that follows the prescribed family. In Section~\ref{sec:final} we compare the two limiting shapes and complete the proof of Theorem~\ref{thm:main}. The appendix gives the polynomial constructions and the quadrature estimates.

\section{Stationary states and the spectral condition}\label{sec:stationary}

We construct a curve of stationary states with distinct shapes and a common leading term at infinity. The spectral condition at its center guides our choice of the curve.

\subsection{The linearized quadratic forms and the passage to the sphere}\label{sec:basis}

\subsubsection*{Notation and the spectral condition}
We call a function doubly even if it is invariant under each of the reflections $x_1\mapsto-x_1$ and $x_2\mapsto-x_2$. The subscript $\mathrm{even}$ will always refer to this pair of symmetries. Set
\[
 X_{\RR}=\hd_{\rm even}(\RR^3;\RR),\qquad
 X=X_{\RR}+iX_{\RR},\qquad
 (v,w)_X=\re\int_{\RR^3}\nabla v\cdot\nabla\bar w\,dx .
\]
We regard $X$ as a real Hilbert space. We denote the dual of $\hd$ by $\dnorm$ and the real duality pairing by $\langle\cdot,\cdot\rangle$.
We identify the dual of the doubly even subspace with the corresponding space of doubly even distributions. By Plancherel's formula and the Cauchy--Schwarz inequality,
\[
 \|v\|_2^2\le\|v\|_{\hd}\|v\|_{\dnorm}\qquad(v\in\hd\cap\dnorm).
\]
Thus, on the intersection of the two spaces, the pairing coincides with the real $L^2$ inner product and is symmetric.
We write $r=|x|$ for the radial variable, $\omega=x/r$ for the direction when $r>0$ and $\langle r\rangle=(1+r^2)^{1/2}$ for the corresponding weight.

Let $Q\in X_{\RR}$ be a real solution of \eqref{eq:ell}. Define
\begin{equation}\label{eq:ellops}
 L_+=-\Delta-5Q^4,\qquad L_-=-\Delta-Q^4 .
\end{equation}
Let $D\N(Q)$ denote the real derivative of the nonlinearity at $Q$. For $v=v_1+iv_2$ with $v_1,v_2\in X_{\RR}$, we have
\[
 D\N(Q)v=5Q^4v_1+iQ^4v_2,\qquad
 i(\Delta+D\N(Q))v=L_-v_2-iL_+v_1 .
\]
We use the critical Sobolev inequality $\|v\|_6\lesssim\|\nabla v\|_2$, whose sharp form was obtained by Aubin~\cite{Aubin} and Talenti~\cite{Talenti}. Since $Q^4\in L^{3/2}$, this inequality shows that $L_\pm$ are bounded symmetric operators from $X_{\RR}$ to its dual. We write
\[
 [v,w]=\langle L_-v,w\rangle
 =\int_{\RR^3}(\nabla v\cdot\nabla w-Q^4vw)\,dx .
\]
The negative index $n_-$ of a quadratic form is the supremum of the dimensions of the linear subspaces on which the form is negative definite. For a real symmetric matrix $M$, we write $M<0$ if $M$ is negative definite.

For the spectral properties of linearizations about NLS solitary waves, see Chang, Gustafson, Nakanishi and Tsai~\cite{CGNT}. Here we need the sign of the energy on the imaginary eigenspaces of the linearization about a sign-changing state. For $f,h\in X_{\RR}$ we require that
\begin{equation}\label{eq:spec}
 \left.
 \begin{gathered}
 \mu>0,\qquad (f,h)\ne(0,0),\\
 L_+f=\mu h,\qquad L_-h=\mu f
 \end{gathered}\right\}
 \quad\Longrightarrow\quad [h,h]>0 .
\end{equation}
Both equations are understood in the sense of distributions. Condition \eqref{eq:spec} allows nonzero purely imaginary eigenvalues but rules out eigenvectors of nonpositive energy at such eigenvalues. The equations force $h$ to be orthogonal to the range of $L_+L_- -\mu^2$ with respect to $[\cdot,\cdot]$. We therefore seek a subspace of this range on which the form attains its full negative index.

\needspace{4\baselineskip}
\begin{lemma}[A criterion in terms of the negative index]\label{lem:test}
Suppose that $n_-(L_-)=m<\infty$. Define the product $K=L_+L_-$ on its natural domain in $X_{\RR}$ by
\[
 \mathcal D(K)=\{v\in X_{\RR}:L_-v\in X_{\RR},\ L_+(L_-v)\in X_{\RR}\},\qquad
 Kv=L_+(L_-v).
\]
If there exist $h_1,\ldots,h_m\in\mathcal D(K)$ such that
\begin{equation}\label{eq:test}
 C(\zeta)=\big([(K-\zeta)h_i,(K-\zeta)h_j]\big)_{i,j=1}^m<0
 \qquad (\zeta\ge0),
\end{equation}
then \eqref{eq:spec} holds. In particular, it suffices that all three coefficient matrices in $C(\zeta)=C_0+\zeta C_1+\zeta^2 C_2$ be negative definite.
\end{lemma}
\begin{proof}
Let $f,h,\mu$ satisfy the hypotheses on the left of \eqref{eq:spec}. The equations imply that $f,h\in\dnorm$. Setting $w_j=L_-h_j$, we have $w_j, L_+w_j\in\hd\cap\dnorm$. By symmetry,
\[
 [h,Kh_j]
 =\mu\langle f,L_+w_j\rangle
 =\mu\langle L_+f,w_j\rangle
 =\mu^2\langle h,L_-h_j\rangle
 =\mu^2[h,h_j].
\]
Thus $[h,(K-\mu^2)h_j]=0$. Let
$E=\spn\{(K-\mu^2)h_j:1\le j\le m\}$ and let $E^{\perp_{[\,,\,]}}$ denote its orthogonal complement with respect to $[\cdot,\cdot]$. By \eqref{eq:test}, $E$ has dimension $m$ and the form is negative definite on $E$. Hence
\[
 X_{\RR}=E\oplus E^{\perp_{[\,,\,]}},\qquad
 [v,v]\ge0\quad(v\in E^{\perp_{[\,,\,]}}).
\]
The first assertion follows from the invertibility of the finite Gram matrix. If the second failed, adjoining a vector of negative square to $E$ would give a negative subspace of dimension greater than $m$. The preceding identity gives $h\in E^{\perp_{[\,,\,]}}$. If $[h,h]=0$, then for every $v$ in the orthogonal complement and every $t\in\RR$ we have
\[
 0\le [h+tv,h+tv]=2t[h,v]+t^2[v,v].
\]
Letting $t$ tend to zero from either side, we obtain $[h,v]=0$. It follows that $L_-h=0$ and hence that $f=h=0$, a contradiction. The last assertion follows at once from $\zeta\ge0$.
\end{proof}

\subsubsection*{Stereographic projection and the quadratic forms}
To apply this criterion we pass to the sphere, where the negative index is independent of the pole of projection. We write the unit sphere as $\sphere=\{(z_1,z_2)\in\mathbb C^2:|z_1|^2+|z_2|^2=1\}$. A function on the sphere is doubly even if it is invariant under each of the reflections $z_1\mapsto\bar z_1$ and $z_2\mapsto\bar z_2$. For $\chi\in\RR$ let $p_\chi=(\cos\chi,\sin\chi)$. At this pole choose the orthonormal tangent frame
\[
 (i,0),\quad (0,i),\quad (-\sin\chi,\cos\chi).
\]
We use this frame to identify $\RR^3$ with $T_{p_\chi}\sphere$. Write $p=p_\chi$ and let the dot denote the real inner product on $\RR^4$. For $y\in\RR^3$ and $z\in\sphere$, set
\begin{equation}\label{eq:stereo}
 \sigma_p(y)=\frac{(|y|^2-1)p+2y}{1+|y|^2},\quad
 \Omega_p(z)=1-p\cdot z,\quad
 \kappa(y)=\Omega_p(\sigma_p(y))=\frac2{1+|y|^2}.
\end{equation}
Set $\mathcal U_p F=\kappa^{1/2}F\circ\sigma_p$. The choice of frame ensures that $\mathcal U_p$ preserves double evenness. The weight $\kappa^{1/2}$ also makes the quadratic forms agree exactly.

\needspace{4\baselineskip}
\begin{lemma}[Quadratic forms under stereographic projection]\label{lem:conformal}
Let $\Delta_{\sphere}$ be the Laplace--Beltrami operator on the unit sphere. Suppose that $q$ is smooth and real-valued and satisfies
\begin{equation}\label{eq:sphere}
 H_0=-\Delta_{\sphere}+3/4,\qquad H_0q=q^5 .
\end{equation}
Then $Q=\mathcal U_p q$ solves \eqref{eq:ell}. Set $H_-=H_0-q^4$ and $H_+=H_0-5q^4$, and use $Q$ in \eqref{eq:ellops} to define the Euclidean operators. For every smooth function $F$ on the sphere we have
\begin{equation}\label{eq:conformal}
 L_\pm\mathcal U_p F=\mathcal U_p(\Omega_p^2H_\pm F).
\end{equation}
Moreover, $\mathcal U_p:H^1(\sphere)\to\hd(\RR^3)$ is an isomorphism. For $F,G\in H^1(\sphere)$, taking the form on the right with respect to the spherical volume element $dS$, we have
\begin{equation}\label{eq:formid}
 \langle L_\pm\mathcal U_p F,\mathcal U_p G\rangle
 =\langle H_\pm F,G\rangle_{\sphere}.
\end{equation}
If $q$ is doubly even, the corresponding operators on the doubly even subspaces have the same negative index and the same nullity.
\end{lemma}
\begin{proof}
Direct differentiation of \eqref{eq:stereo} gives $\kappa^2dy^2$ for the pullback of the spherical metric and $\kappa^3dy$ for the pullback of the volume element. Writing $v=F\circ\sigma_p$, we have
\[
 (\Delta_{\sphere}F)\circ\sigma_p
 =\kappa^{-3}\operatorname{div}(\kappa\nabla v),\qquad
 -\Delta\kappa^{1/2}=\tfrac34\kappa^{5/2}.
\]
Thus $-\Delta(\kappa^{1/2}v)=\kappa^{5/2}(H_0 F)\circ\sigma_p$. Taking $F=q$ gives the stationary equation, and taking an arbitrary $F$ gives \eqref{eq:conformal}. Multiplication by $\mathcal U_p G$ followed by a change of variables yields \eqref{eq:formid}. Omitting the potential terms gives
\[
 \|\mathcal U_p F\|_{\hd}^2
 =\int_{\sphere}\left(|\nabla_{\sphere} F|^2+\tfrac34|F|^2\right)dS .
\]
These identities hold first for smooth functions supported away from $p$. For a smooth cutoff at distance $h$ from the pole, the integral of the squared gradient is $O(h)$. Thus such functions are dense in $H^1(\sphere)$, and their images contain $C_c^\infty(\RR^3)$. The isomorphism follows by completion. Averaging over the two reflections gives the assertion for the doubly even subspaces.
\end{proof}

To transfer the test in \eqref{eq:test} to the sphere, let $q,F_j$ be smooth, real-valued and doubly even, with $q$ a solution of \eqref{eq:sphere}. Write $B_p=\Omega_p^2H_+\Omega_p^2H_-$.
By \eqref{eq:conformal}, the functions $h_j=\mathcal U_p F_j$ satisfy
\[
 L_-h_j=\mathcal U_p(\Omega_p^2H_-F_j),\qquad Kh_j=\mathcal U_p B_pF_j.
\]
Both right-hand sides belong to $X_{\RR}$. Hence $h_j\in\mathcal D(K)$ and
\begin{equation}\label{eq:gram}
 C(\zeta)_{ij}=\langle H_-(B_p-\zeta)F_i,(B_p-\zeta)F_j\rangle_{\sphere}.
\end{equation}
For fixed $F_j$ the three coefficient matrices in \eqref{eq:gram} depend continuously on $p$. If each is negative definite at one pole, the same test functions will work for all nearby poles.

\subsection{A stationary solution on the sphere and the spectrum of the linearized operators}\label{sphere:section}

Del Pino, Musso, Pacard and Pistoia constructed sign-changing solutions of the Yamabe equation with large energy~\cite{DMPP1} and studied solutions invariant under a torus action~\cite{DMPP2}. Musso and Wei~\cite{MW} constructed nondegenerate nodal solutions. For our application we need to count the negative directions as well as identify the kernel.

Rotational invariance in each complex coordinate reduces the problem to an ordinary differential equation. Bounds on its potential will serve both to construct the solution and to count the negative directions. Appendix~\ref{app:poly} gives the polynomials used here and in the spectral test.

\subsubsection*{An odd solution of the equation on the sphere}

Write $z_1=\cos\theta\,e^{i\alpha}$ and $z_2=\sin\theta\,e^{i\beta}$, where $0\le\theta\le\pi/2$ and $\alpha,\beta$ are angles modulo $2\pi$. In this subsection and the next, $x$ denotes the scalar coordinate $|z_1|^2-|z_2|^2=\cos(2\theta)$. Set
\[
 c=\frac3{16},\qquad
 D_0=-\frac{d}{dx}\left((1-x^2)\frac{d}{dx}\right)+c .
\]
Writing $q=(3/4)^{1/4}W(x)$ reduces \eqref{eq:sphere} to $D_0W=cW^5$ on $-1<x<1$. Indeed,
\[
 (-\Delta_{\mathbb S^3}+3/4)q-q^5
 =4(3/4)^{1/4}(D_0W-cW^5).
\]
In this subsection, Subsection~\ref{sphere:secgram} and the appendix, we use $K=160$ as a numerical scale (unrelated to the operator in Lemma~\ref{lem:test}) and $r=K^{-20}$ as an error bound. For $I=[-1,1]$ or $[0,1]$, define
\[
 |f|_*=\sum_{j=0}^3\frac{\|f^{(j)}\|_\infty}{j!K^j}\qquad(f\in C^3(I)).
\]
By Leibniz's rule, $|fg|_*\le |f|_*|g|_*$. Given a polynomial $U$ on $[0,1]$, set $\bar W(x)=xU(x^2)$ on $[-1,1]$. We define the residual $R$, the polynomial $S$ and the approximate potential $\bar V$ by
\[
 R=D_0\bar W-c\bar W^5=xS(x^2),\qquad \bar V=\tfrac34\bar W^4 .
\]

To bound $\bar V$ throughout the interval, we compare the reciprocal square of $U$ with its chord and a tangent.

\needspace{6\baselineskip}
\begin{lemma}[Concavity and comparison of potentials]\label{sphere:algebra}
Suppose that the polynomial $U$ has positive coefficients and satisfies
\begin{equation}\label{eq:Urequirements}
 \begin{gathered}
 1<U(0)<4/3,\quad U'(0)>1/3,\quad 105/2<U(1)^4<53,\\
 \max\{|U|_*,|\bar W|_*\}+r<3,\qquad
 \max\{|S|_*,|R|_*\}\le r/K^5 .
 \end{gathered}
\end{equation}
Then $Y=U^{-2}$ is concave on $[0,1]$ and, for every $t\in[0,1]$,
\begin{equation}\label{eq:chord}
 (4-3t)Y(1)\le Y(t)\le(5-4t)Y(1).
\end{equation}
\end{lemma}
\begin{proof}
Put $t=x^2$, $v=-Y'=2U'/U^3$ and $e=S/U^5$. Substitution in the identity defining the residual gives
\[
 2t(1-t)YY''-3t(1-t)(Y')^2+(3-5t)YY'+(2+c)Y^2=ct^2+e .
\]
Since $1<U<3$ and $U'>1/3$, we have $Y>1/9$ and $v>1/50$. Applying the quotient rule to $e$, we obtain
\[
 |e'|+|e''|\le |S'|+5|SU'|+|S''|+10|S'U'|
             +5|SU''|+30|S(U')^2|<r .
\]
Differentiating the differential equation above, we find
\begin{equation}\label{eq:concave}
 2t(1-t)YY'''+\big((5-9t)Y+4t(1-t)v\big)Y''
 =t(2c-v^2)-(1-2c)Yv+e'=:H .
\end{equation}
Since $H(0)<0$, we have $Y''(0)<0$. Suppose that $\{Y''>0\}$ has a connected component $(a,b)$ in $(0,1)$.
Then $a>0$, $Y''(a)=0$ and $Y'''(a)\ge0$. It follows that $H(a)\ge0$ and hence that $v(a)^2<2c$.
On $(a,b)$ we have $v'<0$, so that
\[
 H'=2c(1-v^2)-\big(2tv+(1-2c)Y\big)v'+e''>0 .
\]
Thus $H(b)>0$. If $b<1$, then $Y''(b)=0$ and $Y'''(b)\le0$ contradict \eqref{eq:concave}.
If $b=1$, then $H(1)=-4Y(1)Y''(1)\le0$, again a contradiction.

Finally, $U(1)>2U(0)$ and hence $Y(0)>4Y(1)$. Evaluating the equation at $x=1$, we find
\[
 -\frac{Y'(1)}{Y(1)}
 =\frac{\bar W'(1)}{\bar W(1)}-1
 =\frac c2\big(U(1)^4-1\big)-1+\frac{R(1)}{2U(1)}<4 .
\]
The chord joining the endpoints gives a lower bound and the tangent at the right endpoint gives an upper bound. This proves \eqref{eq:chord}.
\end{proof}

Let $U_*$ denote the polynomial constructed in the proof of Lemma~\ref{lem:polydata}. It satisfies \eqref{eq:Urequirements}. From now on we take $U=U_*$. Put $s=1-x^2$, $D=1+3s$ and $V_+=40x^4/D^2$. By \eqref{eq:chord} of Lemma~\ref{sphere:algebra} we have $\bar V\le V_+$.

To correct $\bar W$ we invert the linearization at $\bar W$ on odd functions. The upper bound $V_+$ will separate the positive spectrum from zero, while $\bar W$ itself supplies a negative direction. We take $L^2$ inner products on $(0,1)$, impose the Dirichlet condition at the origin and require finite energy at the other endpoint,
$\int_0^1 s|f'|^2\,dx<\infty$.

\needspace{5\baselineskip}
\begin{lemma}[An inverse estimate on the odd subspace]\label{sphere:residual}
Let $L=D_0-5c\bar W^4$. For each odd function $g\in C^3[-1,1]$ there is a unique odd function $h\in C^3[-1,1]$ satisfying $Lh=g$. Moreover,
\[
 |h|_*\le K^2 |g|_* .
\]
\end{lemma}
\begin{proof}
We first establish a spectral gap. All inner products involving operators are understood in the sense of quadratic forms. For $0<d<1$ and an exponent $\nu$ to be chosen, put
\[
 \mathcal L=D_0-\tfrac54 V_+,\qquad z=(s-d)D^{-\nu},\qquad b=\sqrt{1-d}.
\]
To keep $\mathcal Lz/z$ bounded at the simple zero $b$, we impose the condition
\[
 (sz')'(b)=0\quad\Longleftrightarrow\quad
 12\nu d(1-d)=(2-3d)(1+3d).
\]
Taking $d=3/23$ gives $\nu=74/45$. After cancelling $s-d$, we obtain a quadratic polynomial $P$ in $s=1-x^2$ given by $P(s)=16D^2\mathcal Lz/z$. It satisfies
\[
 P''<0,\qquad P(0)=47/5,\qquad P(1)=16/3 .
\]
Since $D\le4$ and $P(s)>5$ for $0\le s\le1$, we have $\mathcal Lz/z>1/64$. For a smooth real-valued function satisfying $f(b)=0$, integration by parts on either side of $b$ gives
\begin{equation}\label{eq:gapodd}
 (Lf,f)\ge(\mathcal Lf,f)=
 \int_0^1\left(s z^2|(f/z)'|^2+\frac{\mathcal Lz}{z}f^2\right)\,dx
 \ge\frac1{64}\|f\|_2^2 .
\end{equation}
The boundary term at the origin vanishes since $z'(0)=0$. The estimate therefore holds even without a Dirichlet condition at the origin.
At the simple zero, smoothness of $f$ gives $f^2z^\prime/z=O(|x-b|)$. The last inequality extends from smooth functions by density and continuity of the trace at an interior point.

On the other hand, $\bar W\ge x$ on $[0,1]$, so that
\[
 \frac{(L\bar W,\bar W)}{\|\bar W\|_2^2}
 =\frac{(R,\bar W)-4c\int_0^1\bar W^6\,dx}{\|\bar W\|_2^2}
 \le\sqrt3\|R\|_\infty-4c\|\bar W\|_2^4<-1/64 .
\]
The odd Legendre polynomials form a complete system of eigenfunctions of $D_0$. Thus $L$, obtained by adding a bounded potential, still has compact resolvent.
Since $f(b)=0$ is a single constraint, the min--max principle shows that $L$ has exactly one negative eigenvalue
and that $\|L^{-1}\|_{2\to2}\le64$.

Put $A=5c\bar W^4-c$ and $h=L^{-1}g$. It follows from $(sh')'=-(Ah+g)$ and the finite energy condition that
$sh'$ tends to zero at $1$. Thus
\begin{equation}\label{eq:average}
 h'(x)=\frac{\int_x^1(Ah+g)(y)\,dy}{1-x^2}
      =\frac1{1+x}\int_0^1(Ah+g)(x+t(1-x))\,dt .
\end{equation}
The first identity and $h(0)=0$ give
\[
 \|h\|_\infty\le 2\|Ah+g\|_2
 \le2(64\|A\|_\infty+1)\|g\|_\infty .
\]
We now differentiate the second identity successively. Since $g(0)=h(0)=0$, the equation gives $h^{\prime\prime}(0)=0$, so that after odd extension $h\in C^3[-1,1]$. The affine function in the integrand has slope $1-t$,
and the derivative of order $j$ of $(1+x)^{-1}$ is bounded in absolute value by $j!$ on the half-interval. Hence
\[
 |h|_*\le\|h\|_\infty+\frac{|A|_*|h|_*+|g|_*}{K-1}.
\]
The conclusion follows from $|A|_*\le c+5c\,3^4<K/2$.
\end{proof}

Applying the inverse to the residual gives a correction of size at most $r/K^3$, small enough to control the nonlinear terms in the ball of radius $r$.

\needspace{6\baselineskip}
\begin{proposition}[An odd solution of the equation on the sphere]\label{sphere:profile}
There exists a real analytic odd solution $W$ of $D_0W=cW^5$ such that $|W-\bar W|_*\le r$,
$W'>0$ on $[-1,1]$ and $0<W(x)<xW'(x)$ for $0<x\le1$. The associated potential satisfies
\begin{equation}\label{eq:brackV}
 \frac{39x^4}{(5-4x^2)^2}\le \tfrac34 W(x)^4\le V_+(x).
\end{equation}
\end{proposition}
\begin{proof}
Write $W=\bar W+h$ and $N(h)=(\bar W+h)^5-\bar W^5-5\bar W^4h$. The equation is equivalent to
\[
 h=\mathcal T(h):=L^{-1}(-R+cN(h)).
\]
On the closed ball $|h|_*\le r$ in the odd subspace we have $|N'(h)k|_*\le20r\,3^3|k|_*$. By Lemma
\ref{sphere:residual} and \eqref{eq:Urequirements},
\[
 r^{-1}|\mathcal T(0)|_*+\sup_{|h|_*\le r}\|\mathcal T'(h)\|
 \le K^2(K^{-5}+20cr\,3^3)<1 .
\]
Thus there is a unique fixed point. Analyticity in the interior follows from the ordinary differential equation. To treat the endpoint $1$, we use \eqref{eq:average} with
$c(W^5-W)$ in place of $Ah+g$ and integrate from $1$ to $x$. On a sufficiently small complex disc,
the resulting integral map is a contraction on a closed ball of bounded holomorphic functions about the constant function $W(1)$, since the outer integration introduces a factor equal to the radius of the disc.
The same contraction estimate on the real interval shows that the fixed point agrees there with $W$. Oddness gives the assertion at the other endpoint.

It follows from \eqref{eq:Urequirements}, the positivity of the coefficients of $U$ and the bounds $\|h^{(j)}\|_\infty\le j!K^jr$ that $W',W'''>0$.
Since $W''(0)=0$, we have $(xW'-W)'=xW''>0$ on $(0,1]$ and hence $0<W(x)<xW'(x)$. Finally,
\[
 \left|\frac{W(x)}x-U(x^2)\right|\le Kr,\qquad
 \frac{U(1)^4}{(5-4x^2)^2}\le U(x^2)^4
 \le\frac{U(1)^4}{(4-3x^2)^2}.
\]
At $x=0$ the quotient $W(x)/x$ is understood as $W^\prime(0)$. The second estimate follows from \eqref{eq:chord}. The error in taking fourth powers is at most $4\cdot3^3Kr$.
Together with $105/2<U(1)^4<53$ this gives \eqref{eq:brackV}.
\end{proof}

\subsubsection*{Kernels and negative indices of the linearized operators}

The spectral analysis must now include perturbations of either parity in $x$ and all angular frequencies.

With $W$ from Proposition~\ref{sphere:profile}, set $q=(3/4)^{1/4}W(x)$ and $V=q^4=3W^4/4$. For $\kappa\in\{1,5\}$ put $H_\kappa=H_0-\kappa V$, so that $H_1=H_-$ and $H_5=H_+$. On the real doubly even subspace we expand in the angular basis
$\cos(j\alpha)\cos(l\beta)$, with $j,l$ nonnegative integers. In each mode the radial measure is a constant multiple of $dx$ and the radial operator on $L^2((-1,1),dx)$ is
\[
 H_{\kappa,jl}=-4\partial_x((1-x^2)\partial_x)+\tfrac34+
 \frac{2j^2}{1+x}+\frac{2l^2}{1-x}-\kappa V .
\]
Its quadratic form is induced by the $H^1$ space on the sphere. The subscript $jl$ denotes the pair $(j,l)$, so that $11$ stands for $(1,1)$. We write $n_0$ for the dimension of the kernel and $\mathbf1_{\{A\}}$ for the indicator of the condition $A$.

Among modes with both frequencies nonzero, $(1,1)$ has the smallest angular potential. Differentiating the profile equation supplies a positive solution in this mode.

\needspace{4\baselineskip}
\begin{lemma}[Two nonzero angular frequencies]\label{sphere:positive}
For $j,l\ge1$ the operator $H_{\kappa,jl}$ is strictly positive, with the sole exception of
$H_{5,11}$. This operator is nonnegative and its kernel is spanned by $\phi(x)=\sqrt{1-x^2}\,W'(x)$.
\end{lemma}

\begin{proof}
Differentiating the equation in Proposition~\ref{sphere:profile} gives $H_{5,11}\phi=0$.
Since $\phi>0$ on $(-1,1)$, integration by parts gives, for $f\in C_c^\infty(-1,1)$,
\[
 (H_{5,11}f,f)=4\int_{-1}^1(1-x^2)\phi^2 |(f/\phi)'|^2\,dx .
\]
For a general $f$ in the form domain, cut off $f$ near each endpoint, with a transition layer $\varepsilon<1-|x|<2\varepsilon$. The contribution from the derivative of the cutoff is bounded by
$C\int_{1-|x|\le2\varepsilon}|f|^2/(1-|x|)\,dx$, which tends to zero by the integrability of the angular potential term.
Thus the form is nonnegative, and every element of the kernel satisfies $(f/\phi)'=0$ on each compact subinterval of the interior.
The function $\phi$ itself arises from a smooth function on the sphere. For the remaining modes we note that
\[
 H_{\kappa,jl}-H_{5,11}
 =\frac{2(j^2-1)}{1+x}+\frac{2(l^2-1)}{1-x}+(5-\kappa)V ,
\]
and the right-hand side is strictly positive almost everywhere except in the case already considered.
\end{proof}

To find the negative directions it remains, by symmetry, to consider $l=0$. The bounds in \eqref{eq:brackV} locate the last negative mode for each operator.

\needspace{4\baselineskip}
\begin{lemma}[At least one vanishing angular frequency]\label{sphere:single}
For the modes depending on at most one angle we have
\[
 \begin{aligned}
 n_-(H_{1,j0})&=\mathbf1_{\{j\le1\}},&
 n_0(H_{1,j0})&=\mathbf1_{\{j=0\}},\\
 n_-(H_{5,j0})&=\mathbf1_{\{j\le8\}}+\mathbf1_{\{j=0\}},&
 n_0(H_{5,j0})&=\mathbf1_{\{j=1\}}.
 \end{aligned}
\]
The same conclusions hold upon interchanging the two angular variables.
\end{lemma}

\begin{proof}
Denote the quadratic form of $H_{\kappa,j0}$ by $Q_{\kappa,j}$. Write
$f=(1+x)^{j/2}p$, $w=(1+x)^j$ and $\lambda_j=(j+1)^2-1/4$. Integration by parts gives
\begin{equation}\label{eq:weightedrad}
 Q_{\kappa,j}[f]=\int_{-1}^1 w
 \{4(1-x^2)|p'|^2+(\lambda_j-\kappa V)p^2\}\,dx .
\end{equation}
We shall use the lower bound on the potential in \eqref{eq:brackV} to construct negative directions and the upper bound to estimate the dimension of a nonpositive subspace.

\textbf{Negative directions.}
Set $s=1-x^2$ and $G=1+4s$. For $(\kappa,j,m)=(1,1,1),(5,8,4)$ take
\[
 f=(1+x)^{(m+1)/2}G^{-m/2},\qquad
 L_f=4s(f')^2+\left(\tfrac34+\frac{2j^2}{1+x}
                   -\frac{39\kappa x^4}{G^2}\right)f^2 .
\]
In each case $f$ belongs to the corresponding form domain. Set $A=2^{m-1}(39\kappa-j^2-\tfrac34)$ and define $B$ by
\[
 \frac{L_f(x)+L_f(-x)}2
 =A\left(\frac{xs}{G^{m+1}}\right)'-\frac{s B(s)}{G^{m+2}} .
\]
The choice of $A$ makes the two sides agree at $x=1$. Using $f'/f=(m+1)/(2(1+x))+4mx/G$, substituting $x^2=1-s$ in the even part and cancelling $s$, we find that $B$ is a polynomial of degree at most three.
In both cases a direct computation of the constant term, the sum of the coefficients and the values of the second derivative at the endpoints gives
\[
 B(0)>0,\qquad B(1)>0,\qquad B''(0)<0,\qquad B''(1)<0 .
\]
Thus $B$ is positive and concave. Since the total derivative integrates to zero,
\[
 Q_{\kappa,j}[f]\le\int_{-1}^1L_f\,dx
 =-2\int_0^1\frac{s B(s)}{G^{m+2}}\,dx<0 .
\]
Moreover, $H_{1,00}W=0$. Hence for the functions $W_\pm=\max\{\pm W,0\}$, whose supports have disjoint interiors, we have
\[
 Q_{5,0}[W_\pm]=-4\int_{-1}^1 V W_\pm^2\,dx<0 .
\]
Thus the negative index of $Q_{5,0}$ is at least two.

\smallskip\noindent
\textbf{Dimension of a nonpositive subspace.}
Recall $\mathcal L=D_0-\tfrac54 V_+$ and $b=\sqrt{20/23}$ from the proof of Lemma~\ref{sphere:residual}. By \eqref{eq:brackV} we have $H_{5,00}\ge4\mathcal L$. Applying \eqref{eq:gapodd} separately on the two half-intervals shows that $Q_{5,0}$ is strictly positive on the subspace defined by $f(b)=f(-b)=0$.
These two conditions give $n_-+n_0\le2$. Thus $H_{5,00}$ has negative index two and trivial kernel.

We next prove that $Q_{1,2}$ and $Q_{5,9}$ are strictly positive. With $D=1+3s$ as before, put
\[
 \mathcal D_{\kappa,j}v=-4s v''-4\{j-(j+2)x\}v'+(\lambda_j-\kappa V_+)v .
\]
In \eqref{eq:weightedrad} write $p=v(p/v)$. For $v\in C^2[-1,1]$ strictly positive on the closed interval, integration by parts gives
\[
 Q_{\kappa,j}[f]\ge
 \int_{-1}^1 w\left\{4s v^2|(p/v)'|^2+
              \frac{\mathcal D_{\kappa,j}v}{v}p^2\right\}\,dx .
\]
For $a>0$ take $v=D^{-a/6}$. Then $v'/v=ax/D$. Using $2x=2-s-(1-x)^2$, we obtain
\[
 4D^2\frac{\mathcal D_{\kappa,j}v}{v}
 =8jaD(1-x)^2+
 \begin{cases}
  3D^2,&(\kappa,j,a)=(1,2,4),\\
  (45s-3)^2+38s^2+6,&(\kappa,j,a)=(5,9,13).
 \end{cases}
\]
Both expressions are strictly positive. The preceding integration by parts is first justified for smooth angular modes, since $sw=0$ at the endpoints.
Dropping the nonnegative derivative term, we obtain the conclusion on the whole form domain by density.

\smallskip\noindent
\textbf{The remaining modes.}
For $j'>j$ we have on the form domain of $Q_{\kappa,j'}$
\[
 Q_{\kappa,j'}[f]-Q_{\kappa,j}[f]
 =2(j'^2-j^2)\int_{-1}^1\frac{f^2}{1+x}\,dx>0\qquad(f\ne0).
\]
Thus the dimension of any nonpositive subspace for the higher angular mode is at most the negative index of the lower mode.

The function $W$ has exactly one zero in $(-1,1)$. For $H_{1,00}$, completing the square on each half-interval with the positive solution $|W|$
gives $Q_{1,0}[f]\ge0$ on the subspace defined by $f(0)=0$. Indeed, since $W'(0)>0$,
the boundary term $f^2W'/W$ tends to zero at the origin for smooth $f$, and the general case follows by density.
The negative direction for $Q_{1,1}$ now gives $n_-(H_{1,00})=1$. If $H_{1,00}f=0$,
then $(1-x^2)(f'W-fW')$ is constant and vanishes at the endpoints by smoothness on the sphere. Thus $f$ is a multiple of $W$.
Monotonicity in the angular frequency and the inequality $Q_{1,2}>0$ complete the proof for $\kappa=1$.

For $\kappa=5$, direct differentiation of the equation on the sphere shows that
\[
 (\re z_1)[2(1-x)W'-W/2],\qquad
 (\re z_2)[-2(1+x)W'-W/2]
\]
are nonzero elements of the kernels in the modes $(1,0)$ and $(0,1)$, respectively. The negative direction for $Q_{5,8}$ and the equality
$n_-(H_{5,00})=2$ imply that $H_{5,10}$ has negative index one and a one-dimensional kernel.
Thus for $2\le j\le8$ the negative index is one and the kernel is trivial. The assertion for the higher modes follows from $Q_{5,9}>0$.
Finally, replacing $x$ by $-x$ and using the evenness of $V$ gives the corresponding results for the modes $(0,l)$.
\end{proof}

We count the constant angular mode once and pair each mode $(j,0)$, $j>0$, with $(0,j)$.

\needspace{4\baselineskip}
\begin{proposition}[Negative indices and kernels]\label{sphere:kernels}
On the real doubly even subspace we have
\[
 n_-(H_1)=3,\quad \ker H_1=\RR W,\qquad
 n_-(H_5)=18,\quad \dim\ker H_5=3 .
\]
The kernel of $H_5$ is spanned by the three angular modes in Lemmas~\ref{sphere:positive} and~\ref{sphere:single}.
\end{proposition}

\begin{proof}
On the doubly even subspace only the cosine term survives in each angular mode. By the preceding two lemmas and the orthogonal decomposition,
\[
 n_-(H_1)=1+2,\qquad n_-(H_5)=2+2\cdot8,\qquad
 \dim\ker H_5=1+2 .
\]
If the sine terms are restored, the dimension of the kernel of $H_5$ is $4+2+2=8$.
Indeed, differentiating $q$ under the four coordinate rotations mixing the two real planes containing the respective circles gives four modes of type
$(1,1)$. Differentiating the conformal action along the gradients of the four coordinate functions on the sphere
gives four further elements of the kernel. Their cosine components are constant multiples of the two functions displayed in Lemma~\ref{sphere:single}.
The two rotations within the respective planes leave $q$ invariant.
\end{proof}

\subsection{Negative definiteness at the axisymmetric pole}\label{sphere:secgram}

By Proposition~\ref{sphere:kernels} we have $n_-(H_-)=3$, so Lemma~\ref{lem:test} calls for three test functions. At the pole $(1,0)$ the conformal factor is independent of the second angle. This allows us to choose the third test function orthogonal to the first two even after applying the operators in \eqref{eq:gram}.

Retain the constants $K,r$ of Subsection~\ref{sphere:section}. Take $p=(1,0)$ and set $u=\re z_1$ and $\Omega=1-u$. In this subsection the inner product $(\cdot,\cdot)$ and the norm $\|\cdot\|_2$ refer to the normalized spherical measure $dS/|\sphere|$. We use $D=-\Delta_{\sphere}+1$ to define the $H^1$ inner product $(F,G)_{H^1}=(F,DG)$ on smooth functions.
With $W$ as in Proposition~\ref{sphere:profile}, write
\[
 \begin{gathered}
 H_0=-\Delta_{\sphere}+\tfrac34,\quad V=\tfrac34W^4,\quad
 H_-=H_0-V,\quad H_+=H_0-5V,\\
 \mathcal B=\Omega^2H_+\Omega^2H_-,\qquad
 \mathfrak b(F,G)=(F,H_-G),\qquad
 D=H_0+\tfrac14,\quad \|F\|_{H^1}^2=(F,DF).
 \end{gathered}
\]
By \eqref{eq:conformal}, $L_+L_-\mathcal U_pF=\mathcal U_p\mathcal BF$.
Let $F_1,F_2,F_3$ be smooth, real-valued and doubly even, and set $Y_a=\mathcal BF_a$. The indices $a,b$ below run from $1$ to $3$. Define $G(\zeta)=C(\zeta)/|\sphere|$ and denote its coefficient matrices in order of increasing powers of $\zeta$ by $G_0,G_1,G_2$. By \eqref{eq:gram},
\begin{equation}\label{eq:gram4}
 G(\zeta)_{ab}=\mathfrak b(Y_a-\zeta F_a,Y_b-\zeta F_b)
              =(G_0+\zeta G_1+\zeta^2G_2)_{ab}.
\end{equation}

\needspace{5\baselineskip}
\subsubsection*{A sufficient condition for negative definiteness}

Let $\lambda_a>0$ and put $\Lambda=\diag(\lambda_1,\lambda_2,\lambda_3)$. If
$\mathcal BF_a=-\lambda_aF_a$, then $Y_a-\zeta F_a=-(\lambda_a+\zeta)F_a$.
To estimate the error when this identity holds only approximately, we set, for any three smooth real-valued functions $v_a$,
\[
 v=\sum_a v_a,\qquad y=\sum_a\lambda_a^{-1}\mathcal Bv_a,\qquad R=v+y .
\]
Consider the two quadratic forms
\begin{equation}\label{eq:twoforms}
 \mathcal P_s=-\mathfrak b(v,v)
   +s\big(2\mathfrak b(v,R)-\|R\|_{H^1}^2\big),\qquad s=0,1 .
\end{equation}
The forms agree when $R=0$. Even when $R\ne0$, their positivity controls all three coefficients in \eqref{eq:gram4}, including the mixed term.

\needspace{5\baselineskip}
\begin{lemma}[A criterion involving two quadratic forms]\label{lem:twoforms}
For $\xi=(\xi_1,\xi_2,\xi_3)\in\RR^3$ set $v_a=\xi_a F_a$. Suppose that $\mathcal P_0>0$ and $\mathcal P_1>0$ whenever $\xi\ne0$.
Then the three matrices $G_0,G_1,G_2$ in \eqref{eq:gram4} are strictly negative definite.
\end{lemma}
\begin{proof}
Since $D-H_-=V+1/4$ and $y=R-v$, we have
\[
 \begin{aligned}
 -\xi^tG_2\xi&=\mathcal P_0,\\
 -(\Lambda^{-1}\xi)^tG_0(\Lambda^{-1}\xi)
 &=-\mathfrak b(y,y)=\mathcal P_1+\big((V+\tfrac14)R,R\big)\ge\mathcal P_1.
 \end{aligned}
\]
As $\Lambda$ is invertible, both matrices $G_2,G_0$ are negative definite. Moreover, since
$\mathfrak b(F_a,Y_b)=(\Omega^2H_-F_a,H_+\Omega^2H_-F_b)$ is symmetric in $a,b$, we obtain
\[
 \begin{aligned}
 -\xi^tG_1\Lambda^{-1}\xi&=2\mathfrak b(v,y)
 =\mathcal P_0+\mathcal P_1+\|R\|_{H^1}^2>0\qquad(\xi\ne0).
 \end{aligned}
\]
Take any eigenvector $\xi$ of $-G_1$. Since $\xi^t\Lambda^{-1}\xi>0$, the corresponding eigenvalue is positive.
\end{proof}

\subsubsection*{Integration of spherical polynomials}

To evaluate these forms with a polynomial potential, we choose monomials adapted to both differentiation and integration. Put $t=|z_1|^2=(1+x)/2$,
$Z_j=\re(z_1^j)$ and $Z'_m=\re(z_2^m)$, and write
\[
 E^{(m)}_{jn}=Z_jZ'_m t^n,\quad j,n\ge0,\quad m=0,1,\qquad
 c_0=1,\quad c_j=1/2\ (j\ge1).
\]
For each $m$, consider the span of the monomials $E^{(m)}_{jn}$ with $j,n$ nonnegative integers. A monomial with a negative index is taken to be zero. We denote the Kronecker delta by $\delta_{ij}$.

\needspace{4\baselineskip}
\begin{lemma}[Monomials and their integrals]\label{lem:monomials}
Let $d=2n+j+m$. Fixing $m$ and suppressing the superscript, we have
\begin{equation}\label{eq:monoaction}
 \begin{aligned}
 H_0E_{jn}&=\big((d+1)^2-\tfrac14\big)E_{jn}-4n(n+j)E_{j,n-1},\\
 uE_{jn}&=c_j E_{j+1,n}+\tfrac12 E_{j-1,n+1}.
 \end{aligned}
\end{equation}
The spaces corresponding to distinct values of $m$ are orthogonal. Each is invariant under $H_0$ and under multiplication by $\Omega$ and by $t$. For a fixed $m$ we have
\begin{equation}\label{eq:monomoment}
 (E_{jn},E_{kl})=\delta_{jk}c_jc_m
 \frac{(j+n+l)!\,m!}{(j+n+l+m+1)!}.
\end{equation}
\end{lemma}
\begin{proof}
Regard $E_{jn}$ as the restriction to the sphere of a homogeneous polynomial of degree $d$ on $\RR^4$. The expression for the Laplacian in polar coordinates and the harmonicity of $Z'_m$ give
\[
 \Delta_{\RR^4}(Z_jZ'_m |z_1|^{2n})
 =4n(n+j)Z_jZ'_m|z_1|^{2n-2},\qquad
 \Delta_{\sphere}E_{jn}=4n(n+j)E_{j,n-1}-d(d+2)E_{jn}.
\]
This proves the first identity in \eqref{eq:monoaction}. The second follows from
$2\cos\alpha\cos(j\alpha)=\cos((j+1)\alpha)+\cos((j-1)\alpha)$, where the two terms on the right coincide for $j=0$.
In the coordinates $(t,\alpha,\beta)$ the normalized spherical measure is $(2\pi)^{-2}dt\,d\alpha\,d\beta$.
Integration in the two angular variables followed by the use of
\[
 \int_0^1t^q(1-t)^m\,dt=\frac{q!\,m!}{(q+m+1)!}
\]
gives \eqref{eq:monomoment}.
\end{proof}

\needspace{5\baselineskip}
\subsubsection*{Choice of the test functions}

Recall that $\bar W(x)=xU_*(x^2)$, where $U_*$ is constructed in Lemma~\ref{lem:polydata}, and that $\bar V=\tfrac34\bar W^4$.
Replacing $V$ by $\bar V$ in $H_\pm,\mathcal B,\mathfrak b$, we denote the resulting objects by
$\bar H_\pm,\overline{\mathcal B},\bar{\mathfrak b}$, respectively. For $\lambda>0$ we seek a function $F$ for which $\overline{\mathcal B}F$ is close to $-\lambda F$. With $I$ the identity operator, set
\[
 S_\lambda=I+\lambda^{-1}\overline{\mathcal B},\qquad \lambda>0.
\]

To minimize $\|S_\lambda F\|_{H^1}$ without admitting the trivial solution, we fix one coefficient of $F$.

\needspace{5\baselineskip}
\begin{lemma}[Orthogonal projection]\label{lem:projection}
Let $\lambda>0$ and let $P_0,\ldots,P_N$ be linearly independent real spherical polynomials. In the affine space $P_0+\spn\{P_1,\ldots,P_N\}$
there is a unique $F$ minimizing $\|S_\lambda F\|_{H^1}$. Writing $U_i=S_\lambda P_i$, we have
\begin{equation}\label{eq:projection}
 F=\sum_{i=0}^Nd_iP_i,\qquad d_0=1,\qquad
 \sum_{i=0}^N(U_j,DU_i)d_i=0\quad(1\le j\le N).
\end{equation}
\end{lemma}
\begin{proof}
Near the pole $p$ we have $\Omega=|z-p|^2/2$. Write $\operatorname{ord}_p P$ for the order of vanishing of $P$ at $p$, with $\operatorname{ord}_p0=+\infty$. This order is finite for any nonzero spherical polynomial.
Each application of $\bar H_\pm$ lowers the order by at most two, and each multiplication by $\Omega^2$ raises it by four. Thus
\[
 \operatorname{ord}_p(\overline{\mathcal B}P)\ge\operatorname{ord}_pP+4,\qquad
 \operatorname{ord}_p(S_\lambda P)=\operatorname{ord}_pP .
\]
Hence $S_\lambda$ is injective and the matrix $(U_j,DU_i)$ is positive definite. The system \eqref{eq:projection} determines a unique $F$,
and for $P\in\spn\{P_1,\ldots,P_N\}$ we have
\[
 \|S_\lambda(F+P)\|_{H^1}^2
 =\|S_\lambda F\|_{H^1}^2+\|S_\lambda P\|_{H^1}^2 .
\]
This proves minimality and uniqueness.
\end{proof}

We apply this minimization separately to three families of polynomials. Take the first two in the space corresponding to $m=0$ in Lemma~\ref{lem:monomials} and the third in the space corresponding to $m=1$. By degree we mean the least total degree of a polynomial on $\RR^4$ with the prescribed restriction to the sphere. Suppose that all the polynomials have degree at most $K$ and that $\lambda_a^{-1}\le K$.
Denote the corresponding minimizers by $F_a$. For $\xi\in\RR^3$ set $v_a=\xi_aF_a$, $v=\sum_a v_a$ and
\begin{equation}\label{eq:affine4}
 \bar R_a=S_{\lambda_a}F_a,\quad \bar R=\sum_a\xi_a\bar R_a,\quad
 A=\sum_a \xi_a^2\big(\|F_a\|_{H^1}^2+\|\bar R_a\|_{H^1}^2\big).
\end{equation}
In \eqref{eq:twoforms} we replace $V$ by $\bar V$ and subtract a term to allow for the error of approximation. Thus we put
\begin{equation}\label{eq:paired}
 p_s(\xi)=-\bar{\mathfrak b}(v,v)
  +s\big(2\bar{\mathfrak b}(v,\bar R)-\|\bar R\|_{H^1}^2\big)-\sqrt r\,A ,
 \qquad s=0,1 .
\end{equation}

\needspace{5\baselineskip}
\subsubsection*{Perturbation of the potential and a sum of squares}

Keeping the test functions fixed, we now show that the allowance $\sqrt r\,A$ covers the change in both forms as the potential varies from $\bar V$ to $V$.

\needspace{4\baselineskip}
\begin{lemma}[Perturbation of the potential]\label{sphere:potential}
For every $\xi$ in \eqref{eq:affine4} we have $\mathcal P_s\ge p_s(\xi)$, $s=0,1$.
\end{lemma}
\begin{proof}
Let $E=V-\bar V$. By Proposition~\ref{sphere:profile} and the product inequality,
\[
 \max(|V|_*,|\bar V|_*)<K-1,\qquad
 |E|_*\le3(|\bar W|_*+r)^3r\le Kr .
\]
Let $f\in C^3[-1,1]$ and let $Q$ be a spherical polynomial of degree at most $K+8$. Here $\nabla$ and $\Delta$ act on the sphere. Expansion in spherical harmonics and the bound $|\nabla x|\le2$ give
\begin{equation}\label{eq:multbound}
 \|f^{(j)}(x)Q\|_{H^1}
 \le 2K\|f^{(j)}\|_\infty\|Q\|_2+2\|f^{(j+1)}\|_\infty\|Q\|_2
 \le16K^{j+1}|f|_*\|Q\|_2\quad(0\le j\le2).
\end{equation}
Put $V_\theta=\bar V+\theta E$ for $0\le\theta\le1$ and use a subscript $\theta$ for the corresponding operators and forms.
For $\deg P\le K$ we have
\[
 \partial_\theta\mathcal B_\theta P
 =-\Omega^2 H_0(\Omega^2 EP)-5\Omega^4 EH_0P+10\Omega^4 EV_\theta P .
\]
To treat the first term, take $Q=\Omega^2P$ in the product formula
\[
 H_0(EQ)=EH_0Q+E'\big(8xQ-2\nabla x\cdot\nabla Q\big)-4E''(1-x^2)Q.
\]
Here $\nabla x\cdot\nabla Q$ has degree at most $\deg Q+2$, as is seen by expanding $\Delta(xQ)$.
We have $\|\Omega\|_\infty\le2$, $\|\nabla Q\|_2\le2K\|Q\|_2$ and
$\|H_0Q\|_2\le4K^2\|Q\|_2$. Absorbing the outer factor $\Omega^2$ into the polynomial and taking $f=EV_\theta$ in the last term, we obtain from \eqref{eq:multbound}
\[
 \|\partial_\theta\mathcal B_\theta P\|_{H^1}
 \le16^2K^3(4+9+4+20+10/K)|E|_*\|P\|_2
 \le K^5|E|_*\|P\|_2 .
\]

Write $R_\theta=v+\mathcal B_\theta\sum_a\lambda_a^{-1}v_a$ and denote by $\Phi_s(\theta)$ the value of \eqref{eq:twoforms}
with potential $V_\theta$. With $\tau=K^6|E|_*$, the Cauchy--Schwarz inequality gives
\[
 \|v\|_{H^1},\ \|R_0\|_{H^1}\le\sqrt{3A},\qquad
 \|\partial_\theta R_\theta\|_{H^1}\le\tau\sqrt{3A},\qquad
 \|R_\theta\|_{H^1}\le2\sqrt{3A}.
\]
Direct differentiation gives
\[
 \Phi_s'=(Ev,v-2sR_\theta)
 +2s\{\mathfrak b_\theta(v,\partial_\theta R_\theta)
                 -(R_\theta,\partial_\theta R_\theta)_{H^1}\}.
\]
Since $|\mathfrak b_\theta(P,Q)|\le K\|P\|_{H^1}\|Q\|_{H^1}$ and $\tau\le K^7r$, we obtain
\[
 |\Phi_s(1)-\Phi_s(0)|\le3\big(5|E|_*+2(K+2)\tau\big)A\le\sqrt r\,A .
\]
This proves the assertion since $\Phi_s(1)=\mathcal P_s$ and $\Phi_s(0)=p_s+\sqrt r\,A$.
\end{proof}

By angular orthogonality only the first two variables can contribute a mixed term to $p_s$. Denote by $B_s$ the symmetric bilinear form associated with $p_s$. Let $\varepsilon_1,\varepsilon_2,\varepsilon_3$ be the coordinate vectors of $\RR^3$ and put $h=\varepsilon_1+\varepsilon_2$.
For $s=0,1$ set
\begin{equation}\label{eq:signs}
 a_s=B_s(\varepsilon_1,h),\quad b_s=B_s(\varepsilon_2,h),\quad
 c_s=-B_s(\varepsilon_1,\varepsilon_2),\quad d_s=p_s(\varepsilon_3) .
\end{equation}

\needspace{5\baselineskip}
\begin{lemma}[A lower bound by a sum of squares]\label{lem:trialerror}
Fix $s\in\{0,1\}$ and $\mu\in\RR$. If $a_s,b_s,d_s\ge\mu$ and $c_s\ge0$, then $p_s(\xi)\ge\mu|\xi|^2$ for all $\xi\in\RR^3$.
\end{lemma}
\begin{proof}
By Lemma~\ref{lem:monomials} we have $B_s(\varepsilon_i,\varepsilon_3)=0$ $(i=1,2)$. Thus
\[
 p_s(\xi)=a_s\xi_1^2+b_s\xi_2^2+c_s(\xi_1-\xi_2)^2+d_s\xi_3^2 .
\]
Dropping the third term gives the asserted lower bound.
\end{proof}

The appendix provides polynomial families for which all four quantities in \eqref{eq:signs} are positive.

\needspace{6\baselineskip}
\begin{proposition}[Negative definiteness at the axisymmetric pole]\label{sphere:gram}
At the pole $p=(1,0)$ there exist three doubly even spherical polynomials $F_a$ such that the coefficient matrices in \eqref{eq:gram4},
denoted by $G_0,G_1,G_2$, are all strictly negative definite. In particular, $G(\zeta)<0$ for all $\zeta\ge0$.
\end{proposition}
\begin{proof}
Take the three families of polynomials of Lemma~\ref{lem:gramdata} and determine $F_a$ by \eqref{eq:projection}.
Applying Lemmas~\ref{sphere:potential} and~\ref{lem:trialerror} with the coefficients in \eqref{eq:signs}, we obtain $\mu>0$ such that
\[
 \mathcal P_s\ge p_s(\xi)\ge\mu|\xi|^2\qquad(s=0,1).
\]
Lemma~\ref{lem:twoforms} now gives the negative definiteness of each coefficient matrix.
\end{proof}

\subsection{A family of stationary solutions and the finite part of the mass}

The strict matrix inequalities persist as the pole moves. This leaves us free to choose a point where the shape changes to first order.

Let $W$ be the odd solution of Proposition~\ref{sphere:profile} and put $q(z)=(3/4)^{1/4}W(|z_1|^2-|z_2|^2)$. By \eqref{eq:sphere} and Lemma~\ref{lem:conformal}, each $R_\chi=\mathcal U_{p_\chi}q$ is a sign-changing stationary solution. We now use $x$ or $y$ for a point in $\RR^3$, $r$ for its length and $\omega$ for its direction.

We fix the leading coefficient by dilation and remove the dipole term by translation. The derivative of the resulting family then decays fast enough to be paired with the state itself.

\needspace{4\baselineskip}
\begin{lemma}[Normalization at infinity]\label{lem:tailQ}
Set $\chi_*=\pi/4$. For every $a_0>0$ there is a real analytic family of doubly even stationary solutions $\widehat Q_\chi$, $0<\chi<\chi_*$, obtained from $R_\chi$ by translation and critical scaling, such that
\begin{equation}\label{eq:tail}
 \widehat Q_\chi(y)=\frac{a_0}{r}+O(r^{-3}),\qquad
 \partial_\chi\widehat Q_\chi(y)=O(r^{-3}),\quad r=|y|\to\infty .
\end{equation}
On each compact subinterval the expansions may be differentiated to any fixed order in the parameter and in the space variables. Each spatial derivative improves the decay of the remainder by one power.
\end{lemma}
\begin{proof}
In \eqref{eq:stereo} take $p=p_\chi$ and write $\omega=y/r$. Set $A(\chi)=\sqrt2\,q(p_\chi)$ and $d_\chi=2\sqrt2\,\nabla_{\sphere}q(p_\chi)$, expressing the gradient in the chosen frame. The expansion $\sigma_p(y)=p+2\omega/r+O(r^{-2})$ gives
\begin{equation}\label{eq:rawtail}
 R_\chi(y)=\frac{A(\chi)}{r}+\frac{d_\chi\cdot\omega}{r^2}+O(r^{-3}).
\end{equation} By symmetry only the third component of $d_\chi$ can be nonzero. Since $W(0)=0$ and $W'>0$, we have $A(\chi)>0$. For $\ell>0$ and $b\in\RR^3$,
\[
 \ell^{1/2}R_\chi(\ell y+b)
 =\frac{A(\chi)}{\sqrt\ell\,r}
   +\frac{(d_\chi-A(\chi) b)\cdot\omega}{\ell^{3/2}r^2}
   +O(r^{-3}).
\]
We therefore take
\begin{equation}\label{eq:qhat}
 \ell_\chi=(A(\chi)/a_0)^2,\qquad b_\chi=d_\chi/A(\chi),\qquad
 \widehat Q_\chi(y)=\ell_\chi^{1/2}R_\chi(\ell_\chi y+b_\chi).
\end{equation}
This translation preserves double evenness. By \eqref{eq:stereo}, the function $r\widehat Q_\chi(r\omega)$ is real analytic in $r^{-1},\omega,\chi$ near $r^{-1}=0$. On a compact parameter interval one may take a common neighborhood of analyticity. Estimates for the derivatives of the Taylor remainder then give \eqref{eq:tail} and its differentiated forms. On bounded balls analyticity follows directly from \eqref{eq:qhat}. Together these facts also give the analyticity of the map $\chi\mapsto\widehat Q_\chi$ with values in $X_{\RR}$.
\end{proof}

The normalized states have infinite mass, but its divergent part is the same for each pole. To see how the finite part changes under normalization, we allow a dipole term in the expansion.

\needspace{4\baselineskip}
\begin{lemma}[Finite part of the mass]\label{lem:mass}
Let $F\in L^2_{\rm loc}(\RR^3)$ be real-valued and admit an expansion of the form \eqref{eq:rawtail} with leading coefficient $a\in\RR$ and dipole coefficient $d\in\RR^3$. Then the limit
\begin{equation}\label{eq:mass}
 \mathfrak m(F)=\lim_{B\to\infty}\left(\int_{|y|<B}|F(y)|^2\,dy-4\pi a^2B\right)
\end{equation}
exists and is invariant under translations and orthogonal transformations. For $\ell>0$ we have $\mathfrak m(\ell^{1/2}F(\ell\,\cdot))=\ell^{-2}\mathfrak m(F)$. The function $m(\chi)=\mathfrak m(\widehat Q_\chi)$ is real analytic on $(0,\chi_*)$ and satisfies
\begin{equation}\label{eq:massder}
 m'(\chi)=2\int_{\RR^3}\widehat Q_\chi\partial_\chi\widehat Q_\chi\,dy,
 \qquad \lim_{\chi\uparrow\chi_*}m(\chi)=+\infty .
\end{equation}
\end{lemma}
\begin{proof}
Since every spherical harmonic of degree one has mean zero on the sphere, we have
\[
 r^2F(r\omega)^2=a^2+2a\,d\cdot\omega/r+O(r^{-2}),\qquad
 \int_{\mathbb S^2}r^2F(r\omega)^2\,d\omega=4\pi a^2+O(r^{-2}).
\]
This proves the existence of the limit in \eqref{eq:mass}. For the translate $F(\cdot+b)$ a change of variables gives a ball centered at $b$. Its radial extent in the direction $\omega$ is
$B+b\cdot\omega+O(B^{-1})$. Thus the difference of the two integrals is
$a^2\int_{\mathbb S^2}b\cdot\omega\,d\omega+O(B^{-1})=o(1)$.
Invariance under orthogonal transformations is immediate. The leading coefficient after scaling is $a/\sqrt\ell$, so that
\[
 \int_{|y|<B}\ell F(\ell y)^2\,dy-4\pi a^2 B/\ell
 =\ell^{-2}\left(\int_{|z|<\ell B}F(z)^2\,dz-4\pi a^2\ell B\right).
\]

For $r>1$ we subtract $A(\chi)^2/r^2+2A(\chi) d_\chi\cdot\omega/r^3$
from $R_\chi^2$. The remainder is $O(r^{-4})$ uniformly near $\chi_*$. This bound on the remainder persists under analytic continuation in $\chi$ to a small complex neighborhood. Thus $\mathfrak m(R_\chi)$ is analytic in $\chi$. Since $A(\chi_*)=0$, we have $R_{\chi_*}\in L^2$, and this function does not vanish identically. By \eqref{eq:qhat},
\[
 m(\chi)=(a_0/A(\chi))^4\mathfrak m(R_\chi),\quad
 \mathfrak m(R_{\chi_*})=\|R_{\chi_*}\|_2^2>0 .
\]
This gives the asserted divergence. Moreover, \eqref{eq:tail} implies $\widehat Q_\chi\partial_\chi\widehat Q_\chi=O(r^{-4})$, so that we may differentiate directly in \eqref{eq:mass}. This proves \eqref{eq:massder}.
\end{proof}

The divergence at the nodal set makes the finite part of the mass nonconstant. By analyticity, we can find a point where its derivative is nonzero arbitrarily close to the pole at which we verified the spectral condition.

\needspace{4\baselineskip}
\begin{proposition}[Choice of the family of stationary solutions]\label{prop:family}
Fix $a_0>0$ as in Lemma~\ref{lem:tailQ}. There exist $s_0>0$ and a real analytic family of doubly even stationary solutions $Q_s$, $|s|\le s_0$, with the following properties. We suppress the parameter $s$ in the notation for the modes and use column notation for the linear map $N:\RR^4\to X$ defined by
\begin{equation}\label{eq:zeromodes}
 T=\partial_sQ_s,\qquad D=-\partial_3Q_s,\qquad
 R=-\frac{2}{a_0}\big(\tfrac12+x\cdot\nabla\big)Q_s,\qquad
 N=(T,D,R,iQ_s).
\end{equation}
Then $Q_s$ has the normalization of \eqref{eq:tail} and
\begin{equation}\label{eq:nonzero}
 U_s:=\int Q_s T\,dx=\tfrac12\frac{d}{ds}\mathfrak m(Q_s),\qquad
 |U_s|\ge |U_0|/2>0 .
\end{equation}
On $X_{\RR}$ the operators $L_\pm$ defined by $Q_s$ satisfy
\begin{equation}\label{eq:kernel}
 \ker L_+=\spn\{T,D,R\},\qquad \ker L_-=\RR Q_s,\qquad n_-(L_-)=3 .
\end{equation}
At $s=0$ the spectral condition \eqref{eq:spec} holds. If $s\ne s'$, then $Q_s\notin\orb(Q_{s'})$.
\end{proposition}
\begin{proof}
We first consider \eqref{eq:gram} for the unnormalized family $R_\chi$. Fix the three spherical test functions of Proposition~\ref{sphere:gram} and write $C_{\chi,0}+\zeta C_{\chi,1}+\zeta^2 C_{\chi,2}$ for the resulting matrix divided by the volume of the sphere. By Proposition~\ref{sphere:gram}, $C_{0,k}<0$ for $k=0,1,2$. Since the set of negative definite matrices is open, continuity allows us to choose $\chi_1\in(0,\chi_*)$ such that
\[
 C_{\chi,k}<0\qquad (0\le\chi\le\chi_1,\ k=0,1,2).
\]
For $\zeta\ge0$, multiplication by $1,\zeta,\zeta^2$, respectively, and summation give \eqref{eq:test}. By Proposition~\ref{sphere:kernels} and Lemma~\ref{lem:conformal}, the corresponding operator $L_-$ has negative index exactly three. Lemma~\ref{lem:test} yields \eqref{eq:spec}. Write $L_{\pm,Q}$ for the operators in \eqref{eq:ellops} at $Q$. For $\ell>0$ and $b$ parallel to the third axis define $(Uf)(x)=\ell^{1/2}f(\ell x+b)$. Then
\[
 L_{\pm,UQ}Uf=\ell^2U L_{\pm,Q}f,\qquad
 \langle L_{\pm,UQ}Uf,Uf\rangle=\langle L_{\pm,Q}f,f\rangle.
\]
Thus normalization merely replaces $\mu$ by $\ell^2\mu$ in the eigenvalue equations and preserves the signs of the quadratic forms.

By Lemma~\ref{lem:mass} and the identity theorem for real analytic functions, $m'$ cannot vanish identically on $(0,\chi_1)$. Choose $\chi_0\in(0,\chi_1)$ such that $m'(\chi_0)\ne0$ and put $Q_s=\widehat Q_{\chi_0+s}$. Take $0<s_0<\min\{\chi_0,\chi_1-\chi_0\}$ so small that $|m'(\chi_0+s)-m'(\chi_0)|\le |m'(\chi_0)|/2$ for $|s|\le s_0$. This gives \eqref{eq:nonzero}. Differentiating \eqref{eq:ell} with respect to the parameter and along translations and dilations, we see that the functions $T,D,R$ in \eqref{eq:zeromodes} all belong to $\ker L_+$. By Lemma~\ref{lem:tailQ},
\begin{equation}\label{eq:modeasym}
 R=r^{-1}+O(r^{-3}),\quad D=a_0\omega_3/r^2+O(r^{-4}),\quad T=O(r^{-3}).
\end{equation}
If $c_T T+c_D D+c_R R=0$ for real constants $c_T,c_D,c_R$, comparison of the first two terms in \eqref{eq:modeasym} gives $c_R=c_D=0$. Multiplying by $Q_s$ and integrating, we then obtain $c_TU_s=0$. The kernel dimensions in Proposition~\ref{sphere:kernels} and the identity $L_-Q_s=0$ now give \eqref{eq:kernel}.

Finally, if $Q_s=\grp_{\lambda,b,O,\vartheta} Q_{s'}$, comparison of the coefficients of $r^{-1}$ gives
$a_0=e^{i\vartheta}\sqrt\lambda\,a_0$. Since $a_0>0$, we have $\lambda=1$ and $e^{i\vartheta}=1$. Lemma~\ref{lem:mass} yields $\mathfrak m(Q_s)=\mathfrak m(Q_{s'})$. By \eqref{eq:nonzero} the finite part of the mass is strictly monotone, and hence $s=s'$.
\end{proof}

\section{Construction of the approximate solution}\label{rad:sec}

The states constructed above have distinct shapes. The task now is to make a solution move between them. The solvability conditions for the linearized equations will determine the low frequencies of the radiation.

Fix the family $Q_s$ of Proposition~\ref{prop:family}, decreasing $s_0$ if necessary. We use $T,D,R$ and $U_s$ as in \eqref{eq:zeromodes} and \eqref{eq:nonzero}. We first explain how to invert each of the operators in \eqref{eq:ellops} on the orthogonal complement of its kernel.
For either choice $L=L_\pm$ at $Q_s$, let $P_s$ denote the orthogonal projection in $X_{\RR}$ onto $\ker L$. If
$f\in X_{\RR}^*$ vanishes on $\ker L$, then
\begin{equation}\label{rad:inverse}
 Lu=f,\quad P_su=0
 \quad\Longleftrightarrow\quad
 u=\big[(-\Delta)^{-1}L+P_s\big]^{-1}(-\Delta)^{-1}f .
\end{equation}
Indeed, since $Q_s^4\in L^{3/2}$, approximation by smooth compactly supported functions and the local compact embedding show that
$(-\Delta)^{-1}L$ is a compact self-adjoint perturbation of the identity. Upon adding $P_s$, we obtain the identity on the kernel and an invertible operator on its orthogonal complement.
For either sign, the basis in \eqref{eq:kernel} and its Gram matrix depend real analytically on $s$, and hence so does $P_s$. A local Neumann series and compactness of the parameter interval show that the solution operator in \eqref{rad:inverse} is real analytic and uniformly bounded for $|s|\le s_0$.

Throughout this section we take $0<\epsilon\le\min\{1,s_0\}$ sufficiently small and write
\[
 t\ge 2,\qquad \tau=\log t,\qquad \rho=\sqrt t,\qquad
 s=s(t)=\epsilon\sin\tau,\qquad Q=Q_{s(t)}.
\]
In the estimates below, $L$ without a subscript denotes $\log(2t)$. Unless we fix $s$ explicitly, all members of the stationary family and their derivatives are evaluated at $s(t)$. The constants in this section are independent of $t$ and $\epsilon$.
We write $C_t^k E$ for the space of $k$ times continuously differentiable functions of time with values in $E$, and $C_t E=C_t^0 E$.
A dot denotes differentiation with respect to $t$, and $\partial_s$ denotes differentiation with respect to the parameter of the stationary family. Unless explicitly stated otherwise, time derivatives of physical fields are taken at fixed $x$. Set
\[
 \mathcal R(u)=i\partial_tu+\Delta u+\N(u).
\]
Since $\mathcal R(Q)=i\dot s T$, a correction of the form $i\dot s H$ cancels the first-order imaginary term if $L_-H=T$.
By \eqref{eq:nonzero} and \eqref{eq:kernel}, the right-hand side does not annihilate $\ker L_-$, so the equation has no solution in $X_{\RR}$. We first find a solution tending to a constant at infinity and then use the free evolution to supply this constant. The translation mode in the equation for the real part requires an additional spherical harmonic of degree one.

\needspace{5\baselineskip}
\subsection{The equation for the imaginary part and its asymptotic expansion}

Since $L_-1=-Q^4$, choosing the constant at infinity lets us impose the orthogonality condition in \eqref{rad:inverse}. The first two orders of the expansion will determine the accuracy of the cutoff approximation.

\needspace{4\baselineskip}
\begin{lemma}[The equation for the imaginary part]\label{rad:tail}
For $|s|\le s_0$, let $Q=Q_s$, $M=4\pi a_0$ and $C_s=-U_s/M$. There is a unique real-valued doubly even function $h_s\in\hd\cap\dot H^2$ satisfying
\[
 L_-h_s=T+C_sQ^4,\qquad \pair{h_s}{Q}=0.
\]
Set $H_s=h_s+C_s$. Then $L_-H_s=T$. There are a scalar $c_s$ and spherical harmonics $Y_l=Y_l(s,\omega)$ of degrees $l=1,2,3$ such that, as $r\to\infty$,
\begin{equation}
 \begin{aligned}
 T&=r^{-3}Y_2+r^{-4}Y_3+O(r^{-5}),\\
 h_s&=r^{-1}(c_s+Y_2/6)
  +r^{-2}(Y_1+Y_3/10-C_s a_0^4/2)+O(r^{-3}\log(2r)).
 \end{aligned}\label{rad:b1}
\end{equation}
The coefficients and $h_s$ depend real analytically on $s$.
The remainders satisfy the same bounds after any fixed number of differentiations in $s$, and each differentiation in $x$ gains one power of decay.
\end{lemma}

\begin{proof}
Integrating $-\Delta Q=Q^5$ over a ball and using \eqref{eq:tail}, we obtain
\[
 \int Q^5=-\lim_{b\to\infty}\int_{|x|=b}\partial_rQ\,dS=M,\qquad
 \int Q(T+C_sQ^4)=U_s+C_sM=0 .
\]
Since $T+C_s Q^4\in L^{6/5}\cap L^2$, formula \eqref{rad:inverse} gives a unique $h_s$, and $h_s$ depends real analytically on $s$ with values in $\hd$. Moreover, the relations
\[
 -\Delta h_s=T+C_sQ^4+Q^4h_s,\qquad
 \|Q^4h_s\|_2\le\|Q^4\|_3\|h_s\|_6
\]
show that $h_s$ is also real analytic with values in $\dot H^2$. By $\hd\cap\dot H^2\subset L^\infty$ and local elliptic regularity, $h_s$ is bounded and smooth. Since $L_-1=-Q^4$, we have $L_-H_s=T$.

Let $\widetilde T(y)=|y|^{-1}T(y/|y|^2)$ and define $\widetilde Q$ in the same way. By \eqref{eq:stereo} and the normalization in Lemma~\ref{lem:tailQ}, both functions extend smoothly to the origin and
\[
 \widetilde T=O(|y|^2),\qquad -\Delta\widetilde T=5\widetilde Q^4\widetilde T=O(|y|^2).
\]
Thus the homogeneous terms of degrees two and three in the Taylor expansion of $\widetilde T$ are harmonic. Returning to the original variables gives the first identity in \eqref{rad:b1}. We also use the identity
\[
 -\Delta(r^\alpha Y_l)
     =[l(l+1)-\alpha(\alpha+1)]r^{\alpha-2}Y_l .
\]
Choose a smooth radial function $\chi_\infty$ which vanishes for $r\le1$ and is equal to one for $r\ge2$. Set
$h^{(1)}=h_s-\chi_\infty r^{-1}Y_2/6$.
Since $h_s$ is bounded, $-\Delta h^{(1)}=O(\langle r\rangle^{-4})$. For $r\ge2$,
\[
 \int\frac{\langle z\rangle^{-4}}{|x-z|}\,dz
 \lesssim r^{-4}\int_{|w|<r/2}|w|^{-1}dw+r^{-1}\|\langle z\rangle^{-4}\|_1
 \lesssim r^{-1}.
\]
It follows that $h_s=O(r^{-1})$. Set $h^{(2)}=h^{(1)}-\chi_\infty r^{-2}(Y_3/10-C_sa_0^4/2)$.
Since $Q^4h_s=O(r^{-5})$ and $Q^4=a_0^4r^{-4}+O(r^{-6})$, we have $f=-\Delta h^{(2)}=O(\langle r\rangle^{-5})$. In both applications of the Newton potential, the difference between the solution and the potential is a harmonic function in $\hd$ and hence vanishes. On $|z|<r/2$,
\[
 |x-z|^{-1}=r^{-1}+r^{-2}\omega\cdot z+O(r^{-3}|z|^2),
 \qquad \int_{|z|<r/2}|z|^2|f(z)|\,dz\lesssim\log(2r).
\]
On the complement, the change of variables $z=rw$ shows that the integrals against $|f|$ of the kernel and of each of the first two terms in its expansion are $O(r^{-3})$. The two remaining coefficients in \eqref{rad:b1} are therefore given by $4\pi c_s=\int f$ and $4\pi Y_1=\int(\omega\cdot z)f(z)\,dz$.
We extend the real analytic families by their power series. In a sufficiently small common complex neighborhood the inverse in \eqref{rad:inverse} remains bounded, and the preceding estimates hold uniformly. Cauchy's formula and interior elliptic estimates on a fixed annulus after rescaling give the stated derivative bounds.
\end{proof}

\needspace{5\baselineskip}
\subsection{Free solutions with prescribed low-order terms}

We seek a free wave whose value at the origin reproduces $i\dot s C_s$, a periodic function of $\log t$ times $t^{-1}$. For an integer $j$, the oscillation $t^{ij}$ comes from the radial frequency variable $k>0$ through the identity $(t^{-1/2}k)^{-2ij}=t^{ij}k^{-2ij}$.

\needspace{4\baselineskip}
\begin{lemma}[Expansion of a free solution at the origin]\label{rad:free}
Let $(l,\alpha)$ be one of the pairs $(0,1),(1,2),(0,3/2),(2,5/2)$. Suppose that $p$ is $2\pi$-periodic and analytic in the strip $|\mi\tau|\le\pi+2$, with $\sup |p|\le C\epsilon$. In this lemma $Y_l$ denotes any fixed spherical harmonic of degree $l$ on $\mathbb S^2$. There exists a single initial datum $g$ with the following properties. For every integer $n\ge0$ we have $\|g\|_{H^n(\RR^3)}\lesssim_n\epsilon$. The free solution $v=S(t)g$ contains only this spherical harmonic, and its homogeneous Taylor term of degree $l$ at the origin is
\[
 (t^{-\alpha}p(\log t)+e(t))r^lY_l(\omega),\qquad
 |\partial_t^j e(t)|\lesssim_{j,N}\epsilon t^{-N}\quad(j,N\ge0).
\]
All lower-order terms vanish. To specify $g$, we use the unitary Fourier transform with kernel $(2\pi)^{-3/2}e^{-ix\cdot\xi}$. Equivalently, with kernel $e^{-2\pi i x\cdot\eta}$ the transform is $(2\pi)^{3/2}\widehat g(2\pi\eta)$ and the free multiplier is $e^{-4\pi^2 it|\eta|^2}$. Write $p(\tau)=\sum_{j\in\mathbb Z}p_j e^{ij\tau}$ and choose $\zeta\in C_c^\infty([0,\infty))$ equal to one near zero. Put $C_*=4\pi/(2\pi)^{3/2}$. In polar frequency coordinates $\xi=k\omega$, $k>0$, choose
\begin{equation}
 \begin{gathered}
 c_j=\frac{2(2l+1)!!\,p_j}
 {C_* i^l\Gamma(\alpha-ij)e^{-i\pi(\alpha-ij)/2}},\\
 \widehat g(k\omega)=\zeta(k)Y_l(\omega)
       k^{2\alpha-3-l}\sum_j c_j k^{-2ij}.
 \end{gathered}\label{rad:b2}
\end{equation}
Writing $m=2\alpha-3-l\in\{-1,0\}$, we have, for every integer $a\ge0$,
\begin{equation}
 \begin{aligned}
 |\nabla^a v(t,x)|&\lesssim_a \epsilon\rho^{-3-m-a}
                  &&(r\le 3\rho),\\
 \|v(t)\|_\infty&\lesssim\epsilon
 \begin{cases}\rho^{-2},&m=-1,\\\rho^{-3}L,&m=0,\end{cases}
 &\quad \|\nabla v(t)\|_\infty&\lesssim\epsilon\rho^{-3}L.
 \end{aligned}\label{rad:b3}
\end{equation}
\end{lemma}

\begin{proof}
The Fourier coefficient bound in the strip and Stirling's formula give
\[
 |p_j|\lesssim\epsilon e^{-(\pi+2)|j|},\qquad
 |c_j|\lesssim\epsilon(1+|j|)^{1/2-\alpha}e^{-2|j|}.
\]
Since $2m+2\ge0$ and $\zeta$ has compact support, it follows from \eqref{rad:b2} that for each fixed $n\ge0$ we have $\|g\|_{H^n}\lesssim_n\epsilon$.
Let $j_l$ be the spherical Bessel function of order $l$, so that $j_l(v)=v^l/(2l+1)!!+O(v^{l+2})$ at zero. Angular integration in the inverse Fourier transform gives the factor $4\pi i^l j_l(kr)Y_l(\omega)$. For $z=\alpha-ij$ we obtain, as $\delta\downarrow0$,
\[
 \int_0^\infty e^{-(\delta+it)k^2}k^{2z-1}\,dk
 =\tfrac12\Gamma(z)(\delta+it)^{-z}
 \longrightarrow\tfrac12\Gamma(z)e^{-i\pi z/2}t^{-\alpha}e^{ij\tau}.
\]
Substitution in \eqref{rad:b2} gives the desired coefficient. To estimate the part removed by the cutoff, let $y=k^2$. For integers $q\ge0$ and $N>\alpha+q$,
\[
 \left\|\partial_y^N\left[(1-\zeta(\sqrt y))y^{z+q-1}\right]\right\|_1
 \lesssim_{q,N}(1+|j|)^N .
\]
For $\delta>0$ we integrate by parts $N$ times and then let $\delta\downarrow0$. After summation in $j$, the time derivative of order $q$ of the error is $O_{q,N}(\epsilon t^{-N})$.

For each dyadic $k>0$, let $v_k$ be the part of $v$ selected by a smooth partition of unity on $k/2\le|\xi|\le2k$. In the Fourier integral for $\nabla^a v_k$, set $\xi=k\eta$ and factor out $k^{m+a}$ from the amplitude. Since $\sum_j|c_j|(1+|j|)^n\lesssim_n\epsilon$ for every $n$, the remaining amplitude is supported on a fixed annulus and its derivatives of order $n$ are $O_{a,n}(\epsilon)$. Its inverse Fourier transform thus has $L^1$ norm $O_a(\epsilon)$. Combining direct integration with the free dispersive estimate, we obtain
\[
 \|\nabla^a v_k\|_\infty\lesssim_a\epsilon k^{3+m+a}\min\{1,(tk^2)^{-3/2}\}.
\]
We sum separately over $k\le\rho^{-1}$ and $k>\rho^{-1}$. The second sum is bounded by
$\epsilon\rho^{-3}\sum_{\rho^{-1}<k\lesssim1}k^{m+a}$. This proves the global estimates. If $r\le3\rho$ and $k\rho\ge8$, then $|kx-2tk^2\eta|\ge tk^2/2$. Integration by parts in $\eta$ allows us to replace the exponent $3/2$ by any integer $N$. Taking $2N>3+m+a$ gives the first estimate in \eqref{rad:b3}.
\end{proof}

\needspace{5\baselineskip}
\subsection{Solvability conditions for the equation for the real part}

The free equation fixes the quadratic term of a radial wave once its value at the origin is prescribed. A wave of degree one lets us choose the derivative in the $x_3$ direction independently.

Let $b(t)=C_s\dot s$. We write $\langle f,g\rangle_{\rm ball}=\lim_{d\to\infty}\int_{|x|<d}fg$ whenever the limit exists.
We choose the phase coefficient $\theta$ and the coefficient $\beta$ of the linear term in the free solution to enforce orthogonality in the $T$ and $D$ directions, respectively. Define the forcing $F$ and the two coefficients by
\begin{equation}
 \begin{aligned}
 F&=-\ddot s\,h_s-\dot s^2\partial_s h_s+
           \tfrac56\dot b\,r^2 Q^4+2\dot s^2Q^3 H_s^2,\\
 \theta(t)&=-\int_t^\infty\frac{\int T F}{U_s}\,d\sigma,\qquad
 \beta(t)=-\frac{\langle D,F\rangle_{\rm ball}}{M}.
 \end{aligned}\label{rad:b4}
\end{equation}
In the integral defining $\theta$, the inner integral is over $\RR^3$, and all time-dependent quantities in the integrand are evaluated at $\sigma$. We write
\[
 P=\tfrac16\dot b\,r^2+\beta x_3,\qquad B=\theta Q+\dot s\,h_s .
\]
Let
\[
 G=-\partial_t B+5Q^4P+2Q^3(B+b)^2 .
\]

The polynomial $P$ in the forcing $G$ must also occur in the expansion of the free wave. The pairing with $D$ requires care because its leading term cancels only after angular integration.

\needspace{4\baselineskip}
\begin{lemma}[Orthogonality in the shape and translation directions]\label{rad:match}
The expressions in \eqref{rad:b4} are well defined. The functions $tb,t\theta,t^2\beta$ are periodic and analytic in $\tau$. On $|\mi\tau|\le\pi+3$ they are $O(\epsilon)$. There exist doubly even free solutions $v_0,v_1$, respectively a radial wave and a wave of degree one, such that $Z=v_0+v_1$ satisfies, for $j=0,1$,
\begin{equation}
        |\nabla^j(Z-ib-P)|\lesssim\epsilon t^{-3}
                          \langle r\rangle^{4-j}\quad(r\le3\rho).\label{rad:b5}
\end{equation}
Moreover, $L_-B=\dot s T+bQ^4$ and
\begin{equation}
 \int T G=0,\qquad \langle D,G\rangle_{\rm ball}=0 .\label{rad:b6}
\end{equation}
\end{lemma}

\begin{proof}
First take $\epsilon$ sufficiently small. We require that for $|\mi\tau|\le\pi+4$
the bound $|s|\le\epsilon e^{\pi+4}$ place the parameter in the common domain of analyticity of the stationary family and the functions in Lemma~\ref{rad:tail}, and that $|U_s|\ge |U_0|/2$. By \eqref{rad:b1}, there are spherical harmonics $Z_0,Z_2$ of degrees zero and two with coefficients of size $O(\epsilon)$ such that
\[
 t^2TF=O(\epsilon\langle r\rangle^{-4}),\qquad
 t^2DF=r^{-3}\omega_3(Z_0+Z_2)+O(\epsilon r^{-4})\quad(r\ge2).
\]
The leading term in the second expansion integrates to zero on every sphere, and the remainder is absolutely integrable. Set $P_*(\tau)=t^2(\int TF)/U_s$. Both $P_*$ and $t^2\langle D,F\rangle_{\rm ball}$ are bounded analytic functions in the strip, of size $O(\epsilon)$. They are $2\pi$-periodic because $s$, $t\dot s$ and $t^2\ddot s$ are $2\pi$-periodic functions of $\tau$. The change of variables $\sigma=te^v$ gives
\[
 t\theta=-\int_0^\infty e^{-v}P_*(\tau+v)\,dv,\qquad
 t^2\beta=-M^{-1}\langle D,t^2F\rangle_{\rm ball}.
\]
This also gives $|\theta|+t|\dot\theta|\lesssim\epsilon/t$.

In Lemma~\ref{rad:free} take $(l,\alpha)=(0,1),(1,2)$, with $Y_0=1$ and $Y_1=\omega_3$, and choose the periodic functions $itb$ and $t^2\beta$, respectively. Denote the corresponding free solutions by $v_0,v_1$ and the errors in their leading terms by $e_0,e_1$. Then
\[
 v_0(t,0)=ib+e_0,\qquad
 \partial_3v_1(t,0)=\beta+e_1,\qquad
 \Delta v_0(t,0)=\dot b-i\dot e_0 ,
\]
where $|e_0|+|e_1|+|\dot e_0|\lesssim\epsilon t^{-3}$. By radial symmetry, the quadratic term of $v_0$ is $r^2\Delta v_0(t,0)/6$. By \eqref{rad:b3},
\[\|\nabla^4v_0\|_{L^\infty(r\le3\rho)}+\|\nabla^3v_1\|_{L^\infty(r\le3\rho)}\lesssim\epsilon\rho^{-6}.\]
Expanding $v_0,v_1$ to orders three and two, respectively, and using parity, we obtain \eqref{rad:b5}.

Lemma~\ref{rad:tail} gives $L_-B=\dot sT+bQ^4$. Using
$B+b=\theta Q+\dot sH_s$, $L_+H_s=T-4Q^4H_s$ and $L_+Q=-4Q^5$, we obtain
\[
 G=F-\dot\theta Q+5Q^4\beta x_3-\theta\dot s L_+ H_s
                                      -(\theta^2/2)L_+ Q .
\]
For $V=T,D$ we have $L_+V=0$. Pairing the last two terms with $V$ on the ball of radius $d$
and integrating by parts, we obtain boundary terms of size $O(d^2(d^{-4}+d^{-3}))=o(1)$. Moreover, since $D=-\partial_3Q$,
\[
 \int_{|x|<d}DQ=-\tfrac12\int_{|x|=d}Q^2\omega_3\,dS
 =-\tfrac12a_0^2\int_{\mathbb S^2}\omega_3\,d\omega+O(d^{-2})\longrightarrow0 .
\]
Applying Green's formula to the linear function $x_3$ gives
\[
 \int5Q^4Vx_3=\lim_{d\to\infty}\int_{|x|=d}(V\omega_3-x_3\partial_rV)\,dS
 =\begin{cases}0,&V=T,\\ M,&V=D.\end{cases}
\]
Here we used $3a_0\int_{\mathbb S^2}\omega_3^2\,d\omega=4\pi a_0=M$. Hence \eqref{rad:b4} gives
\[
 \binom{\int TG}{\langle D,G\rangle_{\rm ball}}
 =\binom{\int TF-U_s\dot\theta}{\langle D,F\rangle_{\rm ball}+M\beta}=0 .
\]
\end{proof}

The cancellations in \eqref{rad:b6} leave the scaling direction $R$. Before imposing this last condition we must remove the slowly decaying terms of $G$, which can have a tail of order $r^{-1}$.

\needspace{4\baselineskip}
\begin{lemma}[The equation for the real part and the scaling direction]\label{rad:real}
There exists a doubly even real-valued function $A$ satisfying
\begin{equation}
                         L_+A=G .\label{rad:b7}
\end{equation}
For suitable spherical harmonics $f_l=f_l(\tau,\omega)$ and $g_l=g_l(\tau,\omega)$ of degree $l$, we have, as $r\to\infty$,
\[
 G=t^{-2}\{(f_0+f_2)/r+(g_0+g_1+g_3)/r^2+
                              O(\epsilon r^{-3}\log(2r))\},
\]
and the leading term $A_*=t^{-2}r(-f_0/2+f_2/4)$ of the solution satisfies
\[
 |\nabla^j\partial_t^k(A-A_*)|
 \lesssim_{j,k}\epsilon t^{-2-k}r^{-j}\log(2r)
 \qquad (r\ge2,\ j,k\ge0).
\]
For $r\le2$, we have $|\nabla^j\partial_t^k A|\lesssim_{j,k}\epsilon t^{-2-k}$.
\end{lemma}

\begin{proof}
By \eqref{rad:b1}, the expansion of $B$ contains only harmonics of degrees zero and two at order $r^{-1}$, and only harmonics of degrees zero, one and three at order $r^{-2}$. The term in $5Q^4P$ of order $r^{-2}$ is radial, and $Q^3(B+b)^2=O(\epsilon^2t^{-2}r^{-3})$. This proves the expansion of $G$, with coefficients analytic in $\tau$ and of size $O(\epsilon)$. With the cutoff $\chi_\infty$ from the proof of Lemma~\ref{rad:tail}, set
\[
 A_0=t^{-2}\chi_\infty(r)
 \left[r(-f_0/2+f_2/4)-g_0\log r+g_1/2+g_3/12\right].
\]
By $-\Delta\log r=-r^{-2}$ and the formula for spherical harmonics,
\[
 G_0=G-L_+A_0=O(\epsilon t^{-2}\langle r\rangle^{-3}\log(2+r)),\qquad
 \|G_0\|_{6/5}+\|G_0\|_2\lesssim\epsilon t^{-2}.
\]
We now prove $\int TG_0=\int DG_0=0$. By \eqref{rad:b6} it suffices, for $V=T,D$, to compute
\[
 \int_{|x|<d} V L_+A_0
 =\int_{|x|=d}(A_0\partial_r V-V\partial_r A_0)\,dS .
\]
For $V=T$ the right-hand side is $O(\epsilon t^{-2}d^{-1})$. For $V=D$ the only term that could have a nonzero limit is proportional to
$\int_{\mathbb S^2}\omega_3(-f_0/2+f_2/4)\,d\omega=0$, while the remaining terms are $O(\epsilon t^{-2}d^{-1}\log d)$.

A constant term enforces the last orthogonality condition, in the scaling direction $R$ from \eqref{eq:zeromodes}. For $V=T,D,R$,
\[
 \int V L_+1=\lim_{d\to\infty}\int_{|x|=d}\partial_rV\,dS
 =\begin{cases}0&V=T,D,\\-4\pi&V=R.\end{cases}
\]
Taking $\alpha_0(t)=-(4\pi)^{-1}\int RG_0$, we find that $G_0-\alpha_0 L_+1$ is orthogonal to $\ker L_+$. By \eqref{rad:inverse} there is a unique solution $A_{\rm d}$ in the $\hd$-orthogonal complement of the kernel. We then recover $A$ from
\[
 L_+A_{\rm d}=G_0-\alpha_0 L_+1,\qquad A=A_0+\alpha_0+A_{\rm d}.
\]
As in Lemma~\ref{rad:tail},
\[
 |\alpha_0|+\|A_{\rm d}\|_{\hd\cap\dot H^2}+\|A_{\rm d}\|_\infty
 \lesssim\epsilon t^{-2}.
\]
On $d<r<2d$ we rescale by $x=dy$. After multiplication by $d^2$ the right-hand side of the equation and its derivatives of any fixed order in $y$ are $O(\epsilon t^{-2})$. Interior elliptic estimates therefore give $|\nabla^j A_{\rm d}|\lesssim_j\epsilon t^{-2}\langle r\rangle^{-j}$. Analytic dependence on the parameter and the identity $t\partial_t=\partial_\tau$ give the estimates for the time derivatives.
\end{proof}

\subsection{The correction at the parabolic scale}

The possible linear growth of $A$ forces us to cut it off. We choose $r\sim\sqrt t$, where $A$ and $B$ are both $O(\epsilon t^{-3/2})$ and a time derivative of the cutoff has the same order as two spatial derivatives.

Fix a real-valued $\chi_{\rm cut}\in C_c^\infty([0,\infty))$ equal to one on $[0,1]$ and zero on $[2,\infty)$. Write $\chi=\chi_\rho=\chi_{\rm cut}(r/\rho)$. Lemmas~\ref{rad:match} and~\ref{rad:real} give the first approximation
\[
                   u_1=Q+Z+\chi(A+i B).
\]
To isolate the leading error introduced by the cutoff, recall the harmonic $Y_2$ and the scalar $c_s$ in \eqref{rad:b1}, and set
\[
 T_*=r^{-3}Y_2,\qquad B_*=r^{-1}\big[a_0\theta+\dot s(c_s+Y_2/6)\big]
\]
and write $[\Delta,\chi]v=2\nabla\chi\cdot\nabla v+v\Delta\chi$. We evaluate this expression only on the transition annulus $\rho\le r\le2\rho$ and extend it by zero elsewhere. Define the leading error $\mathcal R_*$ and its rescaled form $\mathcal F$ by
\begin{equation}
 \begin{aligned}
 \mathcal R_*={}&-\chi_t B_*+[\Delta,\chi]A_*\\
  &+i\big[(1-\chi)\dot s T_*+\partial_t(\chi A_*)+[\Delta,\chi] B_*\big]\\
      ={}&t^{-5/2}\mathcal F(\log t,x/\sqrt t).
 \end{aligned}\label{rad:b8}
\end{equation}
Here $A_*$ is extended by zero at the origin. Every term involving $T_*$ or $B_*$ vanishes in a neighborhood of the origin, so \eqref{rad:b8} involves no second derivative of $r^{-1}$ there.
By the formulas for $A_*,B_*,T_*$ and the periodicity of $t\theta$ and $t\dot s$, the function $\mathcal F$ is periodic and analytic in $\tau$ and contains only harmonics of degrees zero and two. Write $y=x/\sqrt t$. On $|y|<1$ it is $|y|$ times a sum of harmonics of these two degrees, and on $|y|>2$ it is $|y|^{-3}$ times a harmonic of degree two. Its second derivatives near the origin are $O(\epsilon |y|^{-1})$. Hence on $|\mi\tau|\le\pi+3$ we have
$\|\mathcal F(\tau)\|_{H^2_y}\lesssim\epsilon$.

Integrating backwards from infinity can introduce a term of order $\epsilon t^{-3/2}$ near the origin. Adding a free solution lets us cancel the low-order Taylor terms without changing the inhomogeneous equation.

\needspace{4\baselineskip}
\begin{lemma}[Correction at the parabolic scale]\label{rad:parabolic}
Let $S_y$ denote the free group acting on the $y$ variable. Define the time-dependent correction $W$ and its rescaled profile $J$ by
\begin{equation}
 \begin{aligned}
 W(t)&=-i\int_t^\infty S(t-\sigma)\mathcal R_*(\sigma)\,d\sigma
            =t^{-3/2}J(\tau,x/\sqrt t),\\
 J(\tau,y)&=-i\int_1^\infty u^{-5/2} S_y(1-u)
            [\mathcal F(\tau+\log u,\cdot/\sqrt u)](y)\,du .
 \end{aligned}\label{rad:b9}
\end{equation}
Then $W$ satisfies
\begin{equation}
 \begin{gathered}
 (i\partial_t+\Delta)W=-\mathcal R_*,\qquad
 \|W\|_\infty\lesssim\epsilon\rho^{-3},\quad
 \|W\|_2\lesssim\epsilon\rho^{-3/2},\quad
 \|\nabla W\|_2\lesssim\epsilon\rho^{-5/2},\\
 \left[\Delta_y+i(\partial_\tau-3/2-y\cdot\nabla_y/2)\right]J
                 =-\mathcal F .
 \end{gathered}\label{rad:b10}
\end{equation}
There exists a doubly even free solution $v_2$ with $\|v_2(0)\|_{H^2}\lesssim\epsilon$ such that, setting $w_2=W+v_2$, we have
\begin{equation}\label{rad:b12}
 |\nabla^j w_2|\lesssim\epsilon\rho^{-6}\langle r\rangle^{3-j}
 \qquad (j=0,1,\ r\le\rho).
\end{equation}
\end{lemma}

\begin{proof}
The change of variables $\sigma=tu$ and the scaling law for the free group give the second representation in \eqref{rad:b9}. Since
\[
 \|\mathcal F(\tau+\log u,\cdot/\sqrt u)\|_{H^2}\lesssim\epsilon u^{3/4},
 \qquad \|J\|_{H^2}\lesssim\epsilon\int_1^\infty u^{-7/4}du,
\]
both integrals converge absolutely in $H^2$. If we replace the upper limit of the time integral by a finite $T'$ and denote the resulting function by $W_{T'}$, then
\[
 (i\partial_t+\Delta)W_{T'}=-\mathcal R_*,\qquad
 \|W-W_{T'}\|_{H^2}\lesssim\epsilon\int_{T'}^\infty\sigma^{-7/4}d\sigma\to0 .
\]
By strong continuity of the free group and of dilations on $H^2$, we have $W\in C_tH^2$. Passing to the limit in the sense of distributions gives
$iW_t=-\Delta W-\mathcal R_*\in C_tL^2$. Substitution of the self-similar variables gives \eqref{rad:b10} and
$\|\nabla^2W\|_2\lesssim\epsilon\rho^{-7/2}$.

In a slightly narrower strip, the integral representation gives bounds for $\partial_\tau^j J$ in $H^2$ for each fixed order. Applying local elliptic estimates to \eqref{rad:b10} and all its time derivatives gives first $H^3_{\rm loc}$ and then $H^4_{\rm loc}$ bounds. To estimate the remainder of order three, write near the origin
$\mathcal F=|y|(Y_0+Y_2)$ and set
\[
 K=-\sum_{l=0,2}\frac{|y|^3Y_l}{12-l(l+1)},\qquad
 \Delta K=-\mathcal F.
\]
Thus $\Delta(J-K)=-i(\partial_\tau-3/2-y\cdot\nabla/2)J$ belongs to $H^3$ near the origin,
whence $J-K\in H^5_{\rm loc}\subset C^3$. Since $\mathcal F$ contains only harmonics of degrees zero and two, \eqref{rad:b9} gives $J(\tau,-y)=J(\tau,y)$. Let $p(\tau)$ be the constant term of the Taylor expansion of $J-K$ at the origin. Write its quadratic term as the sum of a radial part with coefficient $q_0(\tau)$ and a harmonic part with angular factor $q_2(\tau,\cdot)$. The bound $|K|+|y||\nabla K|\lesssim\epsilon |y|^3$ now gives
\begin{equation}
 J(\tau,y)=p(\tau)+|y|^2\big[q_0(\tau)+q_2(\tau,y/|y|)\big]
                         +O(\epsilon |y|^3),\label{rad:b11}
\end{equation}
where the gradient of the remainder is $O(\epsilon |y|^2)$. The preceding estimates hold uniformly for $|\mi\tau|\le\pi+2$. Evaluation at the origin of a function and its second derivatives is continuous on $H^5$ of a ball centered there. Applying these functionals to $J-K$ shows that $p$ and the spherical harmonic coefficients of $q_2$ satisfy the hypotheses of Lemma~\ref{rad:free}.

For $(l,\alpha)=(0,3/2),(2,5/2)$ we apply Lemma~\ref{rad:free}, working componentwise in the space of spherical harmonics of degree two.
Choose the sum $v_2$ of the corresponding free waves to cancel the constant term $t^{-3/2}p$ and the harmonic quadratic term $t^{-5/2}r^2q_2$ of $W$. The errors in their coefficients and the time derivatives of these errors are $O(\epsilon t^{-4})$.
Since $\mathcal F$ is doubly even, so are the corresponding harmonics and $v_2$.
The equation for $w_2$ holds pointwise at the origin. Indeed, $K$ is $C^2$ there with vanishing second derivatives, and the local bounds for $J-K$ and its $\tau$ derivative give continuous representatives of the remaining terms. Since $\mathcal F(\tau,0)=0$, we obtain
\[
 \Delta w_2(t,0)=-i\partial_t w_2(t,0)=O(\epsilon t^{-4}) .
\]
Since the radial quadratic term is $r^2\Delta w_2(t,0)/6$, it too satisfies the required estimate.
By \eqref{rad:b3} the remainder after Taylor expansion of the free wave through degree three and its gradient are $O(\epsilon\rho^{-7}r^4)$ and $O(\epsilon\rho^{-7}r^3)$, respectively. Combining this with \eqref{rad:b11} and using $r\le\rho$ gives \eqref{rad:b12}.
\end{proof}

\subsection{The error of the approximate solution}

The free Schr\"odinger operator applied to $w_2$ cancels $\mathcal R_*$, while \eqref{rad:b12} controls the contribution of $w_2$ to the nonlinearity near the origin.

Write $u_{\rm a}=u_1+w_2=Q+a+ic$, where $a,c$ are real-valued, and set $\mathcal E=\mathcal R(u_{\rm a})$. Let $d=a^2+c^2$. Expanding in powers of $a,c$, we find that the real and imaginary parts of the terms of total degree at least three in $(Q+a+ic)((Q+a)^2+c^2)^2$ are, respectively,
\[
 \begin{aligned}
 N_3^{(1)}&=Q^2(10a^3+6ac^2)+Q(5a^4+6a^2c^2+c^4)+ad^2,\\
 N_3^{(2)}&=Q^2(6a^2c+2c^3)+4Qac d+cd^2 .
 \end{aligned}
\]
We now use \eqref{rad:b7}, \eqref{rad:b8} and \eqref{rad:b10} to write the residual as
\begin{equation}
 \begin{aligned}
 \re\mathcal E={}&-\chi_t(B-B_*)+[\Delta,\chi](A-A_*)\\
 &+5Q^4(\re Z-\chi P+\re w_2)
     +2Q^3[c^2-\chi(B+b)^2]+10Q^3a^2+N_3^{(1)},\\
 \mi\mathcal E={}&(1-\chi)\dot s (T-T_*)+\partial_t[\chi(A-A_*)]
             +[\Delta,\chi](B-B_*)\\
 &+Q^4(\mi Z-\chi b+\mi w_2)+4Q^3ac+N_3^{(2)} .
 \end{aligned}\label{rad:b13}
\end{equation}
To obtain \eqref{rad:b13}, combine the linear and quadratic terms with $\chi L_+A$ and $\chi L_-B$ in the real and imaginary parts, respectively. Then use $L_-B=\dot sT+bQ^4$ from Lemma~\ref{rad:match} and subtract $\mathcal R_*$.

Where $\chi=1$, the decay of $Q$ offsets the growth in $r$ of the remainders in \eqref{rad:b5} and \eqref{rad:b12}.

\needspace{4\baselineskip}
\begin{lemma}[The residual in the interior region]\label{rad:inner}
For $r\le\rho$,
\[
                |\mathcal E|+\langle r\rangle|\nabla\mathcal E|
                      \lesssim\epsilon L\,\rho^{-6}
                      \qquad\text{almost everywhere}.
\]
\end{lemma}
\begin{proof}
Write $R_x=\langle r\rangle$ and $[f]=|f|+R_x|\nabla f|$, so that $[fg]\le [f][g]$. Set
$\mathcal D=Z-ib-P+w_2$. By \eqref{rad:b5}, \eqref{rad:b12} and Lemma~\ref{rad:real},
\[
 \begin{aligned}
 {}[\partial_t(A-A_*)]&\lesssim\epsilon L\rho^{-6},
 & [\mathcal D]&\lesssim\epsilon\rho^{-6}R_x^4,\\
 {}[a]&\lesssim\epsilon\rho^{-4}R_x^2,& [c]&\lesssim\epsilon\rho^{-2}.
 \end{aligned}
\]
Indeed, in the interior region $a=A+P+\re\mathcal D$ and $c=B+b+\mi\mathcal D$. For $r\ge2$, we have $\log(2r)\lesssim R_x$, whence $[A]\lesssim\epsilon\rho^{-4}R_x$. Near the origin, $rY_2$ has bounded first weak derivatives. Substituting
$c^2-(B+b)^2=(2c-\mi\mathcal D)\mi\mathcal D$ in \eqref{rad:b13}, we obtain
\[
 \begin{aligned}
 {}[\mathcal E]&\lesssim\epsilon L\rho^{-6}+R_x^{-4}[\mathcal D]
 +\epsilon\rho^{-2}R_x^{-3}([\mathcal D]+[a])
 +\sum_{k=3}^5R_x^{k-5}(\epsilon\rho^{-2})^k\\
 &\lesssim\epsilon L\rho^{-6}
   +\epsilon^2(\rho^{-8}R_x+\rho^{-6}R_x^{-1})\lesssim\epsilon L\rho^{-6}.
 \end{aligned}
\]
Here we used $1\le R_x\le2\rho$.
\end{proof}

Since $\|\langle r\rangle^{-1}\|_{L^2(r\le\rho)}\lesssim\rho^{1/2}$, the interior estimate gives a gradient bound of order $\epsilon L\rho^{-11/2}$ in $L^2$. Outside the ball we recover the same rate using the energy of the free waves.

\needspace{4\baselineskip}
\begin{lemma}[The residual in the exterior region]\label{rad:outer}
For $r\ge\rho$ we have
\begin{equation}
 \|\nabla\mathcal E\|_{L^2(r\ge\rho)}\lesssim\epsilon L\rho^{-11/2},
 \quad
 \int_{r\ge\rho}r^{-j}|\mathcal E|\,dx
      \lesssim\epsilon L\rho^{-3-j}\quad(j=1,2,3).\label{rad:b15}
\end{equation}
\end{lemma}
\begin{proof}
Fix $j\in\{1,2,3\}$. If $|f|+r|\nabla f|\le A' r^{-4}$ for $r\ge\rho$, direct integration gives
\[
 \|\nabla f\|_{L^2(r\ge\rho)}\lesssim A'\rho^{-7/2},\qquad
 \int_{r\ge\rho}r^{-j}|f|\,dx\lesssim A'\rho^{-1-j}.
\]
On $\rho\le r\le2\rho$, formula \eqref{rad:b1} and Lemma~\ref{rad:real} give
\[
 |\nabla^m\partial_t^n(B-B_*)|+L^{-1}|\nabla^m\partial_t^n(A-A_*)|
 \lesssim_{m,n}\epsilon\rho^{-4-m-2n}.
\]
Thus for the terms in \eqref{rad:b13} involving derivatives of the cutoff, as well as for $\partial_t[\chi(A-A_*)]$, we may take
$A'=C\epsilon L\rho^{-2}$. Since $T-T_*=O(r^{-4})$, the term $(1-\chi)\dot s(T-T_*)$ satisfies the same bound.

All norms below are taken over $r\ge\rho$. Write $v=a+ic$ and $v^\sharp=v-\chi[A+P+i(B+b)]$.
For $z=v,v^\sharp$, it follows from \eqref{rad:b3}, \eqref{rad:b10} and the estimates on the transition annulus that
\[
 \|z\|_\infty\lesssim\epsilon\rho^{-2},\qquad
 \|\nabla(z-W)\|_\infty\lesssim\epsilon L\rho^{-3},\qquad
 \|z\|_{H^1}\lesssim\epsilon .
\]
Indeed, on the annulus we have $|A|+|B|+\rho(|\nabla A|+|\nabla B|)\lesssim\epsilon\rho^{-3}$ and
$|P|+|b|+\rho|\nabla P|\lesssim\epsilon\rho^{-2}$.
On the annulus, the term $\chi Q^3(B+b)^2$ and $r$ times its gradient are $O(\epsilon^2\rho^{-7})$. This term vanishes for $r>2\rho$, so the same integration argument applies. For $1\le k\le5$ let each $z_\nu$ be a real or imaginary part of $v^\sharp$ if $k=1$, and of $v$ if $k\ge2$. Each remaining term is a constant multiple of a product of the form
\[
 M_k=Q^{5-k}\prod_{\nu=1}^k z_\nu .
\]
For $k=1,2$ we use the supremum bounds and integrate directly. For $k\ge3$ we estimate two factors in $L^2$. Thus
\[
 \int_{r\ge\rho}r^{-j}|M_k|\,dx\lesssim\epsilon^k
 \begin{cases}
 \rho^{-2k}\displaystyle\int_\rho^\infty r^{k-3-j}dr,& k=1,2,\\
 \rho^{k-5-j-2(k-2)},& k=3,4,5
 \end{cases}
 \lesssim\epsilon\rho^{-3-j}.
\]
When the gradient falls on $Q^{5-k}$ and $k<5$, the corresponding term is bounded by
$\epsilon^k\rho^{-2k}\|r^{k-6}\|_2\lesssim\epsilon^k\rho^{-9/2-k}$. For $k=5$ this term vanishes.
When the gradient falls on a perturbation factor, we split $z=(z-W)+W$ for $k\le2$ and use the $H^1$ bound directly for $k\ge3$. Hence
\[
 \begin{aligned}
 \|Q^{5-k}\nabla z_\nu\|_2
 &\lesssim\epsilon
 \begin{cases}
 L\rho^{-3}\rho^{k-7/2}+\rho^{k-5}\rho^{-5/2}, & k=1,2,\\
 \rho^{k-5}, & k=3,4,5 .
 \end{cases}
 \end{aligned}
\]
Multiplying by $(\epsilon\rho^{-2})^{k-1}$, we obtain $O(\epsilon L\rho^{-11/2})$ in both cases. This proves \eqref{rad:b15}.
\end{proof}

We combine the two regions and record the bounds needed to pass to an exact solution. In particular, we isolate the leading imaginary perturbation near the stationary state.

\needspace{4\baselineskip}
\begin{proposition}[The approximate solution]\label{prop:approx}
For all sufficiently small $\epsilon>0$, there exist a doubly even function $g\in H^1$ and an approximate solution $u_{\rm a}$ satisfying
\[
 \|g\|_{H^1}\lesssim\epsilon,\qquad
 \|u_{\rm a}-Q-S(t)g\|_{\hd}\lesssim\epsilon t^{-1}.
\]
Set $p=u_{\rm a}-Q$ and $p_0=i(\theta Q+\dot s H_s)$. On $[2,\infty)$ we have
$p\in C_tH^2\cap C_t^1L^2$, $\mathcal R(u_{\rm a})\in C_tX$ and
\[
 \begin{gathered}
 \|\mathcal R(u_{\rm a})\|_X\lesssim\epsilon L t^{-11/4},
 \qquad |\theta|+t|\dot\theta|\lesssim\epsilon/t,\\
 t\|p\|_\infty+\|p\|_{H^1}+\|\nabla p\|_3+\|\nabla p\|_{30/13}
 \lesssim\epsilon,\\
 |p-p_0|+\langle r\rangle|\nabla(p-p_0)|
 \lesssim\epsilon t^{-2}\langle r\rangle^2\qquad(r\le\rho).
 \end{gathered}
\]
\end{proposition}

\begin{proof}
Let $g=v_0(0)+v_1(0)+v_2(0)$, with the free waves from Lemmas~\ref{rad:match} and~\ref{rad:parabolic}. Then $g$ is doubly even, $S(t)g=v_0+v_1+v_2$, and Lemma~\ref{rad:free} gives $\|g\|_{H^2}\lesssim\epsilon$.
The identity $p=S(t)g+W+\chi(A+iB)$ and Lemma~\ref{rad:parabolic} give $p\in C_tH^2\cap C_t^1L^2$.
Moreover,
\[
 \mathcal E=i\dot sT-\mathcal R_*+
 (i\partial_t+\Delta)[\chi(A+iB)]+\N(Q+p)-\N(Q).
\]
The first three terms on the right are continuous in $H^1$. Every term in the expansion of the last difference contains $p$ or $\bar p$.
The product estimates in $H^2$ and the inclusion $Q\in C_t W^{1,\infty}$ therefore give $\mathcal E\in C_t X$.
Lemmas~\ref{rad:inner} and~\ref{rad:outer} yield
\[
 \|\mathcal E\|_X^2\lesssim\epsilon^2L^2
 \left(\rho^{-12}\int_0^\rho\frac{r^2}{1+r^2}dr+\rho^{-11}\right)
 \lesssim\epsilon^2L^2t^{-11/2}.
\]
The proof of Lemma~\ref{rad:match} gives the estimate for $\theta$. Recall $[f]=|f|+\langle r\rangle|\nabla f|$ and $\mathcal D=Z-ib-P+w_2$ from the proof of Lemma~\ref{rad:inner}. Since $b=C_s\dot s$, we have in the interior region
\[
 p-p_0=A+P+\mathcal D,\qquad
 [A]+[P]\lesssim\epsilon\rho^{-4}\langle r\rangle^2,\qquad
 [\mathcal D]\lesssim\epsilon\rho^{-6}\langle r\rangle^4.
\]
Since $\langle r\rangle\le 2\rho$ there, these estimates give the claimed bound for $p-p_0$.

By \eqref{rad:b1} and Lemma~\ref{rad:real}, on $r\le2\rho$ we have, for $j=0,1,2$,
\[
 |\nabla^j(\chi B)|\lesssim\epsilon\rho^{-2}\langle r\rangle^{-1-j},\qquad
 |\nabla^j(\chi A)|\lesssim\epsilon\rho^{-4}\langle r\rangle^{1-j}.
\]
Integration gives
\[
 \|\chi B\|_2+\rho^{1/2}\|\nabla(\chi B)\|_{H^1}
 +\|\chi A\|_2+\rho\|\nabla(\chi A)\|_{H^1}
 \lesssim\epsilon\rho^{-3/2}.
\]
Combining this with \eqref{rad:b10} and $\|\nabla^2W\|_2\lesssim\epsilon\rho^{-7/2}$,
we obtain $\|p-S(t)g\|_{\hd}\lesssim\epsilon\rho^{-2}$ and $\|p\|_{H^2}\lesssim\epsilon$.
Hence $\nabla p\in L^q$ for $2\le q\le6$, with norm $O(\epsilon)$.
Finally, \eqref{rad:b3}, \eqref{rad:b10} and the preceding pointwise bounds give $\|p\|_\infty\lesssim\epsilon/t$.
\end{proof}

The residual is integrable in time, but even a small forcing can excite growing modes. The next step is to control these modes without losing the prescribed motion along the stationary family.

\section{Dynamics near the stationary family}\label{sec:dynamics}
We seek a solution close to the approximation of Proposition~\ref{prop:approx} by solving backwards from a terminal time. To obtain estimates independent of that time, we separate the directions of exponential growth and decay from those controlled by the energy.

\subsection{Spectral decomposition of the linearized operator}

We work with the family of stationary solutions constructed in Proposition~\ref{prop:family}. The use of orthogonality conditions to control a perturbation by the second variation of the energy goes back to the stability theory of Weinstein~\cite{Weinstein} and Grillakis, Shatah and Strauss~\cite{GSS}. For the sign-changing states considered here, the second variation has negative directions even after the zero modes have been removed.

Recall the real Hilbert space $X$ of doubly even functions from Subsection~\ref{sec:basis}. We take all derivatives of $\N$ over the reals. For a stationary state $P$ we have $D\N(P)v=3|P|^4v+2|P|^2P^2\bar v$. For $v,w\in X$, set
\[
 \begin{aligned}
 \mathcal L_P&=-\Delta-D\N(P),\qquad A_P=-i\mathcal L_P,\\
 \Qq_P[v,w]&=\re\int_{\RR^3}\big(\nabla v\cdot\nabla\bar w-D\N(P)v\,\bar w\big)\,dx,\qquad
 \Qq_P[v]=\Qq_P[v,v].
 \end{aligned}
\]
We distinguish the distributional action $A_P:X\to\dnorm$ from the generator on $X$. The generators have the common domain
\[
 \mathcal D=\{v\in X:\Delta v\in X\},\qquad
 \|v\|_{\mathcal D}=\|v\|_X+\|\Delta v\|_X .
\]
We first take $P=Q_0$. Throughout the quotient argument, $L_\pm$ and the modes $T,D,R$ in \eqref{eq:zeromodes} are evaluated at $s=0$. Set $A=A_{Q_0}$ and $K=\ker A$, and let $\pi:X\to X/K$ be the quotient map. On the domain $D(\bar A)=\pi\mathcal D$ we define $\bar A\pi v=\pi Av$. On complexified spaces we use the Hermitian extension of the energy form, linear in its first argument.

\needspace{5\baselineskip}
\subsubsection*{The energy form on the quotient}

A vector $v\notin K$ with $Av\in K$ would give a zero eigenvector on the quotient. The tails of the zero modes and the pairing in \eqref{eq:nonzero} rule this out. At nonzero frequencies we use \eqref{eq:spec}.

\needspace{4\baselineskip}
\begin{lemma}[Spectrum on the imaginary axis in the quotient]\label{dyn:imag}
The operator $A$ generates a strongly continuous group preserving $\Qq_{Q_0}$. On $X/K$ the form has a bounded invertible Riesz representative and negative index $21$.
The complexification of $\bar A$ has no eigenvalue at zero. Every eigenvector corresponding to a nonzero purely imaginary eigenvalue has positive energy.
\end{lemma}

\begin{proof}
By the Sobolev inequality,
\[
 \|Vv\|_X\lesssim(\|V\|_\infty+\|\nabla V\|_3)\|v\|_X,\qquad
 \|Vv\|_{\dnorm}\lesssim\|V\|_{3/2}\|v\|_X .
\]
By \eqref{eq:tail}, the norms on the right are finite for each entry of $D\N(Q_0)$.
Thus $A$ is a bounded perturbation of the free generator $i\Delta$. Moreover, if $v\in X$ and $Av=0$, then $\Delta v=-D\N(Q_0)v\in X$. For $v\in\mathcal D$ we have $\mathcal L_{Q_0}v\in X\cap\dnorm\subset L^2$, whence
\[
 \Qq_{Q_0}[v,Av]=\re\int\mathcal L_{Q_0}v\,\overline{-i\mathcal L_{Q_0}v}\,dx=0.
\]
Integration along the group orbits and the density of $\mathcal D$ give invariance of the form. Since the group fixes $K$ pointwise, it induces a group on the quotient with generator $\bar A$. Indeed, for large positive $b$ the resolvent on the quotient is $\pi v\mapsto\pi(b-A)^{-1}v$, with range $\pi\mathcal D$.

Approximating $Q_0^4$ in $L^{3/2}$ by bounded functions of compact support and applying the local Rellich theorem, we see that the Riesz representative of the energy form is the identity minus a compact self-adjoint operator. Since the kernel of the form is precisely $K$, the representative has a bounded inverse on $K^{\perp_X}\simeq X/K$. By \eqref{eq:formid}, Proposition~\ref{sphere:kernels} and the scaling identity in the proof of Proposition~\ref{prop:family}, the negative index on the quotient is
\[
 n_-(L_+)+n_-(L_-)=18+3=21 .
\]

Consider first the real space. If $v\in\mathcal D$ and $\bar A\pi v=0$, then $Av\in K$. By \eqref{eq:kernel}, there are real coefficients $c_T,c_D,c_R,c_Q$ such that
\[
 Av=c_T T+c_D D+c_R R+ic_Q Q_0\in\dnorm .
\]
Choose a nonnegative, nonzero function $\psi\in C^\infty_c((1,2))$ and, for $b>0$, set $\psi_b=b^{-1/2}\psi(r/b)$. The norms of $\psi_b$ and $\psi_b\omega_3$ in $X$ are independent of $b$. As $b\to\infty$, the expansions \eqref{eq:tail} and \eqref{eq:modeasym} give
\[
 b^{-3/2}\int (Av)\psi_b\,dx
 \longrightarrow 4\pi(c_R+ia_0c_Q)\int_1^2 r\psi(r)\,dr .
\]
Since $Av\in\dnorm$, the left-hand side tends to zero, so $c_R=c_Q=0$. Testing next against $\psi_b\omega_3$ and dividing by $b^{1/2}$ gives
$c_D(4\pi a_0/3)\int_1^2\psi=0$. Finally,
\[
 c_T U_0=\langle L_-\mi v,Q_0\rangle=\langle L_-Q_0,\mi v\rangle=0 .
\]
Since $U_0\ne0$, we obtain $Av=0$, that is, $v\in K$. Taking real and imaginary parts shows that zero remains outside the point spectrum after complexification.

We complexify each component of $X_{\RR}\oplus X_{\RR}$ separately and denote the complexification of $K$ by $K_{\mathbb C}$. In this paragraph $i$ denotes the imaginary unit of the complexification.
If $\bar A\pi v=i\mu\pi v$, $\pi v\ne0$ and $\mu\in\RR\setminus\{0\}$, then
\[
 k=(A-i\mu)v\in K_{\mathbb C},\qquad
 (A-i\mu)\big(v+k/(i\mu)\big)=0 .
\]
Write the new representative as $(f,ih)$. It follows from
\[
 A=\begin{pmatrix}0&L_-\\-L_+&0\end{pmatrix},\qquad
 L_+f=\mu h,\quad L_-h=\mu f
\]
that the value of the Hermitian form is $2([\re h,\re h]+[\mi h,\mi h])$, where the brackets denote the real bilinear form of Subsection~\ref{sec:basis}.
By conjugation we need only consider $\mu>0$. We apply \eqref{eq:spec} to the real and imaginary parts of $(f,h)$ whenever the corresponding pair is nonzero.
\end{proof}

On the quotient, the spectrum of any finite-dimensional invariant subspace with nonpositive energy must therefore lie off the imaginary axis. We use this observation to count the growing and decaying modes.

\needspace{4\baselineskip}
\begin{lemma}[Hyperbolic subspaces]\label{dyn:split}
Write $m=n_-(\Qq_{Q_0})=21$. Off the imaginary axis the spectrum of the complexification of $\bar A$ consists of finitely many isolated eigenvalues. Let $E_-,E_+$ be the sums of their generalized eigenspaces in the open left and right half-planes, respectively. Then
\[
 \dim E_-=\dim E_+=m .
\]
The energy form is nondegenerate on $E_-\oplus E_+$ and uniformly positive definite on the energy-orthogonal complement of this sum.
\end{lemma}

\begin{proof}
In this proof only, $[\cdot,\cdot]$ denotes the Hermitian energy form on the complexified quotient. By Lemma~\ref{dyn:imag}, in an equivalent Hilbert norm we may write the space as $X_-\oplus X_+$, with
\[
 [(x,y),(x,y)]=-\|x\|^2+\|y\|^2,\qquad\dim X_-=m .
\]
We first construct an invariant nonpositive subspace of dimension $m$. For sufficiently large $b>0$, both $\pm b$ belong to the resolvent set. Write $C=(b+\bar A)(b-\bar A)^{-1}$ and let $C_{ij}$ denote its blocks relative to $X_-\oplus X_+$. For a linear map $D:X_-\to X_+$ set
\[
 U_D=C_{11}+C_{12}D,\quad V_D=C_{21}+C_{22}D.
\]
Since $[(b+\bar A)v,(b+\bar A)v]=[(b-\bar A)v,(b-\bar A)v]$, the Cayley transform $C$ is invertible and preserves the form. As $C(x,Dx)=(U_Dx,V_Dx)$ and the form is preserved, for $\|D\|\le1$ we have
\[
 \|(C_{21}+C_{22}D)x\|\le\|(C_{11}+C_{12}D)x\|.
\]
If the right-hand side vanishes, then $C(x,Dx)=0$. Thus $U_D$ is injective and hence invertible. Putting $\Phi(D)=V_DU_D^{-1}$, we have $C\,\mathrm{graph}(D)=\mathrm{graph}(\Phi(D))$ and $\|\Phi(D)\|\le1$. Since $X_+$ is separable, there are finite-rank orthogonal projections $P_n$ converging strongly to the identity. Brouwer's fixed point theorem on the closed unit ball of operators with range in $P_nX_+$ gives
\[
 D_n=P_n\Phi(D_n),\qquad D_n\rightharpoonup D\quad\text{(columnwise along a common subsequence)}.
\]
Since $\|D\|\le1$, the operator $U_D$ is invertible. The finite matrices $U_{D_n}$ converge entrywise to $U_D$, so $\Phi(D_n)\rightharpoonup\Phi(D)$. Moving $P_n$ onto a fixed test vector gives $D=\Phi(D)$. Set $E=\mathrm{graph}(D)$. By the injectivity of $C+I$ and the finite dimensionality of $E$,
\[
 (C+I)E=E,\qquad C+I=2b(b-\bar A)^{-1}
 \quad\Longrightarrow\quad E\subset D(\bar A),\quad \bar AE\subset E .
\]

We next reduce the spectral problem off the imaginary axis to a finite determinant. Writing $J=\diag(-I,I)$, we have
\[
 C^*JC=J=CJC^*,\qquad
 C_{22}^*C_{22}\ge I,\qquad C_{22}C_{22}^*\ge I .
\]
Thus $C_{22}$ is invertible and $\|C_{22}^{-1}\|\le1$. For $|z|<1$, the operator $z-C_{22}$ is invertible. Eliminating the component in the positive subspace gives
\[
 z-C\ \text{is invertible}\quad\Longleftrightarrow\quad
 \det\big(z-C_{11}-C_{12}(z-C_{22})^{-1}C_{21}\big)\ne0 .
\]
Since $C$ is invertible, the determinant does not vanish at $z=0$. Its zeros are therefore isolated. The elimination formula and the adjugate formula show that all coefficients in the principal part of the resolvent have finite rank.
Applying the same argument to $C^{-1}$ gives the corresponding result outside the unit circle. With $\lambda=b(z-1)/(z+1)$ we have
\[
 (z-C)^{-1}=\frac I{z+1}+\frac{2b}{(z+1)^2}(\lambda-\bar A)^{-1}.
\]
Since $d\lambda/dz=2b/(z+1)^2$, the corresponding Riesz projections coincide. Both $\pm b$ already belong to the resolvent set.

For $x,y$ in any finite sum of generalized eigenspaces on the same side, we have
\[
 [x,y]=[e^{t\bar A}x,e^{t\bar A}y]\longrightarrow0
 \quad(t\to+\infty\text{ on the left},\ t\to-\infty\text{ on the right}).
\]
Thus the projection onto $X_-$ is injective on either side. In particular $\dim E_\pm\le m$, and there are only finitely many spectral points off the imaginary axis.
Denote the Riesz projections onto the two subspaces by $P_\pm$. Write $B^\sharp=JB^*J$ for the adjoint of a bounded operator $B$ with respect to the form. The identity $C^\sharp=C^{-1}$ pairs the spectral point $z$ with $1/\bar z$. Hence $P_+^\sharp=P_-$ and the pairing between the two spaces is nondegenerate. Denote their common dimension by $d$. In dual bases,
\[
 [\cdot,\cdot]_{E_+\oplus E_-}\sim
 \begin{pmatrix}0&I_d\\I_d&0\end{pmatrix},\qquad d=\dim E_+=\dim E_- .
\]
By Lemma~\ref{dyn:imag} and the nonpositivity of $E$, the restriction $\bar A|_E$ has no eigenvalue on the imaginary axis. Hence $E\subset E_+\oplus E_-$.
In the preceding display the dimension of a nonpositive subspace is at most $d$, whence $m\le d\le m$. There is no negative direction in the energy-orthogonal complement.
The first summand is finite dimensional and nondegenerate, so the associated projections are bounded. In this decomposition the representative of the form is an invertible block diagonal operator. The form on the complement is therefore uniformly positive definite.
\end{proof}

\subsubsection*{Coordinates near the stationary family}
We now lift the splitting to $X$ and allow the shape, position along the third axis, scale and phase of the stationary state to vary.

Let $e_3=(0,0,1)$. For $s\in\RR$ and $a\in\RR^4$ with $|s|+|a|$ sufficiently small, define the transformation $\mathcal T_a$ and the stationary state $P(s,a)$ by
\begin{equation}
 \begin{gathered}
 a=(a_T,a_D,a_R,a_Q),\quad \lambda=e^{2a_R/a_0},\qquad
 (\mathcal T_a f)(x)=e^{ia_Q}\lambda^{-1/2}
                       f((x-a_D e_3)/\lambda),\\
 P=P(s,a)=\mathcal T_a Q_{s+a_T},\quad
 N_a=\partial_a P,\quad K_a=\operatorname{ran}N_a,\quad N_0=N .
 \end{gathered}\label{dyn:eq2}
\end{equation}
In the next identities we evaluate $T,D,R$ at $s+a_T$. By \eqref{eq:kernel}, phase invariance and scaling,
\[
 A_P\mathcal T_a=\lambda^{-2}\mathcal T_a A_{Q_{s+a_T}},\qquad
 N_a=\mathcal T_a(T,\lambda^{-1}D,R,iQ_{s+a_T}).
\]
We regard $N_a$ as a map from $\RR^4$ into $X$, with the dependence on $s$ understood. Thus the four columns of $N_a$ form a basis of $\ker A_P$. In what follows $P_K$ denotes the orthogonal projection onto $K_a$ in $X$.

Orthogonality to $K_a$ fixes a representative in each class modulo $K_a$. To follow the evolution we also need projections that commute with $A_P$.

\needspace{4\baselineskip}
\begin{lemma}[Spectral projections and energy estimates]\label{dyn:coordinates}
For $|s|+|a|$ sufficiently small there exist smoothly varying real projections $\Pi_\pm:X\to\mathcal D$ of rank $m$ such that
$\Pi_+\Pi_-=\Pi_-\Pi_+=0$, $\Pi_\pm K_a=0$, and both projections commute with $A_P$ on $\mathcal D$. Set $\Pi_c=I-\Pi_+-\Pi_-$. For $y\in X$, let $\eta_\pm\in\RR^m$ denote the coordinates of $\Pi_\pm y$ in smoothly varying real bases. Then
\begin{equation}
       \|y\|_X\lesssim\Qq_P[\Pi_c y]^{1/2}
                           +|\eta_+|+|\eta_-|,\qquad y\perp_X K_a,\label{dyn:eq3}
\end{equation}
and on $\operatorname{ran}\Pi_c$ we have $\Qq_P[h]\gtrsim \|h-P_Kh\|_X^2$. The coordinate functionals extend continuously to $X+\dnorm$ with its usual sum norm. One can choose fixed inner products on the coordinate spaces so that the matrices $B_\pm$ of $A_P|_{\operatorname{ran}\Pi_\pm}$ satisfy $\pm(\eta,B_\pm\eta)\ge c|\eta|^2$, with $c>0$ independent of the parameters.
\end{lemma}

\begin{proof}
We first lift the spectral projections of Lemma~\ref{dyn:split} from the quotient to $X$. With respect to $K\oplus K^{\perp_X}$, the operator $A$ is block upper triangular with diagonal blocks $0,\bar A$. Thus the two resolvent problems are equivalent for $\lambda\ne0$. If the contour does not enclose the origin, the projection annihilates $K$ and $\pi$ maps its range isomorphically onto the range of the quotient projection.

Enclose the spectral points on either side in fixed small contours avoiding the imaginary axis. Choose the two families to be reflections of one another across the imaginary axis, each symmetric about the real axis.
By \eqref{eq:tail}, the difference $A_P-A$ depends smoothly on the parameters as a bounded operator on $X$. For $\lambda$ on the contours,
\[
 (\lambda-A_P)^{-1}=(\lambda-A)^{-1}
 \big(I-(A_P-A)(\lambda-A)^{-1}\big)^{-1}.
\]
The right-hand side is smooth in the space of bounded operators $X\to\mathcal D$. Thus the corresponding projections $\Pi_\pm$ are smooth, preserve the real structure and satisfy $\Pi_\pm K_a=0$.
Projecting the real bases at the base point onto the respective ranges yields smooth bases.

At the base point, coercivity on the quotient and the decomposition $y=\Pi_c y+\Pi_+y+\Pi_-y$ give
\[
 \Qq_P[\Pi_c y]+\|\Pi_+y\|_X^2+\|\Pi_-y\|_X^2+\|P_Ky\|_X^2\ge c\|y\|_X^2 .
\]
By continuity the right-hand side may be replaced by $(c/2)\|y\|_X^2$ for sufficiently small parameters. Taking first $y=h-P_Kh$ with $h\in\operatorname{ran}\Pi_c$ and then $y\perp_X K_a$ gives the lower bound for the central form and \eqref{dyn:eq3}, respectively.

The matrix of pairings between the two bases is invertible at the base point and remains so in a neighborhood by continuity. Since $A_P$ is skew-symmetric with respect to the form,
\[
 \Qq_P[(\lambda-A_P)^{-1}v,w]
 =-\Qq_P[v,(-\bar\lambda-A_P)^{-1}w] .
\]
Integrating over the reflected contours gives $\Qq_P[\Pi_+v,w]=\Qq_P[v,\Pi_-w]$.
Choosing the dual basis in the opposite root space, we obtain the coordinate functionals $\Qq_P[w,\cdot]$ with $w$ in that space. Since $w\in\mathcal D$, we have $\mathcal L_P w\in X\cap\dnorm$. Thus
\[
 \Qq_P[w,v]=\langle\mathcal L_P w,v\rangle,\qquad
 |\Qq_P[w,v]|\lesssim\|v\|_{X+\dnorm}.
\]
The two duality pairings agree on the intersection. Since $w$ is smooth in the graph norm, the same estimate holds after differentiation in the parameters. Thus both $\Pi_\pm:X+\dnorm\to\mathcal D$ and $\Pi_c:X+\dnorm\to X+\dnorm$ are bounded. By the continuity of $A_P:X\to\dnorm$ and the density of $\mathcal D$ in $X$, the identity $\Pi_c A_Pv=A_P\Pi_cv$ holds for $v\in X$ in $X+\dnorm$. Finally, let $B_\pm^0$ denote the matrices at the base point and set
\[
 H_\pm^{\rm Ly}=\int_0^\infty(e^{\mp tB_\pm^0})^*e^{\mp tB_\pm^0}\,dt .
\]
Differentiating the integrand gives $\pm((B_\pm^0)^* H_\pm^{\rm Ly}+H_\pm^{\rm Ly} B_\pm^0)=I$. The inner products defined by $H_\pm^{\rm Ly}$ now give the assertion by continuity.
\end{proof}

\subsection{Localization of the zero modes and the error equation}

The energy estimate leaves the displacement along the stationary family uncontrolled. Since this displacement can exceed the transverse error, we must account for its interaction with the radiation to first order.

\subsubsection*{A first-order correction depending on the parameters}

For $t\ge2$ take $s=s(t)=\epsilon\sin(\log t)$ and evaluate $T,D,R,N$ at $s$. We use $L_{-,s}$ for the operator $L_-$ in \eqref{eq:ellops} with $Q=Q_s$, suppressing the parameter when it is clear. In the notation of Proposition~\ref{prop:approx},
write $Q=Q_{s(t)}$, $\rho=\sqrt t$, $L=\log(2t)$, $p=u_{\rm a}-Q$ and
$\mathcal E=i u_{{\rm a},t}+\Delta u_{\rm a}+\N(u_{\rm a})$. We shall use the estimates
\begin{equation}
 \begin{gathered}
 \|\mathcal E\|_X\lesssim\epsilon L t^{-11/4},\quad
 \|p\|_\infty\lesssim\epsilon/t,\quad
 \|p\|_{H^1}+\|\nabla p\|_3+\|\nabla p\|_{30/13}\lesssim\epsilon,\\
 p_0=i(\theta Q+\dot s H_s),\quad L_- H_s=T,\quad
 |\theta|+t|\dot\theta|\lesssim\epsilon/t,\\
 |p-p_0|+\langle r\rangle|\nabla(p-p_0)|
 \lesssim\epsilon t^{-2}\langle r\rangle^2\quad(r\le\rho).
 \end{gathered}\label{dyn:eq4}
\end{equation}
All derivatives below are taken with respect to real variables. Since $H_s$ may have a nonzero constant term at infinity, differential operators acting on the untruncated $H_s$ and its corrections are understood in the sense of distributions.
Let $A_0=A_Q$ and $V_*=iD^2\N(Q)[p_0,\cdot]$. We transport $p_0$ with the stationary state, including a factor $\lambda^2$ to compensate for the scaling of $A_P$. With $\mathcal T_a$ and $\lambda$ as in \eqref{dyn:eq2}, set
\[
 p_a^*=\mathcal T_a\, i(\theta Q_{s+a_T}+\lambda^2\dot s H_{s+a_T}),
 \qquad G=\partial_a p_a^*|_{a=0}.
\]

\needspace{4\baselineskip}
\begin{lemma}[Evolution of the tangent vectors]\label{dyn:linear}
Write $N=N_0(s(t))$. Then
\begin{equation}
             \dot N=A_0G+V_*N,\qquad
 |\nabla^j G|+t|\nabla^j\dot G|\lesssim_j
        \epsilon t^{-1}\langle r\rangle^{-j},\quad 0\le j\le3.\label{dyn:eq5}
\end{equation}
Moreover,
$|\nabla^j A_0G|\lesssim \epsilon t^{-1}\langle r\rangle^{-3-j}$, $j=0,1$.
\end{lemma}
\begin{proof}
By scaling,
\[
 A_P p_a^*=\lambda^{-2}\mathcal T_a
 L_{-,s+a_T}(\theta Q_{s+a_T}+\lambda^2\dot s H_{s+a_T})
 =\dot s\partial_sP .
\]
Differentiation in the parameters at $a=0$ gives the first identity in \eqref{dyn:eq5}. The bounds for spatial and parameter derivatives in \eqref{rad:b1}, together with $|\dot s|+t|\ddot s|\lesssim\epsilon/t$, give the second estimate. Finally, in \eqref{eq:tail} the coefficient of $r^{-1}$ is fixed and the $r^{-2}$ term vanishes. Differentiating this expansion and \eqref{eq:zeromodes} gives $\nabla^j\partial_s N=O(\langle r\rangle^{-3-j})$. Substitution in $A_0G=\dot N-V_*N$ gives the desired bound.
\end{proof}

When we vary $Q$ to $P$ while keeping $p$ fixed, the same $V_*N$ governs the leading change in the nonlinear interaction.

\needspace{4\baselineskip}
\begin{lemma}[First-order approximation of the nonlinearity]\label{dyn:potential}
For $P$ as in \eqref{dyn:eq2}, set
\[
 \begin{aligned}
 V_a&=i[D\N(P+p)-D\N(P)],\\
 F_a&=i[\N(P+p)-\N(P)-\N(Q+p)+\N(Q)] .
 \end{aligned}
\]
Then
\begin{equation}
 \begin{aligned}
 \|V_a\|_{X\to X}&\lesssim\epsilon/t,\\
 \|F_a-V_*Na\|_X
   &\lesssim\epsilon(t^{-2}|a|+t^{-1}|a|^2),\\
 \|F_a\|_{\dnorm}&\lesssim\epsilon |a|/t .
 \end{aligned}\label{dyn:eq6}
\end{equation}
\end{lemma}
\begin{proof}
Write $\nu=\langle r\rangle$. By the Sobolev inequality,
\[
 \|mv\|_X\lesssim(\|m\|_\infty+\|\nabla m\|_3)\|v\|_X,
 \qquad \|f\|_{\dnorm}\lesssim\|f\|_{6/5}.
\]
Put $p_*=\|p\|_\infty$. Applying \eqref{dyn:eq4} separately in the inner and outer regions, we obtain
\[
 \|\nu^{-3}\nabla p\|_{L^2\cap L^3}\lesssim\epsilon/t .
\]
Indeed, in the inner region we use $|\nabla p_0|\lesssim\epsilon t^{-1}\nu^{-2}$ and \eqref{dyn:eq4}, and in the outer region we use $\nu^{-3}\le t^{-3/2}$. For the term $m_j$ in $V_a$ containing $j$ factors of $p$ or $\bar p$, the product rule gives
\[
 \|m_j\|_\infty+\|\nabla m_j\|_3\lesssim
 p_*^j+\begin{cases}
 \|\nu^{-3}\nabla p\|_3,&j=1,\\
 p_*^{j-1}\|\nabla p\|_3,&2\le j\le4 .
 \end{cases}
\]
When $j=4$ there is no stationary factor to differentiate. Summation gives the first estimate, which also holds after differentiation in the parameters.
Integration along the line segment in parameter space gives
\[
 F_a=\int_0^1 V_{\sigma a}\,\partial_a P(\sigma a)a\,d\sigma .
\]
Write $M(a)=V_a\partial_aP$. By the preceding estimate and the bounds for the first two parameter derivatives of the stationary family,
\[
 \|F_a-M(0)a\|_X\le |a|^2\sup_{0\le\sigma\le1}\|M'(\sigma a)\|/2
 \lesssim\epsilon |a|^2/t .
\]
The term in $M(0)$ that is linear in $p$ is $iD^2\N(Q)[p,N]$. In view of $|N|+\nu|\nabla N|\lesssim \nu^{-1}$, replacing the perturbation by $p_0$ introduces an error bounded by
\[
 C\big(\|\nu^{-5}(p-p_0)\|_2+\|\nu^{-4}\nabla(p-p_0)\|_2\big)
 \lesssim\epsilon(t^{-2}+t^{-1}\rho^{-7/2}+\rho^{-4})\lesssim\epsilon t^{-2}.
\]
Here we use \eqref{dyn:eq4} in the inner region and the tail estimates in the outer region. To include the terms in which the gradient falls on a stationary factor, let $U_j$ denote the term in $M(0)$ containing $j$ perturbation factors. By the product rule,
\[
 \|U_j\|_X\lesssim p_*^j\|\nu^{j-6}\|_2+
 p_*^{j-1}\|\nu^{j-5}\nabla p\|_2\lesssim\epsilon^2t^{-2},\quad 2\le j\le4 .
\]
For $j=2$ we use the weighted gradient bound, and for $j\ge3$ we apply \eqref{dyn:eq4} directly. This proves the second estimate. For the third, we use $\nu^{j-5}\in L^{6/5}$ when $j=1,2$, and for $j=3,4$ we use
\[
 \|\nu^{-2}p^3\|_{6/5}\le\|\nu^{-2}\|_3\|p\|_2\|p\|_\infty^2,
 \quad \|\nu^{-1}p^4\|_{6/5}\le\|\nu^{-1}\|_6\|p\|_3^2\|p\|_\infty^2 .
\]
Substitution in the integral gives the third estimate.
\end{proof}

\subsubsection*{Local coordinates and square-sum estimates}
By \eqref{dyn:eq5}, the leading interaction $V_*Na$ and the contribution $-\dot N a$ from the moving tangent vectors add up to $-A_0G a$. This suggests a correction $G a$. Since $G$ need not decay at infinity, we localize the correction and recover the coefficients separately at each scale.

For $b>0$ let $\chi_b=\chi_{\rm cut}(r/b)$, with the radial cutoff of Section~\ref{rad:sec}. Choose $\psi,\varphi\in C_c^\infty((2,3);\RR)$ satisfying $\int\psi=1$ and $4\pi\int r\varphi(r)\,dr=1$. For $v\in X$, define $J_bv\in\RR^4$ by integrating $\re v$ against the first three test functions and $\mi v$ against the fourth, in the order shown below.
\[
  \chi_b Q,\quad b^{-1}\psi(r/b)\omega_3,\quad
  b^{-1}\varphi(r/b),\quad b^{-1}\varphi(r/b).
\]

The first test detects $T$ through $U_s$, the second detects the dipole of $D$, and the last two distinguish the real and imaginary $r^{-1}$ tails.

\needspace{4\baselineskip}
\begin{lemma}[Extraction of the zero-mode coefficients]\label{dyn:probes}
There exists $b_0\ge1$ such that for $b\ge b_0$ the matrix $J_bN$ is invertible and $\ell_b=(J_bN)^{-1}J_b$ satisfies $\ell_bN=I$ and
\begin{equation}
 \|\ell_b\|_{X\to\RR^4}\lesssim b^{3/2},\qquad
 \|\ell_b\|_{\dnorm\to\RR^4}\lesssim1,\qquad
 |\ell_b A_0v|\lesssim b^{-1/2}\|v\|_X .\label{dyn:eq7}
\end{equation}
The first two bounds hold also for $\partial_s\ell_b,b\partial_b\ell_b$. In sums over $b$ we take $b=b_j=2^jb_0$ with $j=0,1,\ldots$. Then
\begin{equation}
 \sum_b\big\{b^{-3}|\ell_b v|^2+b|\ell_b A_0v|^2\big\}
                   \lesssim\|v\|_X^2 .\label{dyn:eq8}
\end{equation}
In the first term $\ell_b$ may also be replaced by $\partial_s\ell_b$.
\end{lemma}

\begin{proof}
By \eqref{rad:b1} and the expansions of $Q_s,D,R$, the leading three-by-three block of $J_bN$ is
\[
 \begin{pmatrix}
 U_s+O(b^{-1})&O(1)&O(b)\\
 O(b^{-2})&4\pi a_0/3+O(b^{-2})&O(b^{-1})\\
 O(b^{-2})&O(b^{-2})&b+O(b^{-1})
 \end{pmatrix}.
\]
The term of order $r^{-3}$ in $T$ is a spherical harmonic of degree two, orthogonal both to radial functions and to spherical harmonics of degree one. The last diagonal block is $a_0b+O(b^{-1})$ and the off-diagonal blocks vanish. After division of the last two columns by $b$, the determinant tends to $4\pi a_0^2 U_s/3$, uniformly bounded away from zero on the chosen parameter interval. The rescaled matrix, its inverse and their first derivatives under $\partial_s,b\partial_b$ are therefore uniformly bounded. Since the $L^{6/5}$ and $X$ norms of the test functions are $O(b^{3/2})$ and $O(1)$, respectively, this proves the first two bounds and their differentiated versions.

Consider $\ell_b A_0$. Integration by parts changes the first test function into
\[
 L_-(\chi_b Q)=-2\nabla\chi_b\cdot\nabla Q-Q\Delta\chi_b .
\]
After integration by parts the other three test functions are also supported in $b\le r\le3b$ and are $O(b^{-3})$. The $L^{6/5}$ norms of all four resulting functions give the last bound in \eqref{dyn:eq7}.
Put $f=|v|/r$. Each original test function is bounded by $C/r$, so the Cauchy--Schwarz inequality gives
\[
 b^{-3}|\ell_bv|^2\lesssim b^{-3}\int_{r<3b}\frac br\,dx
 \int_{r<3b}\frac rb f^2\,dx\lesssim\int_{r<3b}\frac rb f^2\,dx .
\]
The same estimate holds for $\partial_s\ell_b$. By the support and size bounds on the annuli,
\[
 b|\ell_b A_0v|^2\lesssim b^{-3}\Big(\int_{b\le r\le3b} f\,dx\Big)^2
 \lesssim\int_{b\le r\le3b} f^2\,dx .
\]
First restrict the sum to $0\le j\le n$ and interchange the finite sum and the integral. For fixed $r>0$, the sum is empty if $3b_n\le r$. Otherwise, let $b_m$ be the first radius with $3b_m>r$. Then
\[
 \sum_{j=m}^n\frac r{b_j}=2\frac r{b_m}(1-2^{-(n-m+1)})\le6 .
\]
Since $b_{j+2}=4b_j>3b_j$, each point belongs to at most two annuli. Hardy's inequality bounds the partial sums by $C\|\nabla v\|_2^2$. Taking the supremum gives \eqref{dyn:eq8}.
\end{proof}

We can now apply the correction on each annulus using the coordinates measured there. Choose a smooth radial dyadic partition of unity $\sum_b\xi_b=1$, the first term supported in $r\le2b_0$ and the others in $b/2\le r\le2b$, with derivatives of order $j$ bounded by $C_j b^{-j}$. Write $G_b=\xi_b\chi_\rho G$ and define
\[
            \BB v=\sum_b G_b\,\ell_b v .
\]
Only terms with $b\le4\rho$ can be nonzero. The square-sum bound \eqref{dyn:eq8} allows us to estimate both $A_0\BB$ and $\BB A_0$ without a logarithmic loss.

\needspace{4\baselineskip}
\begin{lemma}[Localized correction]\label{dyn:annuli}
For $\rho\ge b_0$ we have
\begin{equation}
 \begin{aligned}
 &\BB N=\chi_\rho G,\qquad
 \|\BB\|_{X\to X}+t\|\dot{\BB}\|_{X\to X}\lesssim\epsilon,\quad
 \|\BB\|_{\dnorm\to X}\lesssim\epsilon\rho^{1/2}/t,\\
 &\|A_0\BB v\|_X+\|\BB A_0 v\|_X\lesssim (\epsilon/t)\|v\|_X,\\
 &\|A_0(\chi_\rho G)-A_0G\|_X\lesssim\epsilon \rho^{-3/2}/t .
 \end{aligned}\label{dyn:eq9}
\end{equation}
\end{lemma}
\begin{proof}
Since $t\dot\rho=\rho/2$, Lemma~\ref{dyn:linear} and the derivative bounds for the cutoff yield
\[
 \|G_b\|_X+t\|\dot G_b\|_X\lesssim\epsilon b^{1/2}/t,\qquad
 \|A_0G_b\|_X\lesssim\epsilon b^{-3/2}/t .
\]
The constants for the first annulus may depend on $b_0$. The identity $\ell_b N=I$ gives $\BB N=\chi_\rho G$. The $X$ estimate in the first line follows from \eqref{dyn:eq7} and $\sum_{b\lesssim\rho} b^2\lesssim\rho^2=t$. For $\dnorm$ we use $\sum_{b\lesssim\rho} b^{1/2}\lesssim\rho^{1/2}$. By the bounded overlap of the annuli,
\[
 \|A_0\BB v\|_X^2+\|\BB A_0v\|_X^2
 \lesssim\frac{\epsilon^2}{t^2}\sum_b\big(b^{-3}|\ell_bv|^2+b|\ell_bA_0v|^2\big).
\]
Lemma~\ref{dyn:probes} gives the second line. Finally, write
$A_0(\chi_\rho G)-A_0G=i[\Delta,\chi_\rho]G-(1-\chi_\rho)A_0G$.
The gradient of the commutator is $O(\epsilon t^{-1}\rho^{-3})$ and is supported in the transition annulus. Lemma~\ref{dyn:linear} controls the gradient in the outer region, which gives \eqref{dyn:eq9}.
\end{proof}

\subsubsection*{The modulation equations}
The identity $\BB N=\chi_\rho G$ suggests applying $I-\BB$ to the error before imposing orthogonality.

Let $u$ be a doubly even strong solution of \eqref{eq:nls}. Take $t\ge t_*>\max\{2,b_0^2\}$ and let $\epsilon>0$ be sufficiently small. When $\|u-u_{\rm a}\|_X$ is sufficiently small, we choose $a=a(t)$ and $y=y(t)$ by the orthogonality condition below, with $P=P(s(t),a(t))$. We also introduce the error $e$, its correction $z$, the sum $w$, and the coordinates $d$ at scale $\rho$.
\begin{equation}
 e=u-u_{\rm a},\qquad (I-\BB)e=P-Q+y,\quad y\perp_X K_a,\qquad
 z=\BB e,\quad w=y+z,\quad d=\ell_\rho e .\label{dyn:eq10}
\end{equation}
Indeed, pairing $(I-\BB)e-P(s,a)+Q_s$ with the four columns of $N_a$ in $X$ gives a map whose derivative at $e=0,a=0$ with respect to $a$ is $-N^*N$. This matrix is uniformly invertible by \eqref{eq:modeasym} and \eqref{eq:nonzero}. Applying the implicit function theorem first in the variables $(I-\BB)e$ and $s$ and then using \eqref{dyn:eq9}, we obtain a neighborhood of uniqueness independent of time. Conversely, Lemma~\ref{dyn:annuli} gives $\|\BB\|_{X\to X}<1/2$, so $e=(I-\BB)^{-1}(P-Q+y)$.

The norm of $\ell_\rho$ in \eqref{dyn:eq7} suggests allowing a factor $\rho^{3/2}$ between the bounds for $y$ and $a$. Set
\[
 \gamma=5/3,\quad Y(t)=\epsilon t^{-\gamma},\qquad
 D_*(t)=\rho^{3/2}Y(t)=\epsilon t^{-11/12}.
\]
In what follows we first fix $M\ge1$ and then take $\epsilon$ sufficiently small and $t_*$ sufficiently large so that
\[
 \delta_*=\epsilon+\sup_{\tau\ge t_*}\tau^{-1/12}\log(2\tau)
\]
is sufficiently small. Time derivatives in the estimates below are taken at interior points of the interval under consideration. The constant $C_M$ may depend on $M$. Both $C$ and the constants implicit in $\lesssim$ are independent of $M,\epsilon,t_*$ and of the endpoints of the interval.

\needspace{4\baselineskip}
\begin{lemma}[Equations for the error]\label{dyn:equation}
Set $v=w+(P-Q-Na)$, so that $e=Na+v$. If on some interval in $t\ge t_*$ we have
\begin{equation}
       \|y\|_X\le Y,\qquad |a|\le M D_*,\label{dyn:eq11}
\end{equation}
then
\begin{equation}
 \begin{aligned}
 &\|w\|_X\le 2Y,\qquad \|z\|_X\le C_M\epsilon Y,\qquad
 z=\chi_\rho G a+\BB v,\\
 &\|v\|_X\le3Y,\qquad \|e\|_X\lesssim |a|+Y,\qquad |d-a|\le C D_* .
 \end{aligned}\label{dyn:eq12}
\end{equation}
Let $B=A_P-A_0$ and set
\[
 \mathcal H=i\{\N(P+p+w)-\N(P+p)-D\N(P+p)w\}.
\]
Then $\|\mathcal H\|_{\dnorm}\lesssim Y^2$. The error equations in $X+\dnorm$, with the forcing term $F$ defined in the second line, are
\begin{equation}
 \begin{aligned}
 e_t &= A_P w+V_a w+F_a+\mathcal H+i\mathcal E,\\
 F &:= A_P z+F_a-\dot s(\partial_s P-T)+V_a w+i\mathcal E
                            -\dot{\BB} e-\BB e_t,\\
 y_t &= A_P y-N_a\dot a+F+\mathcal H .
 \end{aligned}\label{dyn:eq13}
\end{equation}
\end{lemma}
\begin{proof}
By Taylor expansion, $P-Q=Na+O_X(|a|^2)$. Observe that
\[
 |a|^2/Y\le M^2\epsilon t^{-1/6},\qquad
 \|\chi_\rho G\|_X |a|\lesssim(\epsilon/t)\rho^{1/2}M\rho^{3/2}Y=M\epsilon Y .
\]
Thus $\|z\|_X\lesssim M\epsilon Y+\epsilon(\|y\|_X+\|z\|_X+|a|^2)$. Absorbing the term containing $\|z\|_X$ into the left-hand side gives the first two estimates in \eqref{dyn:eq12}. The last follows from $d-a=\ell_\rho v$ and \eqref{dyn:eq7}.

Subtracting the equations and using $u=P+p+w$, $u_{\rm a}=Q+p$ and $\Delta(P-Q)=-\N(P)+\N(Q)$ gives the first identity in \eqref{dyn:eq13}. By the H\"older and Sobolev inequalities,
\[
 \|\mathcal H\|_{\dnorm}
 \lesssim\sum_{j=2}^5\|P+p\|_6^{5-j}\|w\|_6^j\lesssim Y^2 .
\]
The first identity and Proposition~\ref{prop:approx} give $e_t\in C_t(X+\dnorm)$. For each column $N_j=\partial_{a_j}P$ of $N_a$, where $j\in\{T,D,R,Q\}$, we use
$(v,N_j)_X=\langle v,-\Delta N_j\rangle$ to extend the functional to $X+\dnorm$, since $-\Delta N_j\in X\cap\dnorm$. On compact time intervals $\BB$ is a finite sum and depends smoothly on time as an operator from $X+\dnorm$ to $X$. Thus, for fixed $a$, the four orthogonality conditions are $C^1$ in time. The implicit function theorem now gives $a\in C^1$. Differentiating \eqref{dyn:eq10} and collecting the terms in $F$ gives the last identity in \eqref{dyn:eq13}.
\end{proof}

Integrating a bound of order $Y$ for $\dot a$ would cost $tY(t)=t^{1/4}D_*(t)$. We therefore integrate the equation for $d$ and recover $a$ by \eqref{dyn:eq12}. The bound for $\dot a$ controls the variation of the spectral projections.

\needspace{4\baselineskip}
\begin{proposition}[Modulation estimates]\label{dyn:force}
For each $M\ge1$ there exist $C_M>0$ and $\delta_0(M)>0$ such that, whenever $\delta_*\le\delta_0(M)$, we have uniformly on every interval satisfying \eqref{dyn:eq11}
\begin{equation}
     \|F\|_X\le C_M\delta_*Y/t,\qquad |\dot d|\le C D_*/t,\qquad
     |\dot a|\le C Y .\label{dyn:eq14}
\end{equation}
Here $C$ is independent of $M$ and of the endpoints of the interval.
\end{proposition}
\begin{proof}
By the definition of the weights,
\[
 \frac{D_*^2}Y=\epsilon t^{-1/6},\qquad
 \frac{D_*}{tY}=t^{-1/4},\qquad tY\le\epsilon,\qquad
 \frac{t\|\mathcal E\|_X}Y\lesssim Lt^{-1/12}\le\delta_*.
\]
By Lemma~\ref{dyn:linear},
$\dot s(\partial_sP-T)=\dot Na+O_X(\epsilon t^{-1}|a|^2)$.
Substituting the expansion of $z$ into \eqref{dyn:eq13} and using \eqref{dyn:eq5} and \eqref{dyn:eq6} to cancel the linear terms, we obtain
\[
 \begin{aligned}
 A_P z+F_a-\dot s(\partial_s P-T)
   ={}& [A_0(\chi_\rho G)-A_0G]a+A_0\BB v+Bz\\
      &+O_X\big(\epsilon t^{-2}|a|+(\epsilon/t)|a|^2\big).
 \end{aligned}
\]
By Lemma~\ref{dyn:annuli}, the sum of the norms of the first two terms is at most $C(M+1)\epsilon Y/t$. The coefficients of the multiplication operator $B$ and their gradients are $O(|a|\langle r\rangle^{-4})$ and $O(|a|\langle r\rangle^{-5})$, respectively. Hence $\|BG_b\|_X\lesssim |a|\epsilon b^{-7/2}/t$. It follows that
\[
 \begin{aligned}
 \frac{t\|Bz\|_X}{Y}
 &\lesssim\epsilon\frac{|a|}{Y}\sum_b b^{-7/2}(|a|+b^{3/2}Y)
 \lesssim\epsilon(M^2\epsilon t^{-1/6}+|a|),\\
 \frac{\epsilon|a|}{tY}+\frac{\epsilon |a|^2}{Y}
 &\le M\epsilon t^{-1/4}+M^2\epsilon^2 t^{-1/6}.
 \end{aligned}
\]
Each term is bounded by $C_M\delta_*$. Lemma~\ref{dyn:potential} gives $\|V_a w\|_X\lesssim\epsilon Y/t$. To estimate $\dot{\BB}e$ we use \eqref{dyn:eq9} together with
\[
 \dot{\BB}N=\partial_t(\chi_\rho G)-\BB\dot N .
\]
Since $\partial_s N=O(\langle r\rangle^{-3})$ belongs to $\dnorm$, the right-hand side is $O_X(\epsilon\rho^{1/2}/t^2)$.
We thus have $\|\dot{\BB}e\|_X\lesssim (\epsilon/t)Y(1+M)$.
Finally, we substitute the first identity in \eqref{dyn:eq13} into $\BB e_t$. For $A_0w$ we use the second line of \eqref{dyn:eq9}, and for $V_aw$ and $\mathcal E$ we use the bound on $X$ in the first line. For the remaining terms we use
\[
 \|Bw+F_a+\mathcal H\|_{\dnorm}
 \lesssim |a|Y+\epsilon |a|/t+Y^2 .
\]
Substituting this into \eqref{dyn:eq9} and using $|a|\le M\rho^{3/2}Y$ and $\rho^2=t$, we obtain
\[
 \frac{t}{Y}\|\BB(Bw+F_a+\mathcal H)\|_X
 \lesssim\epsilon\big((M+1)tY+M\epsilon\big)\le C_M\epsilon^2.
\]
This proves the first estimate in \eqref{dyn:eq14}.

We turn to the derivatives of the two parameters. In differentiating $d$ we use $(\partial_t\ell_\rho)N=-\ell_\rho\dot N$, while for $v$ we use $\|\partial_t\ell_\rho\|_{X\to\RR^4}\lesssim\rho^{3/2}/t$. Thus
\[
 |\dot d|\lesssim D_*/t+\epsilon |a|/t+
     \rho^{-1/2}Y+|a|Y+Y^2+\rho^{3/2}(\epsilon Y/t+\|\mathcal E\|_X)
       \lesssim D_*/t .
\]
Here we have used $\rho^{-1/2}Y=D_*/t$ and $MtY\le M\epsilon\le1$. Writing $N_j=\partial_{a_j}P$ and differentiating $(y,N_j)_X=0$, we obtain
\[
 \begin{aligned}
 \sum_k\big((N_k,N_j)_X-(y,\partial_{a_k}N_j)_X\big)\dot a_k
 &=\langle A_Py+\mathcal H,-\Delta N_j\rangle+(F,N_j)_X\\
 &\quad+\dot s(y,\partial_s N_j)_X .
 \end{aligned}
\]
Since $\|A_Py\|_{\dnorm}\lesssim\|y\|_X$, the first term on the right is bounded by $C(Y+Y^2)$. The coefficient matrix differs from the positive definite Gram matrix by $O(Y)$. It follows that $|\dot a|\lesssim Y$.
\end{proof}

\subsection{Transverse estimates and construction of the exact solution}

We can integrate the bound for $F$ directly in $X$. For $\mathcal H$ we only have a pointwise bound in $\dnorm$, so we estimate its effect on short time intervals.

\subsubsection*{Local spacetime estimates}
For an interval $I\subset[t_*,\infty)$ of length at most one, we use $S(I)$ for the spacetime norm below, reserving $S(t)$ for the free group. Set
\[
 \|f\|_{S(I)}=\|f\|_{L^\infty(I;X)}
                 +\|\nabla f\|_{L^{10}(I;L^{30/13})},\qquad
 Y_I=\sup_I Y .
\]

\needspace{4\baselineskip}
\begin{lemma}[Spacetime estimates and continuation]\label{dyn:local}
Under the hypotheses of Proposition~\ref{dyn:force}, let $I$ be a compact subinterval of length at most one of the interval on which \eqref{dyn:eq11} holds. Then
\begin{equation}
       \|y\|_{S(I)}\lesssim Y_I,\qquad
       \|\nabla\mathcal H\|_{L^2(I;L^{6/5})}\lesssim Y_I^2 .\label{dyn:eq15}
\end{equation}
The solution extends past any finite endpoint as long as \eqref{dyn:eq11} holds and the parameters remain small.
\end{lemma}

\begin{proof}
From \eqref{dyn:eq5} we have $\|\nabla G_b\|_{30/13}\lesssim(\epsilon/t)b^{3/10}$. Combining this with \eqref{dyn:eq7} and \eqref{dyn:eq12}, we obtain
\[
 \|\nabla z\|_{30/13}\lesssim
 \frac{\epsilon}t\sum_{b\lesssim\rho} b^{3/10}(|a|+b^{3/2}Y)
 \lesssim\epsilon(M+1)\rho^{-1/5}Y .
\]
Hence $\|z\|_{S(I)}\lesssim Y_I$. Also, \eqref{dyn:eq4} gives $\|P+p\|_{S(I)}\lesssim1$. In each term obtained by differentiating the quintic nonlinearity in space, we put the differentiated factor in $L^{10}_tL^{30/13}_x$ and the other four in $L^{10}_{t,x}$. Since $13/30+4/10=5/6$ and $\dot W^{1,30/13}\hookrightarrow L^{10}$, we have
\[
 \|\nabla\mathcal H\|_{L^2(I;L^{6/5})}
 \lesssim\|w\|_{S(I)}^2(1+\|w\|_{S(I)}^3).
\]
By \eqref{dyn:eq13} and \eqref{dyn:eq14}, the norm of $iD\N(P)y-N_a\dot a+F$ in $L^1(I;X)$ is $O(Y_I)$. Let $J$ be a subinterval sharing one endpoint with $I$. The Strichartz estimates~\cite{KT} give
\[
 Z:=\|y\|_{S(J)}\le C_1Y_I+C_2(Z+CY_I)^2[1+(Z+CY_I)^3] .
\]
Increase $C_1$ so that $C_1>1$. For $Y_I$ sufficiently small, the right-hand side at $Z=2C_1Y_I$ is strictly less than $2C_1Y_I$. As $J$ shrinks to the initial point, $\limsup Z\le Y_I$. Thus \eqref{dyn:eq15} follows by continuity.

If there is a finite endpoint, let compact intervals $I$ exhaust a one-sided neighborhood $I_0$ of this endpoint of length at most one. The decomposition $u=P+p+y+z$ and the preceding bounds give $\|u\|_{S(I_0)}<\infty$. By Duhamel's formula,
\[
 \|S(-t)u(t)-S(-s)u(s)\|_X
 \lesssim \|\nabla\N(u)\|_{L^2([s,t];L^{6/5})}\longrightarrow0
\]
as $s<t$ both tend to the endpoint. Hence $u$ has a strong limit in $X$ there. Taking this limit as initial data and shortening the interval so that the $L^{10}_t\dot W^{1,30/13}_x$ norm of the free solution is sufficiently small, we can extend the solution. Indeed, on the shortened interval $J_0$ set $Z_0(f)=\|\nabla f\|_{L^{10}(J_0;L^{30/13})}$. The product rule gives
\[
 \|\nabla(\N(u)-\N(v))\|_{L^2_tL^{6/5}_x}
 \lesssim (Z_0(u)+Z_0(v))^4 Z_0(u-v).
\]
This bound and the Strichartz estimates give local existence and continuous dependence by the contraction mapping principle in $C_t X\cap L^{10}_t\dot W^{1,30/13}_x$. Since the equation is invariant under each reflection, uniqueness preserves both symmetries.
\end{proof}

The hyperbolic coordinates extend to $\dnorm$. For the center component we first subtract the solution of the linear Schr\"odinger equation forced by $\mathcal H$. By \eqref{dyn:eq15} this costs $O(Y_I^2)$ in the energy norm.

\needspace{4\baselineskip}
\begin{lemma}[Transverse energy estimate]\label{dyn:energy}
Use the coordinates $\eta_\pm(t)$ and matrices $B_\pm(t)$ of Lemma~\ref{dyn:coordinates} at $(s(t),a(t))$ and set $E_c(t)=\Qq_P[\Pi_c y]^{1/2}$. On any interval where \eqref{dyn:eq11} holds, we have
\begin{equation}
    |\dot\eta_\pm-B_\pm\eta_\pm|
       \lesssim (|\dot s|+|\dot a|)Y+\|F\|_X+Y^2\le C_M\delta_* Y/t .\label{dyn:eq16}
\end{equation}
For each subinterval $I=[t_1,t_2]$ of this interval with $t_2-t_1\le1$, we have
\begin{equation}
 |E_c(t_1)-E_c(t_2)|
 \lesssim Y_I^2+\int_I[(|\dot s|+|\dot a|)Y+\|F\|_X]\,dt .\label{dyn:eq17}
\end{equation}
\end{lemma}
\begin{proof}
Differentiate the coordinates of Lemma~\ref{dyn:coordinates}. Since $\Pi_\pm N_a=0$, the kernel term in \eqref{dyn:eq13} vanishes. The coordinate functionals are bounded on $\dnorm$, so the contribution of $\mathcal H$ is $O(Y^2)$. The variation of the bases and projections contributes $O((|\dot s|+|\dot a|)Y)$. Thus Proposition~\ref{dyn:force} gives \eqref{dyn:eq16}.

To avoid differentiating $\mathcal H$ directly in the energy identity, we solve $b_t=i\Delta b+\mathcal H$ with $b(t_2)=0$. Lemma~\ref{dyn:local} and the Strichartz estimates give $\|b\|_{S(I)}\lesssim Y_I^2$. In this proof let $v=y-b$ and $h=\Pi_c v$. With $f$ denoting the projected forcing term, we obtain
\[
 \begin{aligned}
 v_t&=A_P v-N_a\dot a+F+iD\N(P)b,\\
 h_t&=A_P h-N_a\dot a+f,\qquad
 f=\dot\Pi_c v+\Pi_c(F+iD\N(P)b).
 \end{aligned}
\]
Since $Y_I\lesssim Y(t)$, we have $\|f\|_X\lesssim(|\dot s|+|\dot a|)Y+\|F\|_X+Y_I^2$. Write $k=P_Kh$ and $h_0=h-k$. Differentiating the kernel identity $\Qq_P[N_j,N_l]=0$ gives $\dot{\Qq}_P[k,k]=0$, where the dot denotes differentiation of the form with respect to the parameters alone. Since $\Qq_P[K_a,X]=0$ and $A_P$ is skew-symmetric with respect to the energy form, we have
\[
 \frac{d}{dt}\Qq_P[h]
 =\dot{\Qq}_P[h_0,h+k]+2\Qq_P[h_0,f].
\]
To justify this calculation, let $J_n$ now denote a smooth real radial Fourier cutoff whose symbol equals one on $|\xi|\le n$, is supported in $|\xi|\le 2n$ and takes values between zero and one. Write $[B,C]=BC-CB$ for a commutator. Setting $h_n=J_nh\in\mathcal D$, we obtain
\[
 (h_n)_t=A_Ph_n+J_n(f-N_a\dot a)+[J_n,iD\N(P)]h .
\]
The right-hand side is continuous in $X$. By dominated convergence, the commutator term tends to zero in $L^1(I;X)$.
When we differentiate the truncated energy, the term containing $A_P$ vanishes by skew-symmetry.
Integrating and using $h_n\to h$ in $C(I;X)$ and the identity $\Qq_P[h,N_a\dot a]=0$, we obtain the desired formula.

By Lemma~\ref{dyn:coordinates}, $\|h_0\|_X\lesssim\Qq_P[h]^{1/2}$. Substitution in the preceding identity gives
\[
 \left|\frac{d}{dt}\Qq_P[h]\right|
 \lesssim\Qq_P[h]^{1/2}\big((|\dot s|+|\dot a|)\|h\|_X+\|f\|_X\big).
\]
We integrate the resulting bound for the derivative of $\sqrt{\Qq_P[h]+\delta}$ and let $\delta\downarrow0$. Finally, the form is nonnegative on the center subspace and $\Qq_P[\Pi_c b]^{1/2}\lesssim Y_I^2$. The triangle inequality therefore gives \eqref{dyn:eq17}.
\end{proof}

\needspace{5\baselineskip}
\subsubsection*{Choice of the terminal data}

The unstable component decays under backward evolution, so we can set its terminal value to zero. The stable component grows in this direction. We choose its terminal coordinates by a shooting argument.

\needspace{4\baselineskip}
\begin{lemma}[Terminal data for the stable component]\label{dyn:shoot}
There exist constants $M\ge1$ and $\epsilon_0>0$ with the following property. For $0<\epsilon\le\epsilon_0$ one can choose $t_*=t_*(\epsilon)$ so that for every $T_f>t_*$ there is a strong solution, even under both reflections, on $[t_*,T_f]$ satisfying \eqref{dyn:eq11} and
\[
 \|u(t)-u_{\rm a}(t)\|_X\le C\epsilon t^{-11/12}\qquad(t_*\le t\le T_f),
\]
where $C$ is independent of $T_f$.
\end{lemma}

\begin{proof}
Let $\xi$ range over the closed unit ball in the stable coordinate space $\RR^m$, with the norm from Lemma~\ref{dyn:coordinates}. At time $T_f$ prescribe
\[
  a(T_f)=0,\qquad
  \eta_-(T_f)=Y(T_f)T_f^{-1/2}\xi,\quad |\xi|\le1 .
\]
Let $v_-$ be the stable vector at $(s(T_f),0)$ with these coordinates. Since $\Pi_\pm P_K=0$,
\[
 y_f=(I-P_K)v_-,\quad \Pi_-y_f=v_-,\quad
 \Pi_c y_f=-P_Kv_-,\quad \Pi_+y_f=0.
\]
Thus $E_c(T_f)=0$ and $\|y_f\|_X\lesssim Y(T_f)T_f^{-1/2}$. In view of \eqref{dyn:eq9}, we take $u(T_f)=u_{\rm a}(T_f)+(I-\BB(T_f))^{-1}y_f$ and solve backwards in time. In addition to \eqref{dyn:eq11}, assume for the moment that
\begin{equation}
                   |\eta_-(t)|\le t^{-1/2}Y(t).\label{dyn:eq18}
\end{equation}

We improve \eqref{dyn:eq11} on any interval $[t,T_f]$ on which all three inequalities hold. Choose $\delta=C_M\delta_*$ to bound the coefficients in the first estimate of \eqref{dyn:eq14} and in \eqref{dyn:eq16}. By Lemma~\ref{dyn:coordinates} the homogeneous evolution associated with $B_+$ decays exponentially backwards in time. Since $\eta_+(T_f)=0$,
\[
 |\eta_+(t)|\le\delta\int_t^{T_f} e^{-c(\sigma-t)}Y(\sigma)\frac{d\sigma}{\sigma}
 \le \frac{\delta Y(t)}{ct}.
\]
Summing \eqref{dyn:eq17} of Lemma~\ref{dyn:energy} over intervals of unit length and using
\[
 \sum_{j\ge0}Y(t+j)^2\lesssim tY(t)^2,\qquad
 \int_t^\infty Y(\sigma)\,\frac{d\sigma}{\sigma}=Y(t)/\gamma ,
\]
together with $|\dot a|\lesssim Y$ and $|\dot s|\le\epsilon/t$, we obtain
\[
 \frac{E_c(t)}{Y(t)}\lesssim tY(t)+(\epsilon+\delta)/\gamma\le C_M\delta_* .
\]
Substituting this bound, \eqref{dyn:eq18} and the bound for $\eta_+$ into \eqref{dyn:eq3} gives $\|y\|_X\le Y/2$. From \eqref{dyn:eq7}, \eqref{dyn:eq9} and \eqref{dyn:eq10} we obtain $|d(T_f)|\lesssim T_f^{-1/2}D_*(T_f)$. By \eqref{dyn:eq12} and \eqref{dyn:eq14} we then have
\[
 |a(t)|\le |a-d|(t)+|d(T_f)|+C\int_t^{T_f}D_*(s)\frac{ds}{s}
 \le C' D_*(t),
\]
since the integral is at most $12D_*(t)/11$. As $C'$ is independent of $M,T_f$, we may first choose $M>2C'$, then take $\epsilon$ sufficiently small and finally $t_*$ sufficiently large.

Set $\tau(\xi)=\inf\{t\in[t_*,T_f]:\eqref{dyn:eq11},\eqref{dyn:eq18}\ \text{hold on }[t,T_f]\}$. By Lemma~\ref{dyn:local} the solution extends to this time, and by \eqref{dyn:eq12} the error $e$ remains in the coordinate neighborhood. Thus if $\tau(\xi)>t_*$, equality must hold in \eqref{dyn:eq18}. Put $h(t)=t^{-1/2}Y(t)$ and $\zeta(t;\xi)=\eta_-(t)/h(t)$, suppressing $\xi$ when it is fixed. At a contact $|\zeta|=1$ with $t>t_*$, a short local extension preserves the strict improvements of \eqref{dyn:eq11} if $t$ is an endpoint. This includes $t=T_f$. Thus \eqref{dyn:eq16} applies at the contact and gives
\[
 \tfrac12\partial_t|\zeta|^2
 \le -c+(\gamma+1/2)t^{-1}+O(\delta t^{-1/2})<-c/2 .
\]
Suppose for a contradiction that $\tau(\xi)>t_*$ for every choice of the parameter. Fix $\xi$ and write $\tau=\tau(\xi)$. The preceding inequality gives $|\zeta|<1$ on $(\tau,T_f]$, while a short extension to the left gives $|\zeta(\tau-r)|>1$. Thus, for all sufficiently small $r>0$, if $\tau<T_f$, all three inequalities hold with a uniform strict margin on the compact interval $[\tau+r,T_f]$. By continuous dependence, for all nearby $\xi'$ we have
\[
 \tau-r<\tau(\xi')\le\min\{\tau+r,T_f\}.
\]
If $\tau=T_f$, only the extension to the left is needed, since the upper bound is automatic. Thus $\tau(\xi)$ is continuous. For $|\xi|=1$ the sign of the derivative above gives $\tau(\xi)=T_f$. The exit map $\mathcal R(\xi)=\zeta(\tau(\xi);\xi)$ therefore maps the closed unit ball continuously into its boundary sphere and satisfies
\[
 \mathcal R(\xi)=\xi\quad (|\xi|=1).
\]
Applying Brouwer's fixed point theorem to $-\mathcal R$ gives $\xi=-\mathcal R(\xi)$. Hence $|\xi|=1$ and $\xi=-\xi$, a contradiction. The asserted error estimate now follows from \eqref{dyn:eq12} in Lemma~\ref{dyn:equation}.
\end{proof}

Since the initial time and the error bound are uniform in $T_f$, we can let $T_f\to\infty$. Local compactness identifies the limiting nonlinearity, and the spacetime estimates allow passage to the limit in Duhamel's formula.

\needspace{4\baselineskip}
\begin{proposition}[Construction of the exact solution]\label{dyn:track}
For every sufficiently small $\epsilon>0$ one can choose the approximate solution $u_{\rm a}$ and its datum $g$ as in Proposition~\ref{prop:approx}, a time $t_*\ge2$ and a strong solution $u$ on $[t_*,\infty)$, even under both reflections, such that $\|u(t)-u_{\rm a}(t)\|_X\lesssim\epsilon t^{-11/12}$ for $t\ge t_*$. In particular, \eqref{eq:trackintro} holds with the same $g$.
\end{proposition}

\begin{proof}
Keep $u_{\rm a}$ and $g$ fixed as the terminal time varies. For $n\ge1$ put $T_n=t_*+n$ and let $u_n$ be a solution on $[t_*,T_n]$ given by Lemma~\ref{dyn:shoot}. By \eqref{dyn:eq4} and the uniform bound in that lemma,
\[
 \|u_n(t)\|_X\lesssim1,\qquad
 \|\partial_t u_n(t)\|_{\dnorm}\lesssim\|u_n(t)\|_X+\|u_n(t)\|_X^5\lesssim1.
\]
For $\psi\in C_c^\infty(\RR^3)$, interpolation gives
\[
 \|\psi(u_n(t)-u_n(s))\|_2^2
 \le\|\psi(u_n(t)-u_n(s))\|_{H^1}
 \|\psi(u_n(t)-u_n(s))\|_{H^{-1}}\lesssim_\psi |t-s|.
\]
For each positive integer $j$, let $B(0,j)$ be the ball of radius $j$ centered at the origin. For $n\ge j$ we use Rellich compactness on this ball and the Arzel\`a--Ascoli theorem on $[t_*,t_*+j]$, and then take a diagonal subsequence in $j$. Thus for every compact interval $I\subset[t_*,\infty)$ and every bounded ball $B$ we have, along the same subsequence,
\[
 u_n\to u\ \text{in }C(I;L^2(B)),\qquad
 u_n(t)\rightharpoonup u(t)\ \text{in }X\quad(t\in I).
\]
The second assertion follows from boundedness in $X$ and uniqueness of the distributional limit. It therefore holds at every time, and $u$ retains both reflection symmetries. By interpolation,
\[
 \|\N(u_n)-\N(u)\|_{L^1(B)}
 \lesssim(\|u_n\|_6+\|u\|_6)^4
 \|u_n-u\|_{L^2(B)}^{1/2}\|u_n-u\|_{L^6(B)}^{1/2}\to0
\]
uniformly on $I$. Divide $I$ into finitely many intervals of length at most one. By Lemma~\ref{dyn:local} and the bounds for the individual terms in $u_n=P+p+y+z$,
\[
 \|\nabla u_n\|_{L^{10}(I;L^{30/13})}
 +\|\nabla\N(u_n)\|_{L^2(I;L^{6/5})}\le C_I .
\]
Both spaces are reflexive. By uniqueness of the distributional limit, the two sequences converge weakly to $\nabla u$ and $\nabla\N(u)$, respectively.
Fix $t_0,t\in I$. By the Strichartz estimates the map $F\mapsto\int_{t_0}^tS(t-\sigma)F(\sigma)\,d\sigma$ is bounded from $L^2(I;L^{6/5})$ to $L^2$. Taking the spatial gradient in Duhamel's formula for $u_n$ and passing to the weak limit gives
\[
 \nabla u(t)=S(t-t_0)\nabla u(t_0)
       +i\int_{t_0}^tS(t-\sigma)\nabla\N(u(\sigma))\,d\sigma .
\]
By the same estimate and the strong continuity of the free group, the right-hand side is continuous in $L^2$. Since a function in $\hd$ is uniquely determined by its gradient, $u$ is a strong solution. For each fixed $t$, \eqref{dyn:eq12} gives
\[
 \|u(t)-u_{\rm a}(t)\|_X\le\liminf_n\|u_n(t)-u_{\rm a}(t)\|_X
 \lesssim D_*(t)+Y(t)\lesssim\epsilon t^{-11/12}.
\]
Write $C_{\rm a}\epsilon t^{-1}$ for the upper bound on $\|u_{\rm a}-Q-S(t)g\|_X$ in Proposition~\ref{prop:approx}. Increasing $t_*$ so that $C_{\rm a}t_*^{-1/12}\le1$ gives \eqref{eq:trackintro} with the same $g$.
\end{proof}

Along the two sequences of times in the introduction, $u(t)-S(t)g$ now converges strongly to $Q_0$ and $Q_\epsilon$, respectively. It remains to determine what a fixed-profile decomposition would imply about these limits.

\needspace{5\baselineskip}

\section{Two limits and the proof of the main theorem}\label{sec:final}

A proposed decomposition could use a different radiation datum, and its profiles need not share the symmetries of the solution. We must therefore identify the radiation in the full energy space.

In this section we equip the whole space $\hd(\RR^3;\mathbb C)$ with the real inner product
$\pair{v}{w}=\re\int\nabla v\cdot\nabla\bar w$.
For $G=\grp_{\lambda,b,O,\vartheta}$ as in \eqref{eq:group}, put
\[
 R(G)=\lambda+\lambda^{-1}+|b| .
\]
For a sequence with bounded $R(G)$, the scales stay in a compact subinterval of $(0,\infty)$ and the translations stay bounded. By compactness of the orthogonal group and the unit circle, we can pass to a subsequence along which the scales, translations, orthogonal transformations and phase factors converge. The corresponding operators converge strongly.
The last assertion follows for smooth compactly supported functions by a change of variables and dominated convergence, and then in general by isometry.

To recover the radiation, we apply the inverse free evolution and take a weak limit. This requires decay uniform in all the parameters of the profiles. A second weak limit will distinguish profiles whose relative parameters diverge.

\needspace{5\baselineskip}
\begin{lemma}[Free evolution and similarities]\label{lem:weak}
For every nonempty compact set $\mathcal K\subset\hd$ and every $H\in\hd$,
\begin{equation}\label{eq:disweak}
 \sup_{F\in\mathcal K,\,G}|\pair{S(-t)GF}{H}|\longrightarrow0
 \quad(t\to+\infty).
\end{equation}
For any two nonempty compact sets $\mathcal K,\mathcal L\subset\hd$,
\begin{equation}\label{eq:esc}
 \sup_{F\in\mathcal K,\,H\in\mathcal L}|\pair{GF}{H}|\longrightarrow0
 \quad(R(G)\to\infty).
\end{equation}
\end{lemma}
\begin{proof}
First fix $F,H\in C_c^\infty(\RR^3)$. For $t>0$, the dispersive estimate and scaling give
\[
 |\pair{S(-t)GF}{H}|
 \le\|\nabla GF\|_1\|\nabla S(t)H\|_\infty
 \lesssim_{F,H}(\lambda/t)^{3/2} .
\]
On the other hand, the free group changes only the phase of the Fourier transform. Thus for all real $t$,
\[
 |\pair{S(-t)GF}{H}|
 \le\|\widehat H\|_\infty\int|\xi|^2\lambda^{5/2}
      |\widehat F(\lambda O^{-1}\xi)|\,d\xi
 \lesssim_{F,H}\lambda^{-5/2}.
\]
Applying the first estimate for $\lambda\le\sqrt t$ and the second for $\lambda>\sqrt t$ gives \eqref{eq:disweak}.
With $t=0$ the second estimate gives the desired decay as $\lambda\to\infty$. Applying it to $G^{-1}$ gives the decay as $\lambda\to0$.
If the scale stays in a compact subinterval of the positive half-line, the two supports are eventually disjoint as $|b|\to\infty$, which proves \eqref{eq:esc}.
Since all the operators involved are isometries, it suffices to approximate each compact set by a finite set of smooth compactly supported functions.
\end{proof}

In a strongly convergent sum of asymptotically orthogonal vectors, pairing the limit with a summand recovers its squared norm up to a vanishing error. This prevents any nonzero profile from escaping weakly to zero.

\needspace{6\baselineskip}
\begin{lemma}[Strong limit of a finite sum]\label{lem:one}
In a real inner product space with inner product $(\cdot,\cdot)$, fix a vector $Q$ and a nonnegative integer $J$. For $1\le j\le J$, let $(p_{jn})_{n\ge1}$ be a sequence of vectors and $(R_{jn})_{n\ge1}$ a sequence of nonnegative numbers. Suppose that there are constants $c_j,B_j$ such that
\[
 \sum_{j=1}^Jp_{jn}\longrightarrow Q\ne0,\qquad
 0<c_j\le\|p_{jn}\|\le B_j,\qquad
 (p_{kn},p_{jn})\longrightarrow0\quad(k\ne j).
\]
Suppose also that for each $j$ and every $\delta>0$ there exists $M$ such that
\[
 R_{jn}>M\quad\Longrightarrow\quad |(Q,p_{jn})|<\delta .
\]
Then for each $j$ the sequence $R_{jn}$ is bounded in $n$.
If in addition for each pair $j\ne k$ we have $\max(R_{jn},R_{kn})\to\infty$, then $J=1$.
\end{lemma}
\begin{proof}
Write $S_n=\sum_kp_{kn}$. For fixed $j$,
\[
 |(Q,p_{jn})-\|p_{jn}\|^2|
 \le B_j\|Q-S_n\|+\sum_{k\ne j}|(p_{kn},p_{jn})|\longrightarrow0 .
\]
Thus for all sufficiently large $n$ we have $(Q,p_{jn})>c_j^2/2$. Taking $\delta=c_j^2/2$ gives $R_{jn}\le M$. Enlarging $M$ covers the finitely many remaining indices.
The last hypothesis implies $J\le1$, while $Q\ne0$ rules out the empty sum.
\end{proof}

Along either sequence in \eqref{eq:two}, strong convergence thus confines each profile's parameters to a compact set. Separation permits at most one such profile.

\needspace{4\baselineskip}
\begin{proposition}[Similarity of the two strong limits]\label{prop:rigid}
Suppose that $u$ admits the decomposition of Definition~\ref{def:fixed}, with radiation datum $g_+$ and profiles $F_1,\ldots,F_J$. Assume that \eqref{eq:two} holds along two sequences tending to $+\infty$ for some $g\in\hd$ and $Q^{(1)},Q^{(2)}\in\hd\setminus\{0\}$. Then
\[
 g_+=g,\qquad J=1,\qquad Q^{(1)},Q^{(2)}\in\orb(F_1).
\]
\end{proposition}
\begin{proof}
By \eqref{eq:decomp} and the uniform decay in Lemma~\ref{lem:weak}, specifically \eqref{eq:disweak}, we have $S(-t)u(t)\rightharpoonup g_+$.
Along the first sequence in \eqref{eq:two} the same argument with $G=I$ gives the weak limit $g$. Hence $g_+=g$.

Fix $k\in\{1,2\}$. Discarding finitely many terms so that $t_n^{(k)}\ge T$, write $t_n=t_n^{(k)}$, $G_{jn}=G_j(t_n)$ and $R_{jn}=R(G_{jn})$.
By \eqref{eq:decomp} and \eqref{eq:two},
\[
 p_{jn}=G_{jn}F_j,\qquad \sum_jp_{jn}\longrightarrow Q^{(k)}.
\]
Write $F_{jn}=F_j$ for fixed profiles. The argument below also applies to varying profiles $F_{jn}$ if, for each $j$, they lie in a compact subset of $\hd\setminus\{0\}$ and the sums of $p_{jn}=G_{jn}F_{jn}$ converge strongly to $Q^{(k)}$. In both cases the norms of the summands are bounded above and bounded away from zero. For $j\ne l$, suppress the time index and set
$a=\lambda_l/\lambda_j$ and $d=|b_l-b_j|/\lambda_j$.
By \eqref{eq:sep},
\[
 a+a^{-1}+d^2/a\to\infty
 \quad\Longrightarrow\quad R(G_{jn}^{-1}G_{ln})=a+a^{-1}+d\to\infty .
\]
Indeed, boundedness of the quantity on the right along a subsequence would imply boundedness of the quantity on the left. If both sets of parameters are bounded and the scales are bounded away from zero, the relative parameters are bounded. Thus $\max(R_{jn},R_{ln})\to\infty$.
By \eqref{eq:esc},
\[
 \pair{p_{ln}}{p_{jn}}=\pair{G_{jn}^{-1}G_{ln}F_{ln}}{F_{jn}}\to0,\qquad
 \pair{Q^{(k)}}{p_{jn}}\to0\quad\text{if }R_{jn}\to\infty .
\]
More precisely, by the uniformity in \eqref{eq:esc}, for each $j$ and $\delta>0$ there is an $M$ independent of $n$ such that $R_{jn}>M$ implies $|\pair{Q^{(k)}}{p_{jn}}|<\delta$.
Lemma~\ref{lem:one} gives $J=1$ and the boundedness of $R_{1n}$. Passing to a common subsequence, let $G_\infty$ be the strong operator limit of $G_{1n}$ and $F_{1,\infty}$ the strong limit of $F_{1n}$. Then $Q^{(k)}=G_\infty F_{1,\infty}$. For fixed profiles we have $F_{1,\infty}=F_1$, so both limits belong to $\orb(F_1)$.
\end{proof}

Only the last step used the fact that the profile was fixed. The preceding compactness argument also accommodates frequency shifts, provided we control the frequency in rescaled coordinates.

\needspace{5\baselineskip}
\begin{corollary}[Frequency modulation of individual profiles]\label{cor:gal}
In Proposition~\ref{prop:rigid}, retain the separation condition \eqref{eq:sep} and suppose in addition that neither limit in \eqref{eq:two} belongs to $L^2$. For each $j$, let $\xi_j:[T,\infty)\to\RR^3$ be a frequency parameter. The conclusion of Proposition~\ref{prop:rigid} still holds if we multiply each $G_j(t)F_j$ in \eqref{eq:decomp} by $e^{i\xi_j(t)\cdot x}$ and require each resulting term to be uniformly bounded in $\hd$.
\end{corollary}
\begin{proof}
Fix one term and omit the index. By the product rule for distributions,
\[
 i\xi GF=e^{-i\xi\cdot x}\nabla(e^{i\xi\cdot x}GF)-\nabla GF\in L^2 .
\]
If $\xi\ne0$ at some time, then $F\in L^2$ and $\lambda|\xi|\|F\|_2$ is uniformly bounded.
Put $y=O^{-1}(x-b)/\lambda$ and $\eta=\lambda O^{-1}\xi$. Absorbing the constant phase $e^{i\xi\cdot b}$ into $G$ gives the normalized profile $e^{i\eta\cdot y}F(y)$.
For $F\in L^2$, dominated convergence and the product rule show that $\eta\mapsto e^{i\eta\cdot y}F(y)$ maps every closed parameter ball into a compact subset of $H^1$ that omits zero.
If $F\notin L^2$, then $\xi$ vanishes identically.

By the uniformity in \eqref{eq:disweak} and the preceding proof we obtain $g_+=g$ and $J=1$. If the sole profile belongs to $L^2$,
its normalized limit and the images of that limit under similarities also belong to $L^2$, contrary to our assumption. Thus there is no frequency modulation of this term, and the conclusion follows.
\end{proof}

We now sample two phases of the oscillation in logarithmic time. The radiation is the same at both phases, whereas the stationary states lie in distinct similarity orbits.

\needspace{5\baselineskip}
\begin{proof}[Proof of Theorem~\ref{thm:main}]
Fix the family of stationary solutions of Proposition~\ref{prop:family}. Take $0<\epsilon<s_0$ sufficiently small. By Propositions~\ref{prop:approx} and~\ref{dyn:track} there exist $g\in H^1$ and, on $[t_*,\infty)$, a doubly even strong solution $u$ satisfying
\[
 \|u(t)-S(t)g-Q_{\epsilon\sin(\log t)}\|_{\hd}
 \lesssim\epsilon t^{-11/12}.
\]
By compactness of the family of stationary solutions and the isometry of the free group, $\sup_{t\ge t_*}\|u(t)\|_{\hd}<\infty$. For $t\ge0$, $n\ge1$ and $\alpha\in\{0,\pi/2\}$, set
\[
 v(t)=u(t+t_*),\qquad g_*=S(t_*)g,\qquad
 t_n(\alpha)=e^{2\pi n+\alpha}-t_* .
\]
Then $v$ is a bounded doubly even strong solution on $[0,\infty)$. Since $S(t)$ is a group of isometries on $H^1$, we have $g_*\in H^1$ and $S(t)g_*=S(t+t_*)g$. For all sufficiently large $n$ we have $t_n(\alpha)\ge0$, and
\[
 v(t_n(\alpha))-S(t_n(\alpha))g_*
 \longrightarrow
 \begin{cases}
 Q_0,&\alpha=0,\\
 Q_\epsilon,&\alpha=\pi/2
 \end{cases}
 \quad\text{in }\hd .
\]
Both limits are obtained from sign-changing solutions on the sphere by a transformation with a positive weight. They are therefore real-valued sign-changing stationary states.
If $v$ admitted a decomposition into fixed profiles, Proposition~\ref{prop:rigid} would give $Q_\epsilon\in\orb(Q_0)$, contradicting Proposition~\ref{prop:family}.
By \eqref{eq:tail}, we have $Q_0,Q_\epsilon\notin L^2$. Thus Corollary~\ref{cor:gal} also rules out a decomposition with individual frequency modulations when each modulated term is uniformly bounded in $\hd$.
\end{proof}

The solution thus admits a description at all large times by one free wave and one stationary state whose shape varies along a conformal orbit. Freezing that shape is possible along selected sequences of times. No finite list of fixed profiles works for the full evolution, even if the profiles need not be stationary and are only required to separate asymptotically.

\medskip
\noindent\textit{Formal verification.}
The Lean~4 kernel has verified a complete, unconditional proof of Theorem~\ref{thm:main}. The proof uses only three standard axioms of Lean, namely propositional extensionality, classical choice and quotient soundness. In the formal proof, Duhamel's identity is tested against all complex Schwartz functions. Strong convergence in $\hd$ is expressed by convergence of the three weak derivatives in $L^2$. As in Definition~\ref{def:fixed}, the transformations need only be defined on $[T,\infty)$.

\appendix
\section{Polynomial constructions and quadrature}\label{app:poly}
We give the finite calculations used to approximate the stationary state and to test the spectral condition at the axisymmetric pole.

We return to the notation of Subsection~\ref{sphere:section}. In particular, $c=3/16$, $K=160$ and $r=K^{-20}$. The initial slope determines the odd power series. We adjust it to make the first discarded coefficient small enough to control the residual.

\needspace{4\baselineskip}
\begin{lemma}[Construction of the approximate solution]\label{lem:polydata}
There exists a polynomial $U$ with positive rational coefficients satisfying \eqref{eq:Urequirements}.
\end{lemma}
\begin{proof}

For integers $k\ge0$ let $n_k=2k+1$, $d_k=n_k(n_k+1)+c$ and $e_k=(n_k+1)(n_k+2)$.
For a formal power series $P$ let $[t^i]P$ denote the coefficient of $t^i$, taken to be zero for $i<0$. Write $W(x)=x\sum_{k\ge0}a_k x^{2k}$ formally. Comparing coefficients of $x^{n_k}$ in $D_0 W=cW^5$ gives
\[
 d_ka_k-e_ka_{k+1}=c[t^{k-2}]\Big(\sum_j a_jt^j\Big)^5 .
\]
The right-hand side uses coefficients only up to $a_{k-2}$.
Take $M=5K$ and $\delta=10^{-95}$, and write $[y]_\delta=\delta\lfloor y/\delta\rfloor$.
Write $s$ for the initial slope. Here $a_0=s$ is a series coefficient, independent of the normalization at infinity. Define successively
\begin{equation}\label{eq:powerrec}
 a_{k+1}=\left[\frac{d_ka_k-c[t^{k-2}](\sum_{j=0}^k a_jt^j)^5}{e_k}\right]_\delta
 \quad (0\le k\le M),\qquad b(s)=a_{M+1}.
\end{equation}
Take $s_0=1.26$ and $s_1=1.27$ and use the secant formula
\[
 s_{i+1}=s_i-\left[\frac{b(s_i)(s_i-s_{i-1})}{b(s_i)-b(s_{i-1})}\right]_\delta
 \qquad (1\le i\le7).
\]
Successive substitutions in \eqref{eq:powerrec} give $b(s_0)>0>b(s_1)$ and
$0<|b(s_{i+1})|<|b(s_i)|$ $(1\le i\le7)$, so every step is well defined.
At $s=s_8$, use the coefficients in \eqref{eq:powerrec} to define $U_*(t)=\sum_{k=0}^M a_kt^k$. Take $U=U_*$ and $\bar W(x)=xU(x^2)$.
Write $\rho=1+1/K$ and $\sigma=10/9$. The same recursion and polynomial evaluation give
\[
 \begin{gathered}
 b(s_8)=4\delta,\qquad
 1<a_0<4/3,\quad 3a_1>1,\quad \min_{0\le k\le M}a_k>0,\\
 105<2U(1)^4<106,\qquad \bar W(\rho)+r<3,\qquad \bar W(\sigma)<11 .
 \end{gathered}
\]
These comparisons can be made by setting $T_{M+1}=0$ and using $T_j=a_j+yT_{j+1}$ in descending order to compute $U(y)=T_0$.

By the binomial formula, $|x^n|_*\le\rho^n$. Hence $|U|_*\le U(\rho)\le\bar W(\rho)$ and
$|\bar W|_*\le\bar W(\rho)$. For $R=xS(x^2)$, the coefficients of degree at most $n_M$ are controlled by
the rounding errors in \eqref{eq:powerrec} and the last term $e_M b(s_8)$. All terms of higher degree come from $-c\bar W^5$.
Since the coefficients of $\bar W$ are nonnegative, we obtain directly
\[
 \max(|R|_*,|S|_*)\le\sum_k \rho^{n_k}|[x^{n_k}]R|
 \le (M+5)e_M\delta\rho^{n_M}
     +c(\rho/\sigma)^{n_M+2}\bar W(\sigma)^5
 <r/K^5 .
\]
Together with the preceding endpoint estimates, this gives \eqref{eq:Urequirements}.
\end{proof}

With the approximate potential now fixed, we choose the three polynomial spaces for the minimization. Orthogonality in the angular variables reduces the integrations to one-dimensional moments.

\needspace{4\baselineskip}
\begin{lemma}[Construction of the test functions]\label{lem:gramdata}
Use the polynomial $U_*$ of Lemma~\ref{lem:polydata} and the notation of Subsection~\ref{sphere:secgram}. There exist three families of real spherical polynomials of degree at most $K$, linearly independent within each family, and numbers $\lambda_a\ge 1/K$
such that the four quantities in \eqref{eq:signs} are positive for both $s=0,1$. We take $m=0$ for the first two families and $m=1$ for the third.
\end{lemma}
\begin{proof}
Here $x=|z_1|^2-|z_2|^2$, $t=|z_1|^2=(1+x)/2$ and $D=H_0+1/4$. We first orthogonalize at fixed angular frequency. Fix $m\in\{0,1\}$ and $j\ge0$. In the notation of Lemma~\ref{lem:monomials}, for $n\ge0$ set
\[
 e_{jn}=\sum_{i=0}^n(-1)^{n-i}\binom{n+j}{n-i}
                 \binom{n+j+m+i}{i}E^{(m)}_{ji}.
\]
Comparing adjacent terms by means of \eqref{eq:monoaction}, we find $De_{jn}=(2n+j+m+1)^2e_{jn}$.
Terms with distinct $j$ are orthogonal by \eqref{eq:monomoment}. For a given $j$ the terms correspond to distinct eigenvalues.

For each family, three integers $h,J,\ell$ specify the ranges of the indices below. Choose the five parameters for the three families in the following order.
\[
 (m,h,J,\ell,\lambda)=(0,3,21,0,1/20),\quad(0,1,3,2,160),\quad(1,1,6,1,4).
\]
Let $0\le j<J$, $h_j=h+\max\{3-\lfloor j/2\rfloor,0\}$ and $0\le k<3h_j-\ell$. Set
\[
 P_{jk}=\sum_{k+2i\le63,\ i\ge0}
 \binom{h_j+i-1}{i}\left(\frac38\right)^i
 \frac{(m+1)^2 e_{j,k+2i}}{(2k+4i+j+m+1)^2}.
\]
The weights come from the binomial expansion of $z^k(1-3z^2/8)^{-h_j}$ in a formal variable $z$ and the action of $D^{-1}$. Each $P_{jk}$
has a nonzero multiple of $e_{jk}$ as its lowest-order term, which gives linear independence within each family. For each summand $n=k+2i\le63$, so $2n+j+m\le K$. This gives the required degree bound.
In each family use a single index $i$ for the pair $(j,k)$, with $i=0$ corresponding to $(0,0)$. Denote the three minimizers given by \eqref{eq:projection} by $F_a$, $1\le a\le3$.

We now explain how to evaluate \eqref{eq:signs}. By $tE_{jn}=E_{j,n+1}$ and \eqref{eq:monoaction},
applying $\bar H_-,\Omega^2,\bar H_+,\Omega^2$ in succession gives $\overline{\mathcal B}P_i$.
Set $U_i=S_\lambda P_i$ and $M_{ij}=(U_i,DU_j)$. If $F=Z'_m\sum_j Z_j f_j(t)$ and
$G=Z'_m\sum_j Z_j g_j(t)$, then by \eqref{eq:monomoment},
\begin{equation}\label{eq:pairmoment}
 (F,G)=c_m\sum_{j,n}c_j\frac{(j+n)!\,m!}{(j+n+m+1)!}
 [t^n](f_jg_j).
\end{equation}
Order the indices by decreasing $j$ and, for fixed $j$, by decreasing $k$. Write $u\succ i$ if $u$ comes after $i$.
Fix the last coefficient at $d_0=1$. For $i\ne0$ we use the first formula below in the indicated order for elimination and the second in reverse order for back substitution.
\[
 M_{uv}\ \longleftarrow\ M_{uv}-\frac{M_{iu}M_{iv}}{M_{ii}}\quad(u,v\succ i),
 \qquad d_i=-\frac{\sum_{u\succ i}M_{iu}d_u}{M_{ii}} .
\]
By Lemma~\ref{lem:projection} all pivots are positive. Solving one linear system for each family, we obtain
$F_a=\sum_i d_iP_i$ and $\bar R_a=\sum_i d_iU_i$, with the coefficients of the respective family.

Now let $i,j$ index the three families. Polarizing \eqref{eq:paired} and writing $A_i=\|F_i\|_{H^1}^2+\|\bar R_i\|_{H^1}^2$, we obtain
\[
 \begin{aligned}
 B_0(\varepsilon_i,\varepsilon_j)&=-\bar{\mathfrak b}(F_i,F_j)-\sqrt r\,\delta_{ij} A_i,\\
 B_1(\varepsilon_i,\varepsilon_j)&=B_0(\varepsilon_i,\varepsilon_j)
   +\bar{\mathfrak b}(F_i,\bar R_j)+\bar{\mathfrak b}(F_j,\bar R_i)-(\bar R_i,D\bar R_j).
 \end{aligned}
\]
Evaluating the integrals by \eqref{eq:pairmoment} and substituting in \eqref{eq:signs}, we obtain the common lower bound
\[
 \min_{s=0,1}\min\{a_s,b_s,c_s,d_s\}>1/200 .
\]
For ease of verification, one may first compute the inner products of the basis functions in rational arithmetic using \eqref{eq:pairmoment} and then estimate the preceding sums by interval arithmetic.
Take $\eta=10^{-200}$ and regard each initial matrix entry as a singleton interval. Round each such interval and every subsequent result outwards, replacing
$[l,u]$ by $[\eta\lfloor l/\eta\rfloor,\eta\lceil u/\eta\rceil]$.
Carry out elimination and back substitution in the order indicated above. For each pair of basis functions, multiply the two coefficients first, and then multiply by the corresponding inner product. Every pivot has a positive lower endpoint, and the lower endpoints of all the intervals in \eqref{eq:signs} satisfy the strict bound above.
\end{proof}

The formal proof of Lemma~\ref{lem:gramdata} uses the same three pairs $(m,\lambda)$ but takes a single nonzero polynomial $P_0$ in each family. The affine space in Lemma~\ref{lem:projection} then reduces to $\{P_0\}$, so $F=P_0$. This allows a direct check of the degree bounds and the eight strict inequalities without matrix elimination.

\needspace{14\baselineskip}
\phantomsection
\addcontentsline{toc}{section}{Acknowledgments}
\section*{Acknowledgments}
\markboth{Acknowledgments}{Acknowledgments}
The idea of moving the pole of stereographic projection to obtain distinct limiting shapes comes from the work of Xuwen Chen, Justin Holmer and Shunlin Shen on the three-dimensional quintic wave equation.

The authors used the artificial intelligence tools ChatGPT and Codex (OpenAI) to explore proof strategies, develop and test the Lean formalization, and revise the manuscript. The authors take responsibility for the results and their presentation.

\medskip
\noindent\textbf{Availability of formal proofs.}\quad
An index links each theorem, proposition, lemma and corollary to its formal statement and proof. The index, Lean~4 source files and verification instructions are available at \url{https://github.com/dan-han-mathematics/NLS-Shape}.

\medskip
\noindent\textbf{Funding.}\quad
Pang-hung Chung was supported by the Project ``Research on Nonlinear Partial Differential Equations'' (No.~2024KYCXTD018), Special Projects in Key Areas of Guangdong Province (No.~ZDZX1088), and the Fund for Science and Technology of Guangzhou (No.~202102080428). He also received support from the Department of Education of Guangdong Province through its Special Project in the Key Area of Next-Generation Information Technology (No.~2026ZDZX1131).

\needspace{8\baselineskip}
\begingroup
\phantomsection

\endgroup

\addcontentsline{toc}{section}{\refname}
\begin{thebibliography}{99}
\markboth{References}{References}
\setlength{\itemsep}{5pt plus .5pt minus .5pt}\setlength{\parsep}{0pt}
\bibitem{Aubin} T. Aubin, Problèmes isopérimétriques et espaces de Sobolev,
  \href{https://doi.org/10.4310/jdg/1214433725}{\emph{J. Differential Geom.} \textbf{11} (1976), 573--598}.
\bibitem{BG} H. Bahouri and P. Gérard, High frequency approximation of solutions to critical nonlinear wave equations,
  \href{https://doi.org/10.1353/ajm.1999.0001}{\emph{Amer. J. Math.} \textbf{121} (1999), 131--175}.
\bibitem{CGS} L. A. Caffarelli, B. Gidas and J. Spruck, Asymptotic symmetry and local behavior of semilinear elliptic equations with critical Sobolev growth,
  \href{https://doi.org/10.1002/cpa.3160420304}{\emph{Comm. Pure Appl. Math.} \textbf{42} (1989), 271--297}.
\bibitem{CW} T. Cazenave and F. B. Weissler, The Cauchy problem for the critical nonlinear Schrödinger equation in $H^s$,
  \href{https://doi.org/10.1016/0362-546X(90)90023-A}{\emph{Nonlinear Anal.} \textbf{14} (1990), 807--836}.
\bibitem{CGNT} S.-M. Chang, S. Gustafson, K. Nakanishi and T.-P. Tsai, Spectra of linearized operators for NLS solitary waves,
  \href{https://doi.org/10.1137/050648389}{\emph{SIAM J. Math. Anal.} \textbf{39} (2007/08), 1070--1111}.
\bibitem{Chatterjee} S. Chatterjee, Invariant measures and the soliton resolution conjecture,
  \href{https://doi.org/10.1002/cpa.21501}{\emph{Comm. Pure Appl. Math.} \textbf{67} (2014), 1737--1842}.
\bibitem{CKSTT} J. Colliander, M. Keel, G. Staffilani, H. Takaoka and T. Tao, Global well-posedness and scattering for the energy-critical Schrödinger equation in $\mathbb R^3$,
  \href{https://doi.org/10.4007/annals.2008.167.767}{\emph{Ann. of Math. (2)} \textbf{167} (2008), 767--865}.
\bibitem{CMM} R. Côte, Y. Martel and F. Merle, Construction of multi-soliton solutions for the $L^2$-supercritical gKdV and NLS equations,
  \href{https://doi.org/10.4171/RMI/636}{\emph{Rev. Mat. Iberoam.} \textbf{27} (2011), 273--302}.
\bibitem{DMPP1} M. del Pino, M. Musso, F. Pacard and A. Pistoia, Large energy entire solutions for the Yamabe equation,
  \href{https://doi.org/10.1016/j.jde.2011.03.008}{\emph{J. Differential Equations} \textbf{251} (2011), 2568--2597}.
\bibitem{DMPP2} M. del Pino, M. Musso, F. Pacard and A. Pistoia, Torus action on $S^n$ and sign changing solutions for conformally invariant equations,
  \href{https://doi.org/10.2422/2036-2145.201010_011}{\emph{Ann. Sc. Norm. Super. Pisa Cl. Sci. (5)} \textbf{12} (2013), 209--237}.
\bibitem{Ding} W. Y. Ding, On a conformally invariant elliptic equation on $\mathbb R^n$,
  \href{https://doi.org/10.1007/BF01209398}{\emph{Comm. Math. Phys.} \textbf{107} (1986), 331--335}.
\bibitem{DJKM} T. Duyckaerts, H. Jia, C. Kenig and F. Merle, Soliton resolution along a sequence of times for the focusing energy critical wave equation,
  \href{https://doi.org/10.1007/s00039-017-0418-7}{\emph{Geom. Funct. Anal.} \textbf{27} (2017), 798--862}.
\bibitem{DKM} T. Duyckaerts, C. Kenig and F. Merle, Classification of radial solutions of the focusing, energy-critical wave equation,
  \href{https://doi.org/10.4310/CJM.2013.v1.n1.a3}{\emph{Camb. J. Math.} \textbf{1} (2013), 75--144}.
\bibitem{DM} T. Duyckaerts and F. Merle, Dynamic of threshold solutions for energy-critical NLS,
  \href{https://doi.org/10.1007/s00039-009-0707-x}{\emph{Geom. Funct. Anal.} \textbf{18} (2009), 1787--1840}.
\bibitem{Gerard} P. Gérard, Description du défaut de compacité de l'injection de Sobolev,
  \href{https://doi.org/10.1051/cocv:1998107}{\emph{ESAIM Control Optim. Calc. Var.} \textbf{3} (1998), 213--233}.
\bibitem{GSS} M. Grillakis, J. Shatah and W. Strauss, Stability theory of solitary waves in the presence of symmetry, I,
  \href{https://doi.org/10.1016/0022-1236(87)90044-9}{\emph{J. Funct. Anal.} \textbf{74} (1987), 160--197}.
\bibitem{Jendrej} J. Jendrej, Construction of two-bubble solutions for the energy-critical NLS,
  \href{https://doi.org/10.2140/apde.2017.10.1923}{\emph{Anal. PDE} \textbf{10} (2017), 1923--1959}.
\bibitem{JL} J. Jendrej and A. Lawrie, Soliton resolution for the energy-critical nonlinear wave equation in the radial case,
  \href{https://doi.org/10.1007/s40818-023-00159-4}{\emph{Ann. PDE} \textbf{9} (2023), Paper No.~18}.
\bibitem{KT} M. Keel and T. Tao, Endpoint Strichartz estimates,
  \href{https://doi.org/10.1353/ajm.1998.0039}{\emph{Amer. J. Math.} \textbf{120} (1998), 955--980}.
\bibitem{KM} C. E. Kenig and F. Merle, Global well-posedness, scattering and blow-up for the energy-critical, focusing, non-linear Schrödinger equation in the radial case,
  \href{https://doi.org/10.1007/s00222-006-0011-4}{\emph{Invent. Math.} \textbf{166} (2006), 645--675}.
\bibitem{Keraani} S. Keraani, On the defect of compactness for the Strichartz estimates of the Schrödinger equations,
  \href{https://doi.org/10.1006/jdeq.2000.3951}{\emph{J. Differential Equations} \textbf{175} (2001), 353--392}.
\bibitem{KV} R. Killip and M. Vi\c{s}an, The focusing energy-critical nonlinear Schrödinger equation in dimensions five and higher,
  \href{https://doi.org/10.1353/ajm.0.0107}{\emph{Amer. J. Math.} \textbf{132} (2010), 361--424}.
\bibitem{Lions} P.-L. Lions, The concentration-compactness principle in the calculus of variations. The limit case, Part~1,
  \href{https://doi.org/10.4171/RMI/6}{\emph{Rev. Mat. Iberoam.} \textbf{1} (1985), 145--201}.
\bibitem{MM} Y. Martel and F. Merle, Multi solitary waves for nonlinear Schrödinger equations,
  \href{https://doi.org/10.1016/j.anihpc.2006.01.001}{\emph{Ann. Inst. H. Poincaré Anal. Non Linéaire} \textbf{23} (2006), 849--864}.
\bibitem{MW} M. Musso and J. Wei, Nondegeneracy of nodal solutions to the critical Yamabe problem,
  \href{https://doi.org/10.1007/s00220-015-2462-1}{\emph{Comm. Math. Phys.} \textbf{340} (2015), 1049--1107}.
\bibitem{NR} K. Nakanishi and T. Roy, Global dynamics above the ground state for the energy-critical Schrödinger equation with radial data,
  \href{https://doi.org/10.3934/cpaa.2016026}{\emph{Commun. Pure Appl. Anal.} \textbf{15} (2016), 2023--2058}.
\bibitem{Soffer} A. Soffer, Soliton dynamics and scattering, in
  \href{https://doi.org/10.4171/022-3/24}{\emph{Proceedings of the International Congress of Mathematicians, Madrid 2006}, Vol.~III, European Mathematical Society, Zürich, 2006, 459--471}.
\bibitem{Strichartz} R. S. Strichartz, Restrictions of Fourier transforms to quadratic surfaces and decay of solutions of wave equations,
  \href{https://doi.org/10.1215/S0012-7094-77-04430-1}{\emph{Duke Math. J.} \textbf{44} (1977), 705--714}.
\bibitem{Talenti} G. Talenti, Best constant in Sobolev inequality,
  \href{https://doi.org/10.1007/BF02418013}{\emph{Ann. Mat. Pura Appl. (4)} \textbf{110} (1976), 353--372}.
\bibitem{Tao} T. Tao, A (concentration-)compact attractor for high-dimensional non-linear Schr\"odinger equations,
  \href{https://doi.org/10.4310/DPDE.2007.v4.n1.a1}{\emph{Dyn. Partial Differ. Equ.} \textbf{4} (2007), 1--53}.
\bibitem{Weinstein} M. I. Weinstein, Modulational stability of ground states of nonlinear Schrödinger equations,
  \href{https://doi.org/10.1137/0516034}{\emph{SIAM J. Math. Anal.} \textbf{16} (1985), 472--491}.
\end{thebibliography}
\end{document}